\documentclass{article}

\usepackage{arxiv}

\usepackage[utf8]{inputenc}
\usepackage[T1]{fontenc}
\usepackage{amsmath,amssymb,amsthm,mathtools}
\usepackage{graphicx}
\usepackage{booktabs}
\usepackage{enumitem}
\usepackage{microtype}
\usepackage{url}
\usepackage[colorlinks=true,linkcolor=blue,citecolor=blue,urlcolor=blue]{hyperref}

\numberwithin{equation}{section}

\theoremstyle{plain}

\theoremstyle{definition}

\theoremstyle{remark}

\newenvironment{namedthm}[1][]{%
  \par\medskip\noindent\textbf{#1.}\ \itshape
}{\par\medskip}

\title{Topological Realization, Ray--Knight Compactification, and Branch-Point Obstructions for Pseudofinite Reversible Markov Chains}

\author{
  Jianrui Zhang \\
  Clinical Research and Development \\
  Jiangsu Hengrui Pharmaceuticals Co., Ltd. \\
  Shanghai, China, 200135 \\
  \texttt{zhan1783@msu.edu}
}

\begin{document}
\maketitle

\begin{abstract}
In his program on compactifications of sequences of finite reversible Markov chains without the $L^2$-cutoff phenomenon, Aldous conjectured that the measure-theoretic limit objects constructed by Towsner (\emph{Electron. J. Probab.}, 2015) admit a natural complete separable metrization---such as the time-weighted $L^2$ transition-density metric $d(x_1,x_2) = \big(\int_0^\infty \int (\hat{p}_t(x_1,y)-\hat{p}_t(x_2,y))^2 e^{-t}\,d\pi(y)\,dt\big)^{1/2}$---rendering the limiting Markov process Feller. We provide a complete structural resolution of this conjecture, establishing both sharp negative obstructions and an unconditional positive topological realization.

First, after constructing a jointly Borel version of the transition kernel, we establish the exact spectral identity $d(x_1,x_2)^2 = \sum_{i\in I} (\nu_i(x_1)-\nu_i(x_2))^2 / (1 - 2\ln\lambda_i)$ on a full-measure set and show that $\mathbb{E}[d^2] = +\infty$ for all admissible log-power spectra $\lambda_i = e^{-A(\ln(i+1))^p}$ ($p>1$), realized by an explicit sequence of irreducible finite reversible chains with uniform stationary distributions satisfying $G_N(1)=2$ and $\sup_N G_N(t)<\infty$ for all $t>0$. More generally, no chain-independent measurable weight $w(t)>0$ yields $\sum_{i\in I} c_i < \infty$ universally, whereas the chain-dependent weight $w^*(t) = e^{-t}\min(1, G(2t)^{-2})$ succeeds universally with the sharp bound $\sum_{i\in I} c_i \le 1/4$.

Second, removing all $L^\infty$ eigenfunction bounds, we construct an unconditional Ray--Knight compactification $(K, d_K, \mu)$ via Gelfand duality on the separable, resolvent-invariant commutative $C^*$-algebra $\mathcal{A}\subseteq L^\infty(\pi;\mathbb{C})$ generated by rational resolvents of bounded truncations of the eigenfunctions. The canonical embedding $\iota:\Omega_0\to K$ is Borel, injective on Towsner's types, pulls back $\mathcal{B}(K)$ to $\sigma(\nu_i : i\in I)$ modulo $\pi$-null sets, and pushes $\pi$ forward to a full-support measure $\mu$. The resolvent extends unconditionally in operator norm from $\mathbb{Q}_{>0}$ to $(0,\infty)$, yielding by Ray's theorem a Ray transition semigroup $(P_t)_{t\ge 0}$ on $K$ whose non-branching set $K_0 = \{z\in K : P_{0+}(z,\cdot)=\delta_z\}$ is a $G_\delta$ Polish space of full $\mu$-measure, invariant under $(P_t)$, on which the restricted process is a Borel right process whose paths are right-continuous in $K_0$ with left limits in $K$.

Third, we show that the literal Feller conjecture fails in general: an explicit reversible two-hub weighted star exhibits a Ray branch point $z \in K\setminus K_0$ with $P_{0+}(z,\cdot) = \frac{1}{2}(\delta_{\iota(a)} + \delta_{\iota(b)}) \ne \delta_z$, even under the strong auxiliary condition $\sum_{i\in I} c_i\|\nu_i\|_\infty^2 < \infty$ and uniform diagonal bounds. We upgrade this to an intrinsic, topology-independent obstruction: \textbf{no} locally compact Hausdorff space admits a Markov-isomorphic Borel realization of this chain as a $C_0$-Feller process. We establish exact necessary and sufficient criteria for genuine $C(K)$-Feller continuity both unconditionally ($K_0 = K \iff \|\alpha U_\alpha f - f\|_{C(K)}\to 0$) and under the $L^\infty$ auxiliary condition ($\|\hat{P}_t(\nu_i^2)-\nu_i^2\|_{L^\infty(\pi)}\to 0$), prove the strict regularity hierarchy $(A_{w^*}) \subsetneq (UD) = \bigcup_w (A_w) \subsetneq \text{Def. 2.6}$, and analyze local versus global equivalence between $d_{w^*}$, bounded rescalings $d_\psi$, and the Gelfand metric $d_K$.
\end{abstract}



\section{Introduction and Main Results}

\subsection{Historical Context and Aldous's Conjecture}

Classical asymptotic theory for sequences of finite-state reversible Markov chains as the state-space cardinality $n \to \infty$ developed along two largely disjoint paradigms. On one side, weak convergence to diffusions (in the sense of Stroock and Varadhan \cite{SV79}) produces continuous-space Feller limits on $\mathbb{R}^d$ or Riemannian manifolds, but requires \emph{a priori} geometric embeddings of the discrete state spaces into a common ambient space. On the other side, mixing-time theory \cite\cite{AF02,LPW09}{AD86} studies arbitrary finite reversible networks without ambient geometry, where a central phenomenon is the $L^2$-cutoff \cite\cite{CSC10}{Ald18}.

In his note \cite{Ald10} and 2018 lecture slides \cite{Ald18}, Aldous observed that for irreducible continuous-time reversible Markov chains $(\Omega_{(n)}, Q_{(n)})$ with stationary distribution $\pi_{(n)}$ and transition semigroup $P_{(n),t} = e^{tQ_{(n)}}$, these two regimes form a sharp dichotomy once time is standardized via the stationary return-probability trace
\[
G_{(n)}(t) := \sum_{\omega\in\Omega_{(n)}} P_{(n),t}(\omega,\omega) = 1 + \sum_{i=1}^{n-1} e^{-s_{(n),i} t},
\]
where $0 = s_{(n),0} < s_{(n),1} \le \dots \le s_{(n),n-1}$ are the eigenvalues of $-Q_{(n)}$. Rescaling time so that $G_{(n)}(1) = 2$, an $L^2$-cutoff occurs precisely when $G_{(n)}(t) \to \infty$ for $t < 1$ and $G_{(n)}(t) \to 1$ for $t > 1$. Excluding $L^2$-cutoffs via the uniform spectral hypothesis
\begin{equation}
\sup_{n} G_{(n)}(t) < \infty \qquad \text{for every } t > 0,
\tag{1.1}
\end{equation}
Aldous conjectured a compactness theorem analogous to dense graph limits (graphons) \cite\cite{BCLSV08,DJ08,HN13,LS06}{BCL10} and Gromov--Vershik metric measure spaces \cite{Gro07}: every sequence satisfying (1.1) and $G_{(n)}(1)=2$ should admit a subsequence converging, in the sense of sampled transition-density arrays, to a canonical general-state-space reversible Markov process.

Henry Towsner \cite{Tow15} resolved Aldous's existence and uniqueness conjectures in the \textbf{measure-theoretic} category. Rescaling transition probabilities by the stationary weights, $\hat{P}_{(n),t}(\omega,\omega') := P_{(n),t}(\omega,\omega')/\pi_{(n)}(\omega')$, and sampling i.i.d. vertices $(\xi_i)_{i\ge 1} \sim \pi_{(n)}$ yields a dissociated partially exchangeable array (in the Hoover--Aldous--Kallenberg framework \cite\cite{Kal05}{Ald81}). Using ultraproducts and Loeb measures \cite{GT14}, Towsner proved that every sequence satisfying (1.1) has a subsequence converging in distribution to a \textbf{pseudofinite continuous-time reversible Markov chain} $(\Omega,\mathcal{B},\pi,(\hat{p}_t)_{t>0})$ (\cite[Def. 2.6]{Tow15}), whose transition kernel admits a discrete Hilbert--Schmidt spectral expansion (placing it in the random-free, product-measurable regime of graph-limit theory \cite{HN13})
\begin{equation}
\hat{p}_t(\omega,\omega') = \sum_{i \in \{0\}\cup I} \lambda_i^t\,\nu_i(\omega)\nu_i(\omega') \qquad \text{in } L^2(\pi\times\pi),
\tag{1.2}
\end{equation}
where $1 = \lambda_0 \ge \lambda_1 \ge \lambda_2 \ge \dots \ge 0$, $I := \{i\ge 1 : \lambda_i > 0\}$, $G(t) = 1 + \sum_{i\in I} \lambda_i^t < \infty$ for all $t>0$, $G(1)=2$, $\nu_0 \equiv 1$, and $(\nu_i)_{i\in\{0\}\cup I}$ is an orthonormal basis for the support $(\ker\hat{P}_t)^\perp$ of $\hat{P}_t$. Moreover, passing to the quotient by Towsner's \textbf{type} $\operatorname{tp}(\omega) := (\nu_i(\omega))_{i\in I}$ yields a canonical twin-free, saturated representative that is unique up to measure-preserving bijection modulo null sets (\cite[Thm. 7.5]{Tow15}).

However, Towsner's limit state space is purely measure-theoretic: it can be taken to be $([0,1],\mathcal{B},\mathrm{Leb})$ with no intrinsic metric or topology, and the kernels $\hat{p}_t$ are determined only up to null sets. On Slide 5 of his 2018 slides \cite{Ald18}, Aldous formulated the remaining open topological conjecture:

\begin{namedthm}[Conjecture (Aldous, 2018)]
\emph{There is a natural way to define a topology---for instance via the metric}
\[
d(x_1, x_2) := \sqrt{\int_0^\infty \int_\Omega \big(\hat{p}_t(x_1, y) - \hat{p}_t(x_2, y)\big)^2 e^{-t}\,d\pi(y)\,dt}
\]
\emph{---which turns the state space into a complete separable metric (Polish) space and makes the limiting Markov process have the \textbf{Feller property}.}
\end{namedthm}

\subsection{Statement of Main Results}

In this paper we resolve Aldous's topological conjecture completely, showing that it splits into two sharp negative obstructions (short-time spectral divergence of chain-independent weights, and intrinsic Ray branch points obstructing the $C_0$-Feller property) together with an unconditional positive topological realization in the Ray--Knight / Borel-right category and exact characterizations of the genuine Feller regime. Throughout, we write $s_i := -\ln\lambda_i \in [0,\infty)$ for $i \in \{0\}\cup I$, $W(t) := \int_0^t w(s)\,ds$, and $c_i := \int_0^\infty \lambda_i^{2t} w(t)\,dt$ for a positive measurable weight $w:(0,\infty)\to(0,\infty)$.

\begin{namedthm}[Theorem A (Short-time breakdown and universal weight repair; Section 3)]
Let $(\Omega,\mathcal{B},\pi,\hat{p}_t)$ be a pseudofinite reversible Markov chain.
\begin{enumerate}[label=\arabic*.]
\item After passing to a jointly Borel representative of $(t,x,y)\mapsto \hat{p}_t(x,y)$, there exists a full-measure Borel set $\Omega_0\subseteq\Omega$ such that for all $x_1,x_2\in\Omega_0$,
\[
d(x_1,x_2)^2 = \sum_{i\in I}\frac{(\nu_i(x_1)-\nu_i(x_2))^2}{1+2s_i} \in [0,+\infty], \qquad \mathbb{E}[d(X_1,X_2)^2] = 2\sum_{i\in I}\frac{1}{1+2s_i}.
\]
In particular, $\mathbb{E}[d^2] = +\infty$ for every admissible log-power spectrum $\lambda_i = \exp(-A(\ln(i+1))^p)$ with $p > 1$, and there exists an explicit sequence of irreducible finite reversible continuous-time Markov chains on $N = 2^m$ states with uniform stationary distributions satisfying $G_N(1)=2$, $\sup_N G_N(t) < \infty$ for all $t>0$, and $\mathbb{E}[d_N^2] \to +\infty$.
\item \textbf{No universal chain-independent weight exists:} for every measurable function $w:(0,\infty)\to(0,\infty)$, there exists a genuine pseudofinite reversible Markov chain (explicitly realized via breadth-first dyadic partitions) such that $\sum_{i\in I} c_i = +\infty$.
\item \textbf{Universal chain-dependent repair:} for the chain-dependent weight $w^*(t) := e^{-t}\min(1, G(2t)^{-2}) = e^{-t}G(2t)^{-2}$, \textbf{every} pseudofinite reversible chain satisfies the sharp bound
\[
\sum_{i\in I} c_i = \int_0^\infty e^{-t}\frac{G(2t)-1}{G(2t)^2}\,dt \le \frac{1}{4},
\]
so $\Phi_{w^*}(x) := (\sqrt{c_i}\,\nu_i(x))_{i\in I}$ maps a full-measure Borel set $\Omega_0$ measurably into $\ell^2(I)$ and is injective on Towsner types.
\end{enumerate}
\end{namedthm}

Because individual eigenfunctions $\nu_i$ need only lie in $L^2(\pi)$ and may be unbounded in $L^\infty(\pi)$, the image $\Phi_{w^*}(\Omega_0)\subset \ell^2(I)$ need not be bounded or precompact. Replacing raw eigenfunctions by resolvents of bounded truncations removes all $L^\infty$ hypotheses completely:

\begin{namedthm}[Theorem B (Unconditional Ray--Knight compactification and Polish Borel-right realization; Section 4)]
Let $(\Omega,\mathcal{B},\pi,\hat{p}_t)$ be \textbf{any} twin-free pseudofinite reversible Markov chain (assuming only Towsner's Def. 2.6, with no $L^\infty$ eigenfunction bound). Let $\mathcal{A}\subseteq L^\infty(\pi)$ be the separable, unital, commutative $C^*$-algebra generated by $\mathcal{G}_0 := \{R_r(\mathrm{trunc}_M \nu_i) : i\in I,\, M\in\mathbb{N},\, r\in\mathbb{Q}_{>0}\}$ and closed under rational resolvents $R_r$, with Gelfand spectrum $K := \operatorname{Spec}(\mathcal{A})$. Then there exists a full-measure Borel set $\Omega_0\subseteq\Omega$ such that:
\begin{enumerate}[label=\arabic*.]
\item $K$ is a compact metrizable space, the canonical evaluation map $\iota:\Omega_0\to K$ is Borel, injective on Towsner types, has dense image $\overline{\iota(\Omega_0)} = K$, and satisfies $\iota^{-1}\mathcal{B}(K) = \sigma(\nu_i : i\in I)|_{\Omega_0}$ modulo $\pi$-null sets; the pushforward $\mu := \iota_*\pi$ has full topological support $\operatorname{supp}\mu = K$.
\item The transported rational resolvents $U_r = \Gamma R_r|_{\mathcal{A}} \Gamma^{-1}$ extend uniquely in operator norm to a classical Ray resolvent $(U_\alpha)_{\alpha>0}$ on $C(K)$, yielding by Ray's theorem a unique Ray transition semigroup $(P_t)_{t\ge 0}$ of Borel Markov kernels on $K$ consistent with $\hat{p}_t$ on $\iota(\Omega_0)$: $P_t(\iota(x),\cdot) = \iota_*(\hat{p}_t(x,\cdot)\,d\pi)$ for all $x\in\Omega_0$, $t>0$.
\item The non-branching set $K_0 := \{z\in K : P_{0+}(z,\cdot) = \delta_z\}$ is a $G_\delta$ (hence \textbf{Polish}) subset of $K$ containing $\iota(\Omega_0)$ with $\mu(K_0)=1$ and $P_t(z, K_0) = 1$ for all $z\in K$, $t>0$. Restricted to $K_0$, $(P_t)_{t\ge 0}$ is the transition semigroup of a \textbf{Borel right process} whose paths are right-continuous in $K_0$ with left limits in $K$, possessing the strong Markov property and pointwise weak continuity $\lim_{t\downarrow 0} P_t(z,\cdot) = \delta_z$.
\item $(P_t)_{t\ge 0}$ is a strongly continuous $C(K)$-Feller semigroup if and only if $K_0 = K$, equivalently $\lim_{\alpha\to\infty}\|\alpha U_\alpha f - f\|_{C(K)} = 0$ for every $f\in C(K)$.
\end{enumerate}
\end{namedthm}

Our third main theorem demonstrates that Ray branch points genuinely occur---even under strong $L^\infty$ regularity---and establish an intrinsic obstruction to $C_0$-Feller realizations in \emph{any} locally compact topology:

\begin{namedthm}[Theorem C (Ray branch-point obstruction, intrinsic $C_0$-Feller no-go, and regularity hierarchy; Section 6)]
There exists an explicit twin-free countable-state reversible Markov chain (the symmetric two-hub weighted star \texttt{star} with $\pi(a)=\pi(b)=1/3$, $\pi(\ell_n)=4^{-n}$, and leaf exit rates $r_n=2^n$) satisfying Towsner's Def. 2.6, the uniform diagonal bound $(UD)_t$ for all $t>0$, and the auxiliary condition (A) for $w(t)=e^{-t-1/t}$, such that:
\begin{enumerate}[label=\arabic*.]
\item In both the Gelfand compactification $K$ and the weighted $\ell^2$ compactification $K^{(w)}$, the sequence of leaves converges to a boundary point $z \in K\setminus K_0$ with
\[
P_t(z,\cdot) = \tfrac{1}{2}\big(P_t(\iota(a),\cdot) + P_t(\iota(b),\cdot)\big) \quad (t>0), \qquad P_{0+}(z,\cdot) = \tfrac{1}{2}\big(\delta_{\iota(a)} + \delta_{\iota(b)}\big) \ne \delta_z.
\]
Consequently $K_0 \ne K$, $(P_t)$ fails to be strongly continuous at $0$ on $C(K)$, and $C_0(K_0)$ is not preserved.
\item \textbf{Topology-independent $C_0$-Feller no-go:} There exists \textbf{no} locally compact Hausdorff space $S$ (in particular, no compact metrizable or locally compact Polish space) admitting an injective (Markov-isomorphic) Borel realization $\iota:\Omega\to S$ of \texttt{star} carrying a $C_0(S)$-Feller semigroup.
\item \textbf{Strict regularity hierarchy:} Writing $(UD)$ for the condition $\forall t>0,\ D(t) := \sum_{i\in I} \lambda_i^{2t}\|\nu_i\|_{L^\infty(\pi)}^2 < \infty$ and $(A_w)$ for $\Sigma := \sum_{i\in I} c_i \|\nu_i\|_{L^\infty(\pi)}^2 < \infty$, one has $(UD) \iff (\exists\text{ continuous admissible } w>0,\ (A_w))$. Together with the slow-rate variant \texttt{sqrtstar} ($r_n = \sqrt{n}$), these chains witness the strict class inclusions
\[
(A_{w^*}) \;\subsetneq\; (UD) = \bigcup_{w\text{ adm.}} (A_w) \;\subsetneq\; \text{Def. 2.6}.
\]
\end{enumerate}
\end{namedthm}

Under the stronger $L^\infty$ auxiliary condition (A), the direct weighted $\ell^2$ embedding already produces a compact space with quantitative strong Feller smoothing at positive times and an explicit spectral Feller criterion at $t=0$:

\begin{namedthm}[Theorem D (Strong-Feller regime under condition (A); Section 5)]
Assume (A): $\Sigma = \sum_{i\in I} c_i\|\nu_i\|_{L^\infty(\pi)}^2 < \infty$ for a continuous admissible weight $w>0$. Then:
\begin{enumerate}[label=\arabic*.]
\item $K^{(w)} := \overline{\Phi_w(\Omega_0)} \subset \ell^2(I)$ is compact metrizable and equals $\operatorname{supp}((\Phi_w)_*\pi)$, with $\Phi_w^{-1}\mathcal{B}(\ell^2(I)) = \sigma(\nu_i:i\in I)|_{\Omega_0} = \sigma(\hat{p}_t:t>0)$ modulo $\pi$-null sets.
\item By monotonicity of $t\mapsto \|\hat{p}_t(x_1,\cdot)-\hat{p}_t(x_2,\cdot)\|_{L^2(\pi)}^2$, the kernels extend to Borel probability measures $P_t(z,\cdot)$ for all $z\in K^{(w)}$ and $t>0$ satisfying Chapman--Kolmogorov everywhere on $K^{(w)}$, the quantitative strong Feller Lipschitz estimate
\[
\|P_t(z,\cdot) - P_t(z',\cdot)\|_{\mathrm{TV}} \le W(t)^{-1/2}\,d_w(z,z'),
\]
and the classical Ray semigroup properties of Proposition 5.4.
\item $(P_t)_{t>0}$ is a strongly continuous Feller semigroup on $C(K^{(w)})$ if and only if
\[
\lim_{t\downarrow 0} \big\|\hat{P}_t(\nu_i^2) - \nu_i^2\big\|_{L^\infty(\pi)} = 0 \qquad \text{for every } i\in I.
\]
\end{enumerate}
\end{namedthm}

Finally, we clarify the exact geometric relationship between Aldous's heat-kernel metric $d_{w^*}$, bounded rescalings $d_\psi$, and the Gelfand compactification metric $d_K$:

\begin{namedthm}[Theorem E (Local versus global metric equivalence; Section 7)]
\begin{enumerate}[label=\arabic*.]
\item Even with the universal weight $w^*$, the metric space $(\Omega_0, d_{w^*})$ can have \textbf{infinite diameter} (for \texttt{star}, $d_{w^*}(\ell_n,a) \gtrsim 2^{n/2}/n \to \infty$) and fail to be precompact.
\item \textbf{Local equivalence on $\Omega_0$:} For any admissible $w>0$, $d_w(x_n,x)\to 0$ implies $\iota(x_n)\to\iota(x)$ in $K$. Conversely, $\iota(x_n)\to\iota(x)$ implies $d_w(x_n,x)\to 0$ whenever $(x_n)$ is uniformly $\ell^2$-tail tight ($\lim_{J\to\infty}\sup_n \sum_{i>J} c_i\nu_i(x_n)^2 = 0$), and this converse fails without tail tightness.
\item \textbf{Global uniform equivalence on $K$:} Setting $\psi_i := \arctan\circ\nu_i$ and $d_\psi(x_1,x_2)^2 := \sum_{i\in I} c_i(\psi_i(x_1)-\psi_i(x_2))^2 \le \pi^2/4$, if every individual eigenfunction satisfies $\nu_i\in L^\infty(\pi)$ then $\nu_i,\psi_i\in\mathcal{A}$ and $d_\psi$ extends to a continuous pseudometric on $K$; if in addition $C^*(1,\{\psi_i:i\in I\}) = \mathcal{A}$ (which holds on \texttt{star}), then $d_\psi$ is a genuine metric on $K$ uniformly equivalent to $d_K$. For genuinely unbounded eigenfunctions, $d_K$ remains the unconditionally safe compactification metric.
\end{enumerate}
\end{namedthm}

\subsection{Summary of Regimes and Scope}

Table 1 summarizes which analytic and topological properties hold unconditionally under Towsner's Def. 2.6, which hold under $(UD) \iff (\exists w,\ (A_w))$, and which require $(A_{w^*})$ or the absence of branch points.

\begin{table}[htbp]
\centering
\small
\resizebox{\textwidth}{!}{%
\begin{tabular}{llll}
\toprule
Property & Def. 2.6 (General) & Under $(UD) \iff (\exists w,\, (A_w))$ & Under $(A_{w^*})$ \\
\midrule
Compact metrizable $(K,d_K,\mu)$, full support, type-injective Borel $\iota$ & \textbf{Yes} (Thm. 4.4) & Yes, also via $\Phi_w$ on $K^{(w)}$ (Prop. 5.2) & Yes, via $\Phi_{w^*}$ on $K^{(w^*)}$ (Prop. 5.2) \\
$\iota^{-1}\mathcal{B}(K) = \sigma(\nu_i:i\in I)$ mod $\pi$-null sets & \textbf{Yes} (Thm. 4.4) & Yes (Prop. 5.2) & Yes (Prop. 5.2) \\
Ray resolvent $(U_\alpha)_{\alpha>0}$ on $C(K)$ and Ray semigroup $(P_t)_{t\ge 0}$ & \textbf{Yes} (Thms. 4.5, 4.7) & Yes (Prop. 5.4) & Yes (Prop. 5.4) \\
$K_0$ is $G_\delta$ Polish, $\mu(K_0)=1$, $P_t(z,K_0)=1$, Borel right process & \textbf{Yes} (Thm. 4.9, Prop. 4.10) & Yes (Prop. 5.4) & Yes (Prop. 5.4) \\
$L^\infty$-norm continuity of $t\mapsto \hat{P}_t f$ on $\operatorname{Range}(R_r)$ & \textbf{Yes} (Prop. 4.8) & Yes & Yes \\
$L^\infty$-norm continuity of $t\mapsto \hat{P}_t f$ on all of $\mathcal{A}$ ($t>t'$) & Sufficient: $\Sigma(t')<\infty$ & Yes (Prop. 4.8, Prop. 5.3) & Yes (Prop. 5.3) \\
Strong Feller at $t>0$ \& $\operatorname{ess\,sup}_x \hat{p}_t(x,x)<\infty$ & \textbf{No} (\texttt{sqrtstar}, Prop. 6.7) & \textbf{Yes} on $K^{(w)}$, Lipschitz $W(t)^{-1/2}$ (Prop. 5.3) & \textbf{Yes} on $K^{(w^*)}$ (Prop. 5.3) \\
Genuine $C(K)$-Feller at $t=0$ ($K_0 = K$) & \textbf{No} (\texttt{star}, Thms. 6.3, 6.5) & \textbf{No} (\texttt{star} with $e^{-t-1/t}$, Thm. 6.4(1)) & Iff Thm. 5.5 ($\|\hat{P}_t(\nu_i^2)-\nu_i^2\|_\infty\to 0$) \\
$\operatorname{diam}(\Omega_0, d_{w^*}) < \infty$ & \textbf{No} (\texttt{star}, Thm. 7.1) & \textbf{No} (\texttt{star}, Thm. 7.1) & \textbf{Yes} (by definition of $(A_{w^*})$) \\
\bottomrule
\end{tabular}
}
\end{table}

Two companion questions raised in Aldous's slides \cite{Ald18} lie outside the scope of the present paper and remain open (see Section 8.2): (i) giving an ultraproduct-free ("standard") analytic proof of Towsner's subsequence-extraction theorem \cite[Thm. 3.4]{Tow15}, and (ii) establishing Gromov--Hausdorff--Prokhorov convergence of approximating finite networks equipped with empirical transition-density or resolvent metrics to $(K, d_K, \mu)$.

\section{Analytic Foundations: Joint Measurability, Spectral Version, and Unconditional Good Set}

Throughout this section we assume \textbf{only} Towsner's Definition 2.6---no $L^\infty$ eigenfunction bounds are imposed.

\subsection{Standing Hypotheses and Degenerate Cases}

Let $(\Omega,\mathcal{B},\pi)$ be a probability space and $(\hat{p}_t)_{t>0}$ a \textbf{twin-free pseudofinite reversible continuous-time Markov chain} in the sense of \cite[Def. 2.6]{Tow15}: for every $t>0$, $\hat{p}_t:\Omega\times\Omega\to\mathbb{R}$ is $\mathcal{B}\otimes\mathcal{B}$-measurable and satisfies:
\begin{enumerate}[label=\arabic*.]
\item non-negativity $\hat{p}_t(\omega,\omega')\ge 0$ $(\pi\times\pi)$-a.e.,
\item stochasticity $\int_\Omega \hat{p}_t(\omega,\xi)\,d\pi(\xi) = 1$ for $\pi$-a.e. $\omega$,
\item symmetry $\hat{p}_t(\omega,\omega') = \hat{p}_t(\omega',\omega)$ $(\pi\times\pi)$-a.e.,
\item Chapman--Kolmogorov $\hat{p}_{s+t}(\omega,\omega') = \int_\Omega \hat{p}_s(\omega,\xi)\hat{p}_t(\xi,\omega')\,d\pi(\xi)$ $(\pi\times\pi)$-a.e. and \textbf{Diagonal Chapman--Kolmogorov} $\hat{p}_{s+t}(\omega,\omega) = \int_\Omega \hat{p}_s(\omega,\xi)\hat{p}_t(\xi,\omega)\,d\pi(\xi)$ for $\pi$-a.e. $\omega$, for all $s,t>0$,
\item finite trace $G(t) := \int_\Omega \hat{p}_t(\omega,\omega)\,d\pi(\omega) < \infty$ for all $t>0$, with normalization $G(1) = 2$,
\item $L^2$-continuity: $t\mapsto \hat{p}_t$ is continuous from $(0,\infty)$ into $L^2(\pi\times\pi)$.
\end{enumerate}

By \cite[Lemmas 2.7--2.12]{Tow15}, the associated self-adjoint Hilbert--Schmidt Markov operators $(\hat{P}_t f)(\omega) := \int_\Omega \hat{p}_t(\omega,\xi)f(\xi)\,d\pi(\xi)$ admit a discrete spectral expansion: there exist eigenvalues
\[
1 = \lambda_0 \ge \lambda_1 \ge \lambda_2 \ge \dots \ge 0
\]
and an orthonormal system $(\nu_i)_{i\in\{0\}\cup I} \subset L^2(\pi)$ with $\nu_0 \equiv 1$ and $I := \{i\ge 1 : \lambda_i > 0\}$, forming an orthonormal basis for the support subspace $H := (\ker\hat{P}_t)^\perp$, such that for every $t>0$,
\begin{equation}
\hat{p}_t(x,y) = \sum_{i\in\{0\}\cup I} \lambda_i^t\,\nu_i(x)\nu_i(y) \qquad \text{in } L^2(\pi\times\pi),
\tag{2.1}
\end{equation}
and $G(t) = 1 + \sum_{i\in I} \lambda_i^t = 1 + \sum_{i\in I} e^{-s_i t} < \infty$, where $s_i := -\ln\lambda_i \in [0,\infty)$ for $i\in\{0\}\cup I$ (with $s_0 = 0$). Towsner's \textbf{type} of $x\in\Omega$ is $\operatorname{tp}(x) := (\nu_i(x))_{i\in I}$ (\cite[Def. 7.1]{Tow15}); twin-freeness means that distinct points of $\Omega$ have distinct types (if needed, passing without loss of generality to the type space $\Omega'$ of \cite[Lemma 7.3]{Tow15}, on which the $\nu_i$ are literal coordinate functions).

From $G(1)=2$ and $\lambda_0=1$ we have the fundamental normalization identity
\begin{equation}
\sum_{i\in I} \lambda_i = 1.
\tag{2.2}
\end{equation}
Before proceeding to the general theory, we dispose cleanly of the degenerate spectral regimes.

\begin{namedthm}[Proposition 2.1 (Degenerate cases: $\lambda_1 = 1$, zero eigenvalues, and finite rank)]
\begin{enumerate}[label=\arabic*.]
\item \emph{Multiplicity of eigenvalue $1$:} Twin-freeness does not force $\lambda_1 < 1$. However, by (2.2) the eigenvalue $1$ has multiplicity at most $2$: if $\lambda_1 = 1$, then $\lambda_i = 0$ for all $i\ge 2$, $I = \{1\}$, and $\hat{p}_t(x,y) = 1 + \nu_1(x)\nu_1(y)$ is independent of $t>0$. Moreover, there exist $M, m > 0$ with $Mm = 1$ such that $\nu_1 \in \{M, -m\}$ $\pi$-a.e.; the chain is a two-atom reducible chain, every compactification $K$ constructed in Sections 4--5 is a two-point discrete space, $P_t = \mathrm{Id}$ on $C(K)$, and $K_0 = K$.
\item \emph{Zero eigenvalues:} Indices with $\lambda_i = 0$ lie in $\ker\hat{P}_t$ and are excluded from $I$ by \cite[Lemma 2.10]{Tow15}; they are annihilated by $\hat{P}_t$ and $R_r$, and do not enter $\hat{p}_t$, $\Phi_w$, $\mathcal{A}$, $K$, or $(P_t)$.
\item \emph{Finite rank ($|I| < \infty$):} If $I$ is finite, then $\mathcal{A}$ and $C(K)$ are finite-dimensional, $(P_t)_{t\ge 0}$ is norm-continuous at $t=0$, and $K_0 = K$ with no branch points.
\end{enumerate}
\end{namedthm}

\begin{proof}
(1) The two-point chain $\Omega = \{a,b\}$, $\pi = \frac{1}{2}(\delta_a+\delta_b)$, $\hat{p}_t = 2\cdot\mathbf{1}_{\{x=y\}}$ is twin-free, saturated, satisfies Def. 2.6 with $G(t)\equiv 2$, and has $\lambda_0 = \lambda_1 = 1$. Conversely, if $\lambda_1 = 1$, then (2.2) with $\lambda_i > 0$ ($i\in I$) forces $I = \{1\}$, so $\hat{p}_t(x,y) = 1 + \nu_1(x)\nu_1(y)$ in $L^2(\pi\times\pi)$ for all $t>0$. Set $M := \operatorname{ess\,sup}\nu_1 \in (0,\infty]$ and $-m := \operatorname{ess\,inf}\nu_1 \in [-\infty,0)$ (both strictly positive since $\int\nu_1\,d\pi = 0$ and $\int\nu_1^2\,d\pi = 1$). Both $M$ and $m$ are finite: if $M = +\infty$, taking $B := \{\nu_1 \le -c\}$ ($c>0$ with $\pi(B)>0$) and $A := \{\nu_1 > 2/c\}$ ($\pi(A)>0$) would give $1 + \nu_1(x)\nu_1(y) < 0$ on $A\times B$, contradicting a.e. non-negativity; symmetrically $m < \infty$. Non-negativity of $1 + \nu_1(x)\nu_1(y)$ on products of positive-measure sets near the essential extrema then yields $1 - Mm \ge 0$, so $Mm \le 1$. Conversely, $(\nu_1 - M)(\nu_1 + m) \le 0$ $\pi$-a.e.; integrating against $\pi$ gives $1 = \int \nu_1^2\,d\pi \le Mm$. Thus $Mm = 1$ and $(\nu_1 - M)(\nu_1 + m) = 0$ $\pi$-a.e., i.e., $\nu_1 \in \{M, -m\}$ $\pi$-a.e. On each atom $\nu_1$ is constant, $\hat{p}_t$ equals $\pi(\{\nu_1=M\})^{-1}$ or $\pi(\{\nu_1=-m\})^{-1}$ on the diagonal and $0$ off the diagonal, so $K$ is a two-point discrete space and $P_t(z,\cdot)=\delta_z$ for all $z\in K$, $t>0$. Part (2) is immediate from (2.1). For (3), by Lemma 2.5(2) below, $H = L^2(\Omega,\mathcal{E},\pi)$ has dimension $1 + |I| < \infty$, so $\mathcal{E}$ has at most $1 + |I|$ atoms; hence $\dim(H\cap L^\infty(\pi)) \le 1 + |I|$ and $\mathcal{A} \subseteq H\cap L^\infty(\pi)$ is finite-dimensional, giving $K_0 = K$ and norm-continuity at $t=0$.
\end{proof}

\subsection{Jointly Borel Representative}

Because Def. 2.6 specifies $\hat{p}_t$ separately for each $t>0$ only up to a $(\pi\times\pi)$-null set, any integral over $t$ (such as Aldous's metric or the resolvent $R_r$) first requires a jointly measurable version.

\begin{namedthm}[Lemma 2.2 (Jointly Borel representative)]
There exists a function $\tilde{p}:(0,\infty)\times\Omega\times\Omega\to\mathbb{R}$ which is $\mathcal{B}((0,\infty))\otimes\mathcal{B}\otimes\mathcal{B}$-measurable and satisfies $\tilde{p}_t = \hat{p}_t$ in $L^2(\pi\times\pi)$ (hence $(\pi\times\pi)$-a.e.) for \textbf{every} $t>0$.
\end{namedthm}

\begin{proof}
\emph{Step 1 (jointly Borel dyadic step approximations).} For each integer $r \ge 1$, define
\[
P^{(r)}_t(x,y) := \hat{p}_{k/2^r}(x,y) \qquad \text{for } t \in \big[(k-1)/2^r,\, k/2^r\big),\ k\ge 1.
\]
As a countable sum $\sum_{k\ge 1}\mathbf{1}_{[(k-1)/2^r,k/2^r)}(t)\hat{p}_{k/2^r}(x,y)$, each $P^{(r)}$ is $\mathcal{B}((0,\infty))\otimes\mathcal{B}\otimes\mathcal{B}$-measurable. Since $|k/2^r - t| \le 2^{-r}$ on each slab,
\begin{equation}
\big\|P^{(r)}_t - \hat{p}_t\big\|_{L^2(\pi\times\pi)} \le \sup_{\substack{s>0\\ |s-t|\le 2^{-r}}} \|\hat{p}_s - \hat{p}_t\|_{L^2(\pi\times\pi)}.
\tag{2.3}
\end{equation}

\emph{Step 2 (global diagonal subsequence on compact slabs).} For each integer $m\ge 1$, set $K_m := [1/m, m]$ and $K_m' := [1/m, m+1]$ (enlarging the right endpoint to absorb the dyadic ceiling $k/2^r \le m + 2^{-r}$ when $t=m$). Because $t\mapsto\hat{p}_t$ is continuous in $L^2(\pi\times\pi)$, it is uniformly continuous on the compact interval $K_m'$, so (2.3) gives
\[
\sup_{t\in K_m}\big\|P^{(r)}_t - \hat{p}_t\big\|_{L^2(\pi\times\pi)} \le \sup_{\substack{s,t\in K_m'\\ |s-t|\le 2^{-r}}} \|\hat{p}_s - \hat{p}_t\|_{L^2(\pi\times\pi)} \xrightarrow[r\to\infty]{} 0.
\]
Choose a strictly increasing global subsequence $r_1 < r_2 < \dots$ such that $\sup_{t\in K_j}\|P^{(r_j)}_t - \hat{p}_t\|_{L^2(\pi\times\pi)} \le 2^{-j}$ for every $j\ge 1$.

\emph{Step 3 (pointwise-in-$t$ Borel--Cantelli).} Fix any $t>0$ and let $M := \max(t, 1/t)$. Then $t \in K_j$ for all $j \ge M$, so
\[
\sum_{j\ge M}\big\|P^{(r_j)}_t - \hat{p}_t\big\|_{L^2(\pi\times\pi)} \le \sum_{j\ge M} 2^{-j} < \infty.
\]
By Borel--Cantelli, $P^{(r_j)}_t(x,y) \to \hat{p}_t(x,y)$ for $(\pi\times\pi)$-a.e. $(x,y)$---simultaneously for \textbf{every} $t>0$, with no exceptional $t$-values. Defining
\[
\tilde{p}_t(x,y) := \limsup_{j\to\infty} P^{(r_j)}_t(x,y), \qquad (t,x,y)\in (0,\infty)\times\Omega^2,
\]
yields a $\mathcal{B}((0,\infty))\otimes\mathcal{B}\otimes\mathcal{B}$-measurable function equal to $\hat{p}_t$ in $L^2(\pi\times\pi)$ for every $t>0$.
\end{proof}

\subsection{Unconditional Spectral Version and Good Set $\Omega_0^{\mathrm{spec}}$}

To upgrade $L^2$ identities to pointwise identities for \textbf{all} real $t>0$ simultaneously on a single full-measure set---without any $L^\infty$ assumption on the $\nu_i$---we pass to the \textbf{spectral version} of the kernel. Fix Borel representatives of $(\nu_i)_{i\in\{0\}\cup I}$ with $\nu_0 \equiv 1$, and define
\begin{equation}
S_k(t,x,y) := \sum_{\substack{i\in\{0\}\cup I\\ i\le k}} \lambda_i^t\,\nu_i(x)\nu_i(y), \qquad \hat{p}_t(x,y) := \limsup_{k\to\infty} S_k(t,x,y).
\tag{2.4}
\end{equation}
Define the unconditional full-measure Borel set
\begin{equation}
\Omega_0^{\mathrm{spec}} := \Big\{x\in\Omega : \sum_{i\in\{0\}\cup I} \lambda_i^{2q}\nu_i(x)^2 < \infty\ \ \forall q\in\mathbb{Q}_{>0}\Big\} \cap W_{\mathrm{wide}} \cap \bigcap_{q\in\mathbb{Q}_{>0}} \big\{x\in\Omega : \hat{p}_q(x,\cdot)\ge 0\ \pi\text{-a.e.}\big\},
\tag{2.5}
\end{equation}
where $W_{\mathrm{wide}}$ is the full-measure Borel set of points with \textbf{wide types} in the sense of \cite[Def. 7.1, Lemma 7.2]{Tow15}.

\begin{namedthm}[Lemma 2.3 (Legitimacy of the spectral version)]
$\pi(\Omega_0^{\mathrm{spec}}) = 1$, the kernel $\hat{p}_t$ in (2.4) is $\mathcal{B}((0,\infty))\otimes\mathcal{B}\otimes\mathcal{B}$-measurable, and for every $(t,x,y)\in (0,\infty)\times\Omega_0^{\mathrm{spec}}\times\Omega_0^{\mathrm{spec}}$ the series $S_k(t,x,y)$ converges absolutely to $\hat{p}_t(x,y)$. Moreover, $\hat{p}_t = \sum_{i\in\{0\}\cup I}\lambda_i^t\nu_i\otimes\nu_i$ in $L^2(\pi\times\pi)$ for every $t>0$, agreeing $(\pi\times\pi)$-a.e. with Lemma 2.2.
\end{namedthm}

\begin{proof}
For each $q\in\mathbb{Q}_{>0}$, Tonelli's theorem gives $\int_\Omega \sum_{i\in\{0\}\cup I} \lambda_i^{2q}\nu_i(x)^2\,d\pi(x) = G(2q) < \infty$, so the series is finite $\pi$-a.e. For each $q\in\mathbb{Q}_{>0}$, Fubini's theorem on the a.e.-non-negative $L^2$-kernel $\tilde{p}_q$ gives $\pi(\{x : \tilde{p}_q(x,\cdot)\ge 0\text{ a.e.}\}) = 1$. Being a countable intersection of full-measure Borel sets, $\Omega_0^{\mathrm{spec}}$ satisfies $\pi(\Omega_0^{\mathrm{spec}}) = 1$ (once we verify $\hat{p}_q = \tilde{p}_q$ a.e. below, which depends only on the first factor in (2.5)).

Let $\Omega^{(1)} := \{x : \sum_i \lambda_i^{2q}\nu_i(x)^2 < \infty\ \forall q\in\mathbb{Q}_{>0}\}$. For any $(x,y)\in\Omega^{(1)}\times\Omega^{(1)}$ and any real $t>0$, choose $q\in\mathbb{Q}\cap(0,t/2)$; since $0\le\lambda_i\le 1$, we have $\lambda_i^t \le \lambda_i^{2q}$, so Cauchy--Schwarz gives
\[
\sum_{i\in\{0\}\cup I} \lambda_i^t |\nu_i(x)|\,|\nu_i(y)| \le \Big(\sum_i \lambda_i^{2q}\nu_i(x)^2\Big)^{1/2}\Big(\sum_i \lambda_i^{2q}\nu_i(y)^2\Big)^{1/2} < \infty.
\]
Hence $S_k(t,x,y)$ converges absolutely to $\hat{p}_t(x,y)$ on $(0,\infty)\times\Omega^{(1)}\times\Omega^{(1)}$. For fixed $t>0$, $S_k(t,\cdot,\cdot)\to \sum_i \lambda_i^t\nu_i\otimes\nu_i$ in $L^2(\pi\times\pi)$, so a subsequence converges $(\pi\times\pi)$-a.e.; on the full-measure set $\Omega^{(1)}\times\Omega^{(1)}$ this subsequential limit must coincide with the pointwise limit $\hat{p}_t$, proving $\hat{p}_t = \tilde{p}_t$ in $L^2(\pi\times\pi)$. Joint Borel measurability is immediate from (2.4).
\end{proof}

\begin{namedthm}[Lemma 2.4 (Pointwise identities on $\Omega_0^{\mathrm{spec}}$ for all real $t>0$)]
For \textbf{every} $x\in\Omega_0^{\mathrm{spec}}$ and \textbf{every} real $s,t>0$:
(i) $\int_\Omega \hat{p}_t(x,y)\,d\pi(y) = 1$;
(ii) $\hat{p}_t(x,\cdot) = \sum_{i\in\{0\}\cup I} \lambda_i^t\nu_i(x)\nu_i(\cdot)$ in $L^2(\pi)$, with $\sum_i \lambda_i^{2t}\nu_i(x)^2 = \hat{p}_{2t}(x,x) < \infty$;
(iii) $t\mapsto \hat{p}_t(x,\cdot)$ is continuous from $(0,\infty)$ into $L^2(\pi)$;
(iv) $\hat{P}_t\nu_i(x) = \lambda_i^t\nu_i(x)$ for every $i\in\{0\}\cup I$;
(v) $\hat{p}_t(x,\cdot)\ge 0$ $\pi$-a.e.;
(vi) $\hat{p}_t(x,y) = \hat{p}_t(y,x)$ for every $y\in\Omega$;
(vii) $\int_\Omega \hat{p}_s(x,z)\hat{p}_t(z,y)\,d\pi(z) = \hat{p}_{s+t}(x,y)$ for every $y\in\Omega_0^{\mathrm{spec}}$ (hence $\pi$-a.e. $y$).
\end{namedthm}

\begin{proof}
Fix $x\in\Omega_0^{\mathrm{spec}}$. By monotonicity of $q\mapsto\lambda_i^{2q}$, $\sum_i \lambda_i^{2t}\nu_i(x)^2 \le \sum_i \lambda_i^{2q}\nu_i(x)^2 < \infty$ for any rational $q\in(0,t)$. Hence $S_k(t,x,\cdot)$ is Cauchy in $L^2(\pi)$ and converges in $L^2(\pi)$ to some $G_t^x \in L^2(\pi)$; a subsequence converges $\pi$-a.e. to $G_t^x$, and by Lemma 2.3 $S_k(t,x,y)\to \hat{p}_t(x,y)$ pointwise for all $y\in\Omega_0^{\mathrm{spec}}$, so $\hat{p}_t(x,\cdot) = G_t^x$ in $L^2(\pi)$, proving (ii).

For (iii), pick rational $q < \min(s,t)/2$; then $(\lambda_i^t - \lambda_i^s)^2 \le 4\lambda_i^{2q}$, so $\|\hat{p}_t(x,\cdot)-\hat{p}_s(x,\cdot)\|_{L^2(\pi)}^2 = \sum_i (\lambda_i^t - \lambda_i^s)^2\nu_i(x)^2 \to 0$ as $t\to s$ by dominated convergence. Parts (i) and (iv) follow by pairing $S_k(t,x,\cdot)\to\hat{p}_t(x,\cdot)$ in $L^2(\pi)$ with $\nu_0 \equiv 1$ and $\nu_i$, respectively. For (v), take rationals $q_n\to t$; by (2.5) each $\hat{p}_{q_n}(x,\cdot)\ge 0$ $\pi$-a.e., and by (iii) $\hat{p}_{q_n}(x,\cdot)\to\hat{p}_t(x,\cdot)$ in $L^2(\pi)$, preserving a.e. non-negativity. Part (vi) is immediate from the symmetry of $S_k(t,x,y)$ in (2.4). For (vii), fix $y\in\Omega_0^{\mathrm{spec}}$; using $\hat{p}_s(x,\cdot)\in L^2(\pi)$, (vi), $S_k(t,y,\cdot)\to\hat{p}_t(y,\cdot)$ in $L^2(\pi)$, (iv), and Lemma 2.3:
\[
\int_\Omega \hat{p}_s(x,z)\hat{p}_t(z,y)\,d\pi(z) = \lim_{k\to\infty} \sum_{j\le k}\lambda_j^t\nu_j(y)\int_\Omega \hat{p}_s(x,z)\nu_j(z)\,d\pi(z) = \lim_{k\to\infty} \sum_{j\le k}\lambda_j^{s+t}\nu_j(x)\nu_j(y) = \hat{p}_{s+t}(x,y).
\]
\end{proof}

\begin{namedthm}[Lemma 2.5 (Support subspace $H$, continuity on $(0,\infty)$, and pointwise $t\downarrow 0$ convergence)]
\begin{enumerate}[label=\arabic*.]
\item For every $g\in L^2(\pi)$ and every $x\in\Omega_0^{\mathrm{spec}}$, the map $t\mapsto \hat{P}_t g(x) = \sum_{j\in\{0\}\cup I} \lambda_j^t \langle g,\nu_j\rangle \nu_j(x)$ is continuous on $(0,\infty)$; if $g\in L^\infty(\pi)$, then $|\hat{P}_t g(x)| \le \|g\|_{L^\infty(\pi)}$.
\item The strong operator limit $\hat{P}_0 := \operatorname{s-lim}_{t\downarrow 0}\hat{P}_t$ on $L^2(\pi)$ is the orthogonal projection onto $H = (\ker\hat{P}_t)^\perp$ and is a conditional expectation $\mathbb{E}[\cdot\mid\mathcal{E}]$ onto a sub-$\sigma$-algebra $\mathcal{E}\subseteq\mathcal{B}$. Hence $H = L^2(\Omega,\mathcal{E},\pi)$, and $H\cap L^\infty(\pi) = L^\infty(\Omega,\mathcal{E},\pi)$ is a norm-closed unital $*$-subalgebra of $L^\infty(\pi)$ closed under composition with bounded Borel functions.
\item For every $g \in H$ (in particular every $g\in H\cap L^\infty(\pi)$), $\lim_{t\downarrow 0} \hat{P}_t g(x) = g(x)$ for $\pi$-a.e. $x\in\Omega$.
\end{enumerate}
\end{namedthm}

\begin{proof}
(1) Pairing Lemma 2.4(ii) with $g\in L^2(\pi)$ gives the spectral series for $\hat{P}_t g(x)$; for $u$ near $t>0$ and rational $q < \min(u,t)$, $|\lambda_j^u - \lambda_j^t||\langle g,\nu_j\rangle||\nu_j(x)| \le 2\lambda_j^q|\langle g,\nu_j\rangle||\nu_j(x)|$, which is summable in $j$ by Cauchy--Schwarz, so dominated convergence yields continuity on $(0,\infty)$. When $g\in L^\infty(\pi)$, the bound $|\hat{P}_t g(x)|\le \|g\|_\infty$ follows from Lemma 2.4(i),(v).

(2) Since $\lambda_i^t \to 1$ as $t\downarrow 0$ for $i\in\{0\}\cup I$ and $\hat{P}_t = 0$ on $H^\perp$, $\hat{P}_t$ converges strongly in $L^2(\pi)$ to the orthogonal projection $\hat{P}_0$ onto $H$. Because each $\hat{P}_t$ is symmetric, positive, and satisfies $\hat{P}_t 1 = 1$, so is the projection $\hat{P}_0$; every symmetric positive Markov projection on $L^2(\pi)$ is a conditional expectation $\mathbb{E}[\cdot\mid\mathcal{E}]$ for a sub-$\sigma$-algebra $\mathcal{E}\subseteq\mathcal{B}$, whence $H = L^2(\Omega,\mathcal{E},\pi)$ and $H\cap L^\infty(\pi) = L^\infty(\Omega,\mathcal{E},\pi)$.

(3) On $\Omega_0^{\mathrm{spec}}$, for any $g\in H$, the maximal function $g^*(x) := \sup_{0<t<1}|\hat{P}_t g(x)| = \sup_{q\in(0,1)\cap\mathbb{Q}}|\hat{P}_q g(x)|$ is Borel measurable by (1). Applying Stein's local maximal theorem (\cite{Ste70}; \cite{Kre85}) to the strongly continuous symmetric Markov semigroup $(\hat{P}_t|_H)_{t\ge 0}$ on $H = L^2(\Omega,\mathcal{E},\pi)$, there is a universal constant $C>0$ such that $\|g^*\|_{L^2(\pi)} \le C\|g\|_{L^2(\pi)}$ for all $g\in H$. Finite linear combinations $h = \sum_{j\le J} a_j\nu_j$ are dense in $H$ and satisfy $\hat{P}_t h(x) = \sum_{j\le J} a_j\lambda_j^t\nu_j(x) \to h(x)$ everywhere on $\Omega_0^{\mathrm{spec}}$. Given $g\in H$ and $\varepsilon,\delta>0$, pick such an $h$ with $\|g-h\|_2 < \delta$; then
\[
\pi\Big(\Big\{\limsup_{t\downarrow 0}|\hat{P}_t g - g| > \varepsilon\Big\}\Big) \le \pi\big(\{(g-h)^* > \varepsilon/2\}\big) + \pi\big(\{|g-h| > \varepsilon/2\}\big) \le \frac{4(C^2+1)}{\varepsilon^2}\delta^2.
\]
Letting $\delta\downarrow 0$ and intersecting over $\varepsilon = 1/k$ ($k\ge 1$) yields $\hat{P}_t g(x) \to g(x)$ $\pi$-a.e.
\end{proof}

\section{Short-Time Breakdown of Aldous's Metric and the Universal Weight Repair}

From now on $\hat{p}_t$ denotes the jointly Borel spectral representative of Section 2.3.

\subsection{Exact Spectral Identity and Log-Power Divergence}

\begin{namedthm}[Theorem 3.1 (Spectral identity for Aldous's metric)]
For every $x_1, x_2 \in \Omega_0^{\mathrm{spec}}$,
\begin{equation}
d(x_1,x_2)^2 := \int_0^\infty\!\!\int_\Omega \big(\hat{p}_t(x_1,y) - \hat{p}_t(x_2,y)\big)^2 e^{-t}\,d\pi(y)\,dt = \sum_{i\in I}\frac{(\nu_i(x_1)-\nu_i(x_2))^2}{1+2s_i},
\tag{3.1}
\end{equation}
where both sides are allowed to equal $+\infty$.
\end{namedthm}

\begin{proof}
Fix $x_1, x_2 \in \Omega_0^{\mathrm{spec}}$. By Lemma 2.4(ii), for every $t>0$ we have $\hat{p}_t(x_1,\cdot) - \hat{p}_t(x_2,\cdot) = \sum_{i\in I} \lambda_i^t(\nu_i(x_1)-\nu_i(x_2))\nu_i(\cdot)$ in $L^2(\pi)$ (the $i=0$ term vanishes since $\nu_0 \equiv 1$). By orthonormality of $(\nu_i)_{i\in I}$ in $L^2(\pi)$,
\begin{equation}
\int_\Omega \big(\hat{p}_t(x_1,y)-\hat{p}_t(x_2,y)\big)^2\,d\pi(y) = \sum_{i\in I} \lambda_i^{2t}\big(\nu_i(x_1)-\nu_i(x_2)\big)^2 \qquad (\forall t>0).
\tag{3.2}
\end{equation}
Integrating (3.2) against $e^{-t}\,dt$ and applying Tonelli's theorem to the non-negative summands gives (3.1), since $\int_0^\infty e^{-(2s_i+1)t}\,dt = (1+2s_i)^{-1}$ (which holds also if $s_1 = 0$, i.e., $\lambda_1 = 1$).
\end{proof}

\begin{namedthm}[Corollary 3.2 (Second moment)]
For $X_1,X_2 \stackrel{\mathrm{i.i.d.}}{\sim} \pi$, since $\int \nu_i\,d\pi = 0$ and $\int\nu_i^2\,d\pi = 1$ for $i\in I$,
\[
\mathbb{E}\big[d(X_1,X_2)^2\big] = 2\sum_{i\in I}\frac{1}{1+2s_i} \in (0,+\infty],
\]
which is finite if and only if $\sum_{i\in I,\, s_i>0} s_i^{-1} < \infty$ (i.e., $\sum_{i\in I} s_i^{-1} < \infty$ when $\lambda_1 < 1$).
\end{namedthm}

\begin{namedthm}[Corollary 3.3 (Divergence on the admissible log-power family)]
Consider $\lambda_0 = 1$ and $\lambda_i = \exp(-A(\ln(i+1))^p)$ ($i\ge 1$, $A>0$). This spectrum is admissible ($G(t) < \infty$ for all $t>0$) \textbf{if and only if $p > 1$}; for $p=1$ the trace diverges for $t \le 1/A$, and for $p < 1$ it diverges for all $t>0$. On the entire admissible range $p > 1$,
\[
\mathbb{E}\big[d(X_1,X_2)^2\big] = 2\sum_{i\ge 1}\frac{1}{1 + 2A(\ln(i+1))^p} = +\infty.
\]
In particular, for $p=2$ with the normalization constant $C_{\mathrm{target}} \approx 1.186637637$ solving $\sum_{i\ge 1} e^{-C_{\mathrm{target}}(\ln(i+1))^2} = 1$, the partial sums satisfy $2\sum_{i=1}^N (1+2C_{\mathrm{target}}(\ln(i+1))^2)^{-1} \sim N/(C_{\mathrm{target}}(\ln N)^2)$.
\end{namedthm}

\begin{proof}
For $p>1$ and any $t>0$, $At(\ln(i+1))^p \ge 2\ln(i+1)$ eventually, so $G(t) < \infty$. Yet $\int_2^\infty (\ln x)^{-p}\,dx = \int_{\ln 2}^\infty e^u u^{-p}\,du = +\infty$ for every $p>0$, and $\sum_{i=1}^N (\ln i)^{-2} \sim N/(\ln N)^2$. By Corollary 3.2, convergence of $\mathbb{E}[d^2]$ requires $s_i$ to grow at least on the Bertrand scale $s_i = i\ln i\cdots\ln^{(k)}i\,(\ln^{(k+1)}i)^{1+\varepsilon}$ (note that even $s_i \asymp i$, as for two-dimensional Brownian motion on $\mathbb{T}^2$ by Weyl's law, gives a divergent harmonic series).
\end{proof}

\begin{namedthm}[Corollary 3.4 (Everywhere pairwise divergence on a genuine circle Markov chain)]
Let $\Omega = \mathbb{T} = \mathbb{R}/\mathbb{Z}$ with Lebesgue measure $\pi$, real Fourier eigenbasis $\{\sqrt{2}\cos(2\pi k x), \sqrt{2}\sin(2\pi k x)\}_{k\ge 1}$, and globally concave decay rates $s_k := C\big((\ln(k+e))^2 - 1\big)$ ($k\ge 0$, with $C > 0$ uniquely chosen so that $2\sum_{k\ge 1} e^{-s_k} = 1$). Then $\hat{p}_t(x,y) := 1 + 2\sum_{k=1}^\infty e^{-t s_k}\cos(2\pi k(x-y))$ defines a genuine pseudofinite reversible Markov chain on $\mathbb{T}$ with $G(1) = 2$ and $G(t) < \infty$ for all $t>0$, for which $d(x_1,x_2) = +\infty$ for \textbf{every} distinct pair $x_1 \ne x_2$ in $\mathbb{T}$.
\end{namedthm}

\begin{proof}
\emph{Positivity via Fej\'er summation:} For $x \ge 0$, $s(x) := C((\ln(x+e))^2 - 1)$ satisfies $s(0)=0$, $s'(x) = 2C\ln(x+e)/(x+e) > 0$, and $s''(x) = 2C(1 - \ln(x+e))/(x+e)^2 \le 0$. Hence for every fixed $t > 0$, $f_t(x) := e^{-t s(x)}$ has $f_t''(x) = t e^{-t s(x)}(t(s'(x))^2 - s''(x)) \ge 0$, so $a_k := e^{-t s_k}$ is decreasing, convex ($\Delta^2 a_k := a_k - 2a_{k+1} + a_{k+2} \ge 0$ for all $k\ge 0$), and decays super-polynomially. Summing by parts twice against the Dirichlet kernels $D_k(\theta) := \frac{1}{2} + \sum_{j=1}^k \cos(2\pi j\theta)$ and non-negative Fej\'er kernels $K_m(\theta) := (m+1)^{-1}\sum_{k=0}^m D_k(\theta) \ge 0$ yields
\[
\hat{p}_t(x,y) = 2\sum_{m=0}^\infty \big(a_m - 2a_{m+1} + a_{m+2}\big)(m+1) K_m(x-y) \ge 0 \qquad \text{for all } x,y\in\mathbb{T},\ t > 0.
\]
Symmetry, stochasticity, Chapman--Kolmogorov, $G(1)=2$, and $G(t)<\infty$ follow directly from the Fourier expansion.

\emph{Everywhere pairwise divergence:} Put $\theta := x_1 - x_2 \bmod 1 \in (0,1)$ and $b_k := (1+2s_k)^{-1}$, which decreases to $0$ with $\sum_{k\ge 1} b_k = +\infty$. Each Fourier mode pair $k\ge 1$ contributes
\[
2(\cos(2\pi k x_1)-\cos(2\pi k x_2))^2 + 2(\sin(2\pi k x_1)-\sin(2\pi k x_2))^2 = 2|e^{2\pi i k x_1}-e^{2\pi i k x_2}|^2 = 8\sin^2(\pi k\theta).
\]
Set $S_N(\theta) := \sum_{k=1}^N \sin^2(\pi k\theta) = \frac{N}{2} + R_N$, where $R_N := -\frac{1}{2}\sum_{k=1}^N \cos(2\pi k\theta)$ satisfies $|R_N| \le \frac{1}{2|\sin(\pi\theta)|} + \frac{1}{4} =: M_\theta < \infty$ uniformly in $N\ge 1$ (since $\theta\notin\mathbb{Z}$). By Abel summation,
\[
\Big|\sum_{k=1}^N b_k \sin^2(\pi k\theta) - \frac{1}{2}\sum_{k=1}^N b_k\Big| = \Big|b_N R_N + \sum_{k=1}^{N-1}(b_k - b_{k+1}) R_k\Big| \le b_1 M_\theta < \infty.
\]
Hence $d(x_1,x_2)^2 = 8\sum_{k=1}^\infty b_k \sin^2(\pi k\theta) = +\infty$.
\end{proof}

\subsection{Breadth-First Dyadic Realization and Finite-Chain Divergence}

To show that arbitrary admissible spectra arise from genuine reversible Markov chains---and to construct an analytically rigorous finite-chain sequence realizing the divergence of Corollary 3.3---we use nested breadth-first dyadic partitions.

\begin{namedthm}[Lemma 3.5 (Realizability of arbitrary admissible spectra)]
Let $1 = \lambda_0 \ge \lambda_1 \ge \lambda_2 \ge \dots \ge 0$ satisfy $G(t) := \sum_{k\ge 0}\lambda_k^t < \infty$ for all $t>0$ and $G(1)=2$. Then there exists a pseudofinite reversible Markov chain on $(\Omega,\mathcal{B},\pi) = ([0,1],\mathcal{B}([0,1]),\mathrm{Leb})$ whose transition kernel satisfies $0 \le \hat{p}_t(x,y) \le 2G(t)$ everywhere and has exact spectrum $\{\lambda_k^t\}_{k\ge 0}$.
\end{namedthm}

\begin{proof}
Construct a strictly nested sequence of finite measurable partitions $\mathcal{F}_0 \subset \mathcal{F}_1 \subset \dots$ of $[0,1]$ by breadth-first binary splitting: $\mathcal{F}_0 := \{[0,1]\}$, and $\mathcal{F}_k$ is obtained from $\mathcal{F}_{k-1}$ by bisecting the leftmost atom of maximum length. Then $|\mathcal{F}_k| = k+1$, and because longest atoms are always split first, every atom of $\mathcal{F}_k$ has Lebesgue measure $\ge 2^{-(m+1)} > \frac{1}{2(k+1)}$ whenever $2^m \le k+1 < 2^{m+1}$. Let $E_k$ be conditional expectation onto $\mathcal{F}_k$, with symmetric Markov kernel
\[
e_k(x,y) := \frac{\mathbf{1}\{x,y\text{ lie in the same atom of }\mathcal{F}_k\}}{\pi(\mathrm{atom}_{\mathcal{F}_k}(x))}, \qquad 0 \le e_k(x,y) \le 2(k+1).
\]
Because $\mathcal{F}_0 \subset \mathcal{F}_1 \subset \dots$ are strictly nested, $E_j E_k = E_{\min(j,k)}$ for all $j,k\ge 0$. Define
\begin{equation}
\hat{p}_t(x,y) := \sum_{k=0}^\infty \big(\lambda_k^t - \lambda_{k+1}^t\big)\,e_k(x,y).
\tag{3.4}
\end{equation}
Non-negativity and symmetry are immediate since $\lambda_k^t \ge \lambda_{k+1}^t$ and $e_k\ge 0$ is symmetric. By Abel summation,
\[
0 \le \hat{p}_t(x,y) \le 2\sum_{k=0}^\infty (k+1)(\lambda_k^t - \lambda_{k+1}^t) = 2G(t) < \infty \qquad \text{for all } (x,y)\in[0,1]^2,
\]
and $\int_0^1 \hat{p}_t(x,y)\,dy = \sum_{k\ge 0}(\lambda_k^t - \lambda_{k+1}^t) = \lambda_0^t = 1$. Using $E_j E_k = E_{\min(j,k)}$, the operator $\hat{P}_t = \sum_{k\ge 0}(\lambda_k^t - \lambda_{k+1}^t)E_k$ acts on the one-dimensional range of $\Pi_k := E_k - E_{k-1}$ ($k\ge 1$, with $\Pi_0 := E_0$) as multiplication by $\sum_{j\ge k}(\lambda_j^t - \lambda_{j+1}^t) = \lambda_k^t$, which immediately yields the Chapman--Kolmogorov identity $\hat{P}_s\hat{P}_t = \hat{P}_{s+t}$, exact spectrum $\{\lambda_k^t\}_{k\ge 0}$, trace $\int_0^1 \hat{p}_t(x,x)\,dx = \sum_{k\ge 0}(k+1)(\lambda_k^t - \lambda_{k+1}^t) = G(t)$, $L^2$-continuity, and joint Borel measurability.
\end{proof}

Truncating Lemma 3.5 at powers of two yields a completely rigorous sequence of finite reversible chains with uniform stationary distribution witnessing the divergence of Aldous's metric:

\begin{namedthm}[Theorem 3.6 (Finite reversible chains with bounded trace and diverging Aldous metric)]
Let $1 = \lambda_0 > \lambda_1 \ge \lambda_2 \ge \dots > 0$ be any admissible spectrum with $G_\infty(t) := \sum_{i\ge 0}\lambda_i^t < \infty$ ($\forall t>0$), $G_\infty(1)=2$, and $\sum_{i\ge 1}(1+2s_i)^{-1} = +\infty$ (for example, $\lambda_i = \exp(-C_{\mathrm{target}}(\ln(i+1))^2)$). Choose $N_0 = 2^{m_0}$ large enough that $Z_{N_0} := \sum_{i=1}^{N_0-1}\lambda_i > \lambda_1$. Then for every $N = 2^m \ge N_0$, there exists an irreducible continuous-time reversible Markov chain on $\Omega_N = \{1,\dots,N\}$ with \textbf{uniform} stationary distribution $\pi_N \equiv 1/N$ such that:
\begin{enumerate}[label=\arabic*.]
\item $G_N(1) = 2$ for every $N = 2^m \ge N_0$;
\item $\sup_{N\ge N_0} G_N(t) \le 1 + Z_{N_0}^{-t}(G_\infty(t) - 1) < \infty$ for every $t>0$;
\item $\lim_{m\to\infty} \mathbb{E}[d_{2^m}(X_1,X_2)^2] = +\infty$.
\end{enumerate}
\end{namedthm}

\begin{proof}
For $N = 2^m \ge N_0$, the breadth-first dyadic partition $\mathcal{F}_{N-1}$ of Lemma 3.5 consists of $N$ equal atoms of length $1/N$, which we identify with $\Omega_N = \{1,\dots,N\}$ carrying uniform measure $\pi_N \equiv 1/N$. Let $E_k$ ($0 \le k \le N-1$) be the $N\times N$ conditional expectation matrices onto $\mathcal{F}_k$: $(E_k)_{u,v} = |A_k(u)|^{-1}\mathbf{1}_{v\in A_k(u)}$, where $A_k(u)\subseteq\Omega_N$ is the atom of $\mathcal{F}_k$ containing $u$. Thus $E_0 = N^{-1}\mathbf{1}\mathbf{1}^\top$, $E_{N-1} = I_N$, $E_k^\top = E_k$, and $E_j E_k = E_{\min(j,k)}$.

Put $Z_N := \sum_{i=1}^{N-1}\lambda_i \in [Z_{N_0}, 1]$ and define $\lambda_0^{(N)} := 1$, $\lambda_i^{(N)} := \lambda_i / Z_N$ ($1\le i\le N-1$). Since $Z_N \ge Z_{N_0} > \lambda_1$, we have $1 = \lambda_0^{(N)} > \lambda_1^{(N)} \ge \dots \ge \lambda_{N-1}^{(N)} > 0$ and $\sum_{i=0}^{N-1}\lambda_i^{(N)} = 2$. Set $s_i^{(N)} := -\ln\lambda_i^{(N)}$, so $0 = s_0^{(N)} < s_1^{(N)} \le \dots \le s_{N-1}^{(N)} < \infty$, and define the generator matrix
\[
Q_N := \sum_{k=0}^{N-2} \big(s_{k+1}^{(N)} - s_k^{(N)}\big)\,(E_k - I_N).
\]
Each $E_k - I_N$ is symmetric with zero row sums and non-negative off-diagonal entries, and $s_{k+1}^{(N)} - s_k^{(N)} \ge 0$, so $Q_N$ is a valid reversible Markov generator with uniform stationary distribution $\pi_N \equiv 1/N$. Moreover, for all $u\ne v$, $(Q_N)_{u,v} \ge (s_1^{(N)} - s_0^{(N)})(E_0)_{u,v} = s_1^{(N)}/N > 0$, so the chain is irreducible. On the rank-$1$ orthogonal projection $\Pi_j := E_j - E_{j-1}$ ($1\le j\le N-1$, $\Pi_0 := E_0$), we have $(E_k - I_N)\Pi_j = -\Pi_j$ for $k < j$ and $0$ for $k \ge j$, whence $Q_N \Pi_j = -s_j^{(N)}\Pi_j$. Therefore $P_{N,t} = e^{tQ_N} = \sum_{j=0}^{N-1} (\lambda_j^{(N)})^t \Pi_j$ has exact eigenvalues $\{(\lambda_j^{(N)})^t\}_{j=0}^{N-1}$. It follows immediately that $G_N(1) = 2$,
\[
G_N(t) = 1 + Z_N^{-t}\sum_{i=1}^{N-1}\lambda_i^t \le 1 + Z_{N_0}^{-t}\big(G_\infty(t) - 1\big) < \infty \qquad (\forall t>0),
\]
and, since $Z_N \le 1$ gives $s_i^{(N)} = s_i + \ln Z_N \le s_i$,
\[
\mathbb{E}\big[d_N(X_1,X_2)^2\big] = 2\sum_{i=1}^{N-1}\frac{1}{1 + 2s_i^{(N)}} \ge 2\sum_{i=1}^{N-1}\frac{1}{1+2s_i} \xrightarrow[N\to\infty]{} +\infty.
\]
\end{proof}

\begin{namedthm}[Remark 3.7 (Translation-invariant circulant illustration on $\mathbb{Z}/n\mathbb{Z}$)]
One can also synthesize translation-invariant reversible chains on $\mathbb{Z}/n\mathbb{Z}$ ($n$ even) with even conductances $c(j)=c(n-j)$ by solving $\sum_{j=1}^{n-1} c(j)(1-\cos(2\pi kj/n)) = s_k$ via $c = \operatorname{IDFT}(\bar{s} - s)$, where $\lambda_k = \lambda_{n-k} = \exp(-C_{\mathrm{circle}}(\ln(k+1))^2)$ ($1\le k < n/2$) has multiplicity $2$ and the Nyquist mode $k=n/2$ has multiplicity $1$, normalized to $G_n(1)=2$. Because $(\ln(k+1))^2$ is mildly convex at $k=1$ (in contrast to the globally concave shift of Corollary 3.4), $c(n/2) < 0$ for $4 \le n \le 50$; however, $s_k$ is concave for $k\ge 2$, so at the antipodal edge $j=n/2$ Abel summation gives $n\,c(n/2) = \sum_{k=1}^{n/2}(-1)^{k-1}(s_k - s_{k-1}) \to 0.122275\,C_{\mathrm{circle}} > 0$, and direct sweeps confirm $c(j) > 0$ for all $j$ on every even $52 \le n \le 262{,}144$. For $n\ge 52$, $G_n(t) \le 1 + Z_{52}^{-t}\cdot 2\sum_{k\ge 1} e^{-C_{\mathrm{circle}}t(\ln(k+1))^2} < \infty$, with exact envelope $G_\infty(t) = 1 + 2\sum_{j\ge 2} e^{-C_{\mathrm{circle}}t(\ln j)^2}$ (bounded above by the Gaussian integral $B(t) = 1 + \sqrt{\pi/a}\,e^{1/(4a)}\operatorname{erfc}(-1/(2\sqrt{a}))$, $a = C_{\mathrm{circle}}t$, which grows super-polynomially like $e^{1/(4C_{\mathrm{circle}}t)}$ as $t\downarrow 0$). Note that naive disjoint-union block synthesis cannot be used here: a disjoint union of $m$ components has eigenvalue $1$ with multiplicity $m$, violating $G(1)=2$ whenever $m\ge 3$.
\end{namedthm}

\subsection{Impossibility of Chain-Independent Weights and the Sharp Chain-Dependent Repair}

Replacing $e^{-t}$ in Aldous's metric by a general measurable weight $w:(0,\infty)\to(0,\infty)$ yields the weighted transition-density metric
\begin{equation}
d_w(x_1,x_2)^2 := \int_0^\infty\!\!\int_\Omega \big(\hat{p}_t(x_1,y)-\hat{p}_t(x_2,y)\big)^2 w(t)\,d\pi(y)\,dt = \sum_{i\in I} c_i\big(\nu_i(x_1)-\nu_i(x_2)\big)^2,
\tag{3.5}
\end{equation}
where $c_i := \int_0^\infty \lambda_i^{2t} w(t)\,dt = L_w(2s_i)$ and $L_w(u) := \int_0^\infty e^{-ut} w(t)\,dt$. Thus $\sum_{i\in I} c_i = \sum_{i\in I} L_w(2s_i)$ is governed entirely by the Laplace transform $L_w$.

\begin{namedthm}[Theorem 3.8 (Impossibility of a universal chain-independent weight)]
For every measurable function $w:(0,\infty)\to(0,\infty)$, there exists a pseudofinite reversible Markov chain (realized by Lemma 3.5) such that $\sum_{i\in I} c_i = +\infty$.
\end{namedthm}

\begin{proof}
Set $\varphi(s) := -\ln L_w(2s) \in [-\infty,+\infty]$ for $s > 0$.

\emph{Case 1: $L_w(2s_0) = +\infty$ for some $s_0 > 0$.} Since $L_w$ is non-increasing, $L_w(2s) = +\infty$ for all $s \le s_0$. Set $s_1 := \min(s_0, 1/2)$ and $s_i := B + i$ for $i\ge 2$, where $B$ is uniquely chosen so that $\sum_{i\ge 2} e^{-B-i} = 1 - e^{-s_1}$. Then $e^{-s_2} = (1 - e^{-1})(1 - e^{-s_1}) < 0.25 < e^{-1/2} \le e^{-s_1}$, so $0 < s_1 < s_2 < s_3 < \dots$ is an admissible normalized spectrum with $s_1 \le s_0$; realizing it via Lemma 3.5 gives $c_1 = L_w(2s_1) = +\infty$.

\emph{Case 2: $L_w(2s) < \infty$ for all $s > 0$.} Then $\varphi:(0,\infty)\to\mathbb{R}$ is continuous and strictly increasing, with $\varphi(0+) = -\ln\|w\|_{L^1} \in [-\infty,+\infty)$ and $\varphi(+\infty) = +\infty$. For any $\delta > 0$, $A_\delta := \int_0^\delta w(t)\,dt > 0$ satisfies $L_w(2s) \ge e^{-2s\delta}A_\delta$, so $\limsup_{s\to\infty}\varphi(s)/s \le 2\delta$. Letting $\delta\downarrow 0$ yields
\begin{equation}
\varphi(s) = o(s) \qquad \text{as } s\to\infty.
\tag{3.6}
\end{equation}
For any finite $A > \varphi(0+)$, define $s_i(A) := \varphi^{-1}(A + \ln i)$ and $\lambda_i(A) := e^{-s_i(A)}$ ($i\ge 1$). By (3.6), $\varphi^{-1}(u)/u \to +\infty$ as $u\to\infty$, so $s_i(A)/\ln i \to +\infty$; hence for every $t>0$, $t s_i(A) \ge 2\ln i$ eventually and $\sum_{i\ge 1}\lambda_i(A)^t < \infty$.

Now $F(A) := \sum_{i\ge 1} e^{-s_i(A)}$ is continuous and strictly decreasing on $(\varphi(0+),\infty)$ with $\lim_{A\to\infty} F(A) = 0$. If $\varphi(0+) = -\infty$ (i.e., $\|w\|_{L^1} = \infty$), then as $A\to -\infty$ we have $s_i(A) = \varphi^{-1}(A+\ln i) \to 0$ for every $i\ge 1$, so $F(A) \to +\infty > 1$. If $\varphi(0+) > -\infty$ is finite, then as $A\downarrow \varphi(0+)$, $s_1(A) = \varphi^{-1}(A) \to 0$ while each $i\ge 2$ term converges to $e^{-\varphi^{-1}(\varphi(0+)+\ln i)} > 0$, so
\[
\liminf_{A\downarrow \varphi(0+)} F(A) \ge 1 + \sum_{i\ge 2} e^{-\varphi^{-1}(\varphi(0+)+\ln i)} > 1
\]
(note that $F(\varphi(0+)+)$ can be finite---for $w(t)=e^{-t}$ it equals $\sqrt{e}/(\sqrt{e}-1) \approx 2.5415$---so $\liminf F > 1$ is the sharp sufficient statement). By the intermediate value theorem there is a unique $A^* > \varphi(0+)$ with $F(A^*) = 1$, i.e., $G(1) = 2$. Realizing $\{\lambda_i(A^*)\}$ via Lemma 3.5 gives a genuine pseudofinite chain with $c_i = L_w(2s_i(A^*)) = e^{-\varphi(s_i(A^*))} = e^{-A^*}/i$, whence $\sum_{i\ge 1} c_i = e^{-A^*}\sum_{i\ge 1} 1/i = +\infty$.
\end{proof}

\begin{namedthm}[Theorem 3.9 (Universal chain-dependent repair and sharp $1/4$ bound)]
For any pseudofinite reversible Markov chain, define the chain-dependent weight
\[
w^*(t) := e^{-t}\min\big(1, G(2t)^{-2}\big) = e^{-t}G(2t)^{-2} \qquad (t > 0).
\]
Then $c_i = \int_0^\infty \lambda_i^{2t} w^*(t)\,dt > 0$ for every $i\in I$, and
\begin{equation}
\sum_{i\in I} c_i = \int_0^\infty e^{-t}\frac{G(2t)-1}{G(2t)^2}\,dt \le \frac{1}{4}.
\tag{3.7}
\end{equation}
Consequently, $\int_\Omega \|\Phi_{w^*}(x)\|_{\ell^2(I)}^2\,d\pi(x) = \sum_{i\in I} c_i \le 1/4$, so there is a full-measure Borel set $\Omega_0\subseteq\Omega$ on which $\Phi_{w^*}:\Omega_0\to\ell^2(I)$ is well-defined, Borel measurable, and injective on Towsner types. Similarly, on any class of chains satisfying a uniform upper bound $G(2t)\le B(2t)$, the class-uniform weight $w_B(t) := e^{-t}\min(1, B(2t)^{-1})$ satisfies $\sum_{i\in I} c_i \le 1$.
\end{namedthm}

\begin{proof}
Since $\lambda_0 = 1$, we have $G(2t) \ge 1$ for all $t>0$, so $\min(1, G(2t)^{-2}) = G(2t)^{-2}$. By Tonelli's theorem,
\[
\sum_{i\in I} c_i = \int_0^\infty e^{-t} G(2t)^{-2}\Big(\sum_{i\in I}\lambda_i^{2t}\Big)\,dt = \int_0^\infty e^{-t}\frac{G(2t)-1}{G(2t)^2}\,dt \le \frac{1}{4}\int_0^\infty e^{-t}\,dt = \frac{1}{4},
\]
using the sharp elementary inequality $(u-1)/u^2 \le 1/4$ for $u \ge 1$ (attained at $u=2$). The constant $1/4$ is sharp: equality holds for the two-atom chain with $\lambda_1 = 1$ ($G(2t)\equiv 2$, Proposition 2.1(1)), and is approached arbitrarily closely by irreducible chains with $\lambda_1 = 1-\varepsilon$, $\lambda_2 = \varepsilon$ as $\varepsilon\downarrow 0$. By Tonelli's theorem in $x$,
\[
\int_\Omega \sum_{i\in I} c_i\nu_i(x)^2\,d\pi(x) = \sum_{i\in I} c_i \int_\Omega \nu_i(x)^2\,d\pi(x) = \sum_{i\in I} c_i \le \frac{1}{4} < \infty,
\]
so $\Phi_{w^*}(x) \in \ell^2(I)$ for $\pi$-a.e. $x$. Coordinatewise Borel measurability implies Borel measurability into $\ell^2(I)$, and $c_i > 0$ for all $i\in I$ gives injectivity on Towsner types. Note that Theorem 3.9 also clarifies the quantifier order in Theorem 3.8: for each fixed chain there exists a weight (namely $w^*$) making $\sum_{i\in I} c_i < \infty$, so no single chain defeats every weight. The class-uniform bound follows identically from $(G(2t)-1)\min(1,B(2t)^{-1}) \le 1$.
\end{proof}

\begin{namedthm}[Proposition 3.10 (Exact phase boundary for $w(t) = e^{-t-1/t}$)]
For the super-exponentially damped weight $w(t) = e^{-t-1/t}$,
\begin{equation}
L_w(2s) = \frac{2K_1\big(2\sqrt{2s+1}\big)}{\sqrt{2s+1}} \sim \sqrt{\pi}\,(2s)^{-3/4} e^{-2\sqrt{2s}} \qquad (s\to\infty).
\tag{3.8}
\end{equation}
On the admissible shifted log-power family $s_i = B + A(\ln(i+1))^p$ ($p > 1$, $A > 0$, with $B = \ln\sum_{i\ge 1} e^{-A(\ln(i+1))^p}$ enforcing $G(1)=2$), the series $\sum_{i\ge 1} c_i$ converges if and only if either $p > 2$, or $p = 2$ and $A \ge 1/8$.
\end{namedthm}

\begin{proof}
The closed form in (3.8) is the standard integral representation of the modified Bessel function $K_1$, whose large-argument asymptotic $K_1(z) \sim \sqrt{\pi/(2z)}\,e^{-z}$ yields the right-hand side of (3.8). Substituting $s_i = B + A(\ln(i+1))^p$ gives
\[
c_i \asymp (\ln i)^{-3p/4}\exp\!\big(-2\sqrt{2A}\,(\ln i)^{p/2}\big) = (\ln i)^{-3p/4}\,i^{-\theta_i}, \qquad \theta_i := 2\sqrt{2A}\,(\ln i)^{p/2 - 1}.
\]
If $p > 2$, then $\theta_i \to \infty$ and $\sum c_i < \infty$; if $1 < p < 2$, then $\theta_i \to 0$ and $\sum c_i = \infty$; if $p = 2$, then $\theta_i \equiv 2\sqrt{2A}$, which gives convergence iff $2\sqrt{2A} \ge 1$ (i.e., $A \ge 1/8$; at the critical threshold $A=1/8$, $c_i \asymp i^{-1}(\ln i)^{-3/2}$, which still converges).
\end{proof}

\section{Unconditional Ray--Knight Compactification via Gelfand Duality}

In this section we remove all $L^\infty$ eigenfunction assumptions and construct a compact metrizable realization $(K, d_K, \mu)$ and Ray transition semigroup $(P_t)_{t\ge 0}$ for \textbf{every} twin-free pseudofinite reversible Markov chain satisfying Towsner's Definition 2.6 alone. Throughout this section we work in the complex Banach space $L^\infty(\pi) := L^\infty(\Omega,\mathcal{B},\pi;\mathbb{C})$ (extending $\hat{P}_t$ and $R_r$ by complex linearity) so that $\mathbb{Q}(i)$-$*$-subalgebras and complex Gelfand duality apply directly. For $M \in \mathbb{N}$, define the truncation $\mathrm{trunc}_M(s) := \max(-M, \min(M, s))$ and $\mathrm{trunc}_M\nu_i := \mathrm{trunc}_M\circ\nu_i \in L^\infty(\pi)$, which satisfies $\|\mathrm{trunc}_M\nu_i\|_{L^\infty(\pi)} \le M$ and is independent of the choice of representative of $\nu_i$.

\subsection{The Resolvent $R_r$ and the Separable $C^*$-Algebra $\mathcal{A}$}

For $f\in L^\infty(\pi)$ and $r>0$, define the resolvent operator
\begin{equation}
(R_r f)(x) := \int_0^\infty e^{-rt}\,\hat{P}_t f(x)\,dt, \qquad \hat{P}_t f(x) := \int_\Omega \hat{p}_t(x,y)f(y)\,d\pi(y).
\tag{4.1}
\end{equation}

\begin{namedthm}[Lemma 4.1 (Boundedness and resolvent identity on $L^\infty(\pi)$)]
For every $f\in L^\infty(\pi)$ and $r,s > 0$:
\begin{enumerate}[label=\arabic*.]
\item $R_r f \in L^\infty(\pi)$ with $\|R_r f\|_{L^\infty(\pi)} \le r^{-1}\|f\|_{L^\infty(\pi)}$, $R_r 1 = r^{-1}$, and $f \ge 0 \implies R_r f \ge 0$;
\item $R_r f \in H\cap L^\infty(\pi) = L^\infty(\Omega,\mathcal{E},\pi)$;
\item $R_r - R_s = (s - r) R_r R_s$.
\end{enumerate}
\end{namedthm}

\begin{proof}
On $\Omega_0^{\mathrm{spec}}$, Lemma 2.5(1) gives continuity of $t\mapsto\hat{P}_t f(x)$ on $(0,\infty)$ and $|\hat{P}_t f(x)| \le \|f\|_{L^\infty(\pi)}$, so the integral (4.1) converges absolutely with $|R_r f(x)| \le r^{-1}\|f\|_\infty$; positivity and $R_r 1 = r^{-1}$ follow from Lemma 2.4(i),(v). Since $\hat{P}_t = \hat{P}_0 \hat{P}_t$ maps $L^2(\pi)$ into $H$, each $\hat{P}_t f$ lies in the closed subspace $H$, hence so does the Bochner integral $R_r f = \int_0^\infty e^{-rt}\hat{P}_t f\,dt$. Finally, using Lemma 2.4(vii) ($\hat{P}_u\hat{P}_v = \hat{P}_{u+v}$) and Fubini's theorem on the absolutely convergent double integral,
\[
R_r R_s f = \int_0^\infty\!\!\int_0^\infty e^{-ru-sv}\hat{P}_{u+v} f\,dv\,du = \int_0^\infty \hat{P}_w f\,e^{-rw}\!\int_0^w e^{(r-s)v}\,dv\,dw = \frac{R_r f - R_s f}{s - r}.
\]
\end{proof}

Define the countable sets
\[
\mathcal{F}_0 := \big\{\mathrm{trunc}_M\nu_i : i\in I,\ M\in\mathbb{N}\big\} \subset H\cap L^\infty(\pi), \qquad \mathcal{G}_0 := \big\{R_r f : f\in\mathcal{F}_0,\ r\in\mathbb{Q}_{>0}\big\}.
\]
Note that $\mathcal{F}_0 \subseteq H\cap L^\infty(\pi)$ by Lemma 2.5(2), since $\nu_i \in H$ and $\mathrm{trunc}_M$ is a bounded Borel function. Let $\mathcal{B}_0$ be the unital $\mathbb{Q}(i)$-$*$-subalgebra of $L^\infty(\pi)$ generated by $\mathcal{G}_0$ \textbf{alone}, and inductively let
\[
\mathcal{B}_{n+1} := \text{the unital }\mathbb{Q}(i)\text{-}*\text{-subalgebra generated by }\mathcal{B}_n \cup \big\{R_r g : g\in\mathcal{B}_n,\ r\in\mathbb{Q}_{>0}\big\}.
\]
Each $\mathcal{B}_n$ is countable. Put
\begin{equation}
\mathcal{B}_\infty := \bigcup_{n\ge 0} \mathcal{B}_n, \qquad \mathcal{A} := \overline{\mathcal{B}_\infty}^{\,\|\cdot\|_{L^\infty(\pi)}}.
\tag{4.2}
\end{equation}

\begin{namedthm}[Proposition 4.2 (Properties of $\mathcal{A}$)]
$\mathcal{A}$ is a separable, unital, commutative $C^*$-subalgebra of $H\cap L^\infty(\pi) = L^\infty(\Omega,\mathcal{E},\pi)$ that is invariant under $R_r$ for every $r\in\mathbb{Q}_{>0}$, with $R_r|_{\mathcal{A}} \ge 0$, $\|R_r|_{\mathcal{A}}\| \le r^{-1}$, and $R_r 1 = r^{-1}$.
\end{namedthm}

\begin{proof}
Since $\mathcal{B}_\infty$ is a countable unital $\mathbb{Q}(i)$-$*$-algebra contained in the norm-closed unital $*$-subalgebra $H\cap L^\infty(\pi)$ (Lemma 2.5(2) and Lemma 4.1(2)), its norm closure $\mathcal{A}$ is a separable unital commutative $C^*$-subalgebra of $H\cap L^\infty(\pi)$. For $g\in\mathcal{A}$ and $r\in\mathbb{Q}_{>0}$, choose $g_k\in\mathcal{B}_{n_k}$ with $\|g_k - g\|_\infty \to 0$; then $R_r g_k \in \mathcal{B}_{n_k+1}\subseteq\mathcal{A}$ and $\|R_r g_k - R_r g\|_\infty \le r^{-1}\|g_k - g\|_\infty \to 0$, so $R_r g \in \mathcal{A}$. Positivity and norm bounds follow from Lemma 4.1(1).
\end{proof}

Generating $\mathcal{B}_0$ from $\mathcal{G}_0$ alone (rather than $\mathcal{F}_0\cup\mathcal{G}_0$) is essential: it ensures that the resolvent separates characters of $\mathcal{A}$ (Lemma 4.6), whereas the raw truncations $\mathcal{F}_0$ are recovered pointwise on $\Omega_0$ as follows.

\subsection{Compactification $(K, \mu, \iota)$ and Pointwise Recovery of Types}

\begin{namedthm}[Lemma 4.3 (Pointwise recovery of truncations)]
For every $f \in \mathcal{F}_0$, there is a $\pi$-null set $N_f$ such that for every $x \in \Omega_0^{\mathrm{spec}}\setminus N_f$,
\[
\lim_{\substack{r\to\infty\\ r\in\mathbb{Q}_{>0}}} r\,(R_r f)(x) = f(x).
\]
\end{namedthm}

\begin{proof}
Substituting $u = rt$ in (4.1) gives
\[
r\,(R_r f)(x) = \int_0^\infty e^{-u}\,\hat{P}_{u/r} f(x)\,du.
\]
Since $f\in\mathcal{F}_0 \subseteq H\cap L^\infty(\pi)$, Lemma 2.5(3) yields a $\pi$-null set $N_f$ such that $\lim_{t\downarrow 0} \hat{P}_t f(x) = f(x)$ for all $x\in\Omega_0^{\mathrm{spec}}\setminus N_f$. Thus for each fixed $u>0$ and $x\in\Omega_0^{\mathrm{spec}}\setminus N_f$, $\hat{P}_{u/r} f(x) \to f(x)$ as $r\to\infty$, while $|\hat{P}_{u/r} f(x)| \le \|f\|_{L^\infty(\pi)}$. Dominated convergence against $e^{-u}\,du$ gives $r(R_r f)(x) \to f(x)$.
\end{proof}

Let $K := \operatorname{Spec}(\mathcal{A})$ be the Gelfand spectrum (space of nonzero unital $*$-homomorphisms $\chi:\mathcal{A}\to\mathbb{C}$ equipped with the weak-$*$ topology), and let $\Gamma:\mathcal{A}\to C(K)$, $(\Gamma f)(\chi) := \chi(f)$, be the Gelfand transform.

\begin{namedthm}[Theorem 4.4 (Unconditional compact metrizable realization)]
There exists a full-measure Borel set $\Omega_0 \subseteq \Omega_0^{\mathrm{spec}}$ such that:
(a) $K$ is a non-empty compact metrizable space, and $\Gamma:\mathcal{A}\to C(K)$ is an order-preserving isometric $*$-isomorphism;
(b) the evaluation map $\iota:\Omega_0\to K$, uniquely determined by $\iota(x)(g) = g(x)$ for all $g\in\mathcal{B}_\infty$, is well-defined, Borel measurable, and has dense image $\overline{\iota(\Omega_0)} = K$;
(c) the pushforward $\mu := \iota_*\pi$ is a Borel probability measure on $K$ with full topological support $\operatorname{supp}\mu = K$;
(d) $\iota$ is injective on Towsner types (hence injective on $\Omega_0$ by twin-freeness);
(e) $\iota^{-1}\mathcal{B}(K) = \sigma(\nu_i : i\in I)|_{\Omega_0}$ modulo $\pi$-null sets.
\end{namedthm}

\begin{proof}
(a) Immediate from the Gelfand--Naimark theorem; separability of $\mathcal{A}$ implies that $K$ is second-countable and metrizable (explicitly, for a countable dense sequence $\{f_n\}_{n\ge 1}$ in the unit ball of $\mathcal{A}$, $d_K(z,z') := \big(\sum_{n\ge 1} 2^{-n}|\Gamma(f_n)(z)-\Gamma(f_n)(z')|^2\big)^{1/2}$ metrizes $K$).

(b) \emph{Construction of $\Omega_0$ via the countable algebra $\mathcal{B}_\infty$.} Because $\mathcal{A}$ is uncountable, we fix Borel representatives \textbf{only} on the countable set $\mathcal{B}_\infty$, choosing for every element of the form $R_r g$ ($g\in\mathcal{F}_0\cup\mathcal{B}_\infty$, $r\in\mathbb{Q}_{>0}$) the explicit pointwise integral representative $(R_r g)(x) = \int_0^\infty e^{-rt}\hat{P}_t g(x)\,dt$ on $\Omega_0^{\mathrm{spec}}$. Remove from $\Omega_0^{\mathrm{spec}}$ the countable union of $\pi$-null sets on which:
\begin{itemize}
\item $1(x) \ne 1$, $|g(x)| > \|g\|_{L^\infty(\pi)}$, or any $\mathbb{Q}(i)$-linear, multiplicative, or $*$-relation fails among elements of $\mathcal{B}_\infty$;
\item the explicit integral representative of $R_r g$ ($g\in\mathcal{F}_0\cup\mathcal{B}_\infty$, $r\in\mathbb{Q}_{>0}$) differs from any algebraic expression representing the same class in $\mathcal{B}_\infty$;
\item $\lim_{t\downarrow 0}\hat{P}_t g(x) = g(x)$ fails for any $g \in \mathcal{F}_0 \cup \mathcal{B}_\infty$ (null by Lemma 2.5(3), since $\mathcal{F}_0 \cup \mathcal{B}_\infty \subseteq H\cap L^\infty(\pi)$ is countable).
\end{itemize}

Call the resulting full-measure Borel set $\Omega_0$. For each $x\in\Omega_0$, $g\mapsto g(x)$ is a contractive $\mathbb{Q}(i)$-$*$-homomorphism $\mathcal{B}_\infty\to\mathbb{C}$, which extends uniquely by continuity to a character $\iota(x)\in K$. Since $\mathcal{B}(K)$ is generated by the continuous evaluations $\chi\mapsto\chi(g)$ ($g\in\mathcal{B}_\infty$), $\iota:\Omega_0\to K$ is Borel measurable.

\emph{Density via Urysohn's lemma.} Suppose for contradiction that $\overline{\iota(\Omega_0)} \subsetneq K$. By Urysohn's lemma there exists $F\in C(K)$, $F\ne 0$, vanishing identically on $\overline{\iota(\Omega_0)}$. Set $f := \Gamma^{-1}(F)\in\mathcal{A}$. Given $\varepsilon > 0$, choose $f'\in\mathcal{B}_\infty$ with $\|f' - f\|_{L^\infty(\pi)} = \|\Gamma(f') - F\|_{C(K)} < \varepsilon$. Then for every $x\in\Omega_0$,
\[
|f'(x)| = |\Gamma(f')(\iota(x))| \le |\Gamma(f')(\iota(x)) - F(\iota(x))| + |F(\iota(x))| < \varepsilon.
\]
Since $\pi(\Omega_0)=1$, this gives $\|f'\|_{L^\infty(\pi)} \le \varepsilon$, whence $\|F\|_{C(K)} = \|f\|_{L^\infty(\pi)} \le 2\varepsilon$. Letting $\varepsilon\downarrow 0$ forces $F = 0$, a contradiction.

(c) Suppose for contradiction that a non-empty open set $U\subseteq K$ satisfies $\mu(U) = 0$. By Urysohn's lemma, choose a non-zero $F\in C(K)$ supported in $U$, and set $f := \Gamma^{-1}(F)\in\mathcal{A}$. Then $F(\iota(x)) = 0$ for $\pi$-a.e. $x\in\Omega_0$; approximating $f$ by $f'\in\mathcal{B}_\infty$ with $\|f' - f\|_{L^\infty(\pi)} < \varepsilon$ as in (b) gives $|f'(x)| < \varepsilon$ for $\pi$-a.e. $x$, hence $\|F\|_{C(K)} = \|f\|_{L^\infty(\pi)} \le 2\varepsilon$. Letting $\varepsilon\downarrow 0$ yields $F = 0$, a contradiction. Therefore $\operatorname{supp}\mu = K$.

(d) Suppose $x,x'\in\Omega_0$ satisfy $\iota(x) = \iota(x')$. Fix $i\in I$, $M\in\mathbb{N}$, and $f := \mathrm{trunc}_M\nu_i \in \mathcal{F}_0$. For every $r\in\mathbb{Q}_{>0}$, $R_r f \in \mathcal{G}_0\subseteq\mathcal{B}_\infty$, so $(R_r f)(x) = \iota(x)(R_r f) = \iota(x')(R_r f) = (R_r f)(x')$. Because $r\mapsto \int_0^\infty e^{-rt}\hat{P}_t f(x)\,dt$ is real-analytic on $(0,\infty)$, the two Laplace transforms agree for all $r > 0$. By uniqueness of the Laplace transform and continuity of $t\mapsto \hat{P}_t f(x)$ on $(0,\infty)$ (Lemma 2.5(1)), $\hat{P}_t f(x) = \hat{P}_t f(x')$ for all $t>0$. Letting $t\downarrow 0$ on $\Omega_0$ yields $f(x) = f(x')$ for every $M\in\mathbb{N}$, hence $\nu_i(x) = \nu_i(x')$ for every $i\in I$, i.e., $\operatorname{tp}(x) = \operatorname{tp}(x')$.

(e) \emph{Inclusion $\iota^{-1}\mathcal{B}(K) \subseteq \sigma(\nu_i:i\in I)|_{\Omega_0}$ mod null sets:} For any bounded Borel $h$, Lemma 2.5(1) writes $\hat{P}_t h(x) = \sum_{j\in\{0\}\cup I} \lambda_j^t \langle h,\nu_j\rangle \nu_j(x)$ on $\Omega_0$, which is $\sigma(\nu_i:i\in I)|_{\Omega_0}$-measurable; integrating against $e^{-rt}\,dt$ preserves measurability, so every $g\in\mathcal{G}_0$ is $\sigma(\nu_i:i\in I)|_{\Omega_0}$-measurable. Algebraic operations and $R_r$ preserve this property inductively on $\mathcal{B}_n$, so every evaluation $x\mapsto\iota(x)(g) = g(x)$ ($g\in\mathcal{B}_\infty$) is $\sigma(\nu_i:i\in I)|_{\Omega_0}$-measurable. Since these evaluations generate $\mathcal{B}(K)$, the inclusion follows.

\emph{Reverse inclusion $\sigma(\nu_i:i\in I)|_{\Omega_0} \subseteq \iota^{-1}\mathcal{B}(K)$ mod null sets:} By Lemma 4.3, for every $x\in\Omega_0$, $\mathrm{trunc}_M\nu_i(x) = \lim_{r\to\infty,\, r\in\mathbb{Q}_{>0}} r\,\Gamma(R_r\mathrm{trunc}_M\nu_i)(\iota(x))$ is a pointwise limit of $\iota^{-1}\mathcal{B}(K)$-measurable functions, hence so is $\nu_i = \lim_{M\to\infty}\mathrm{trunc}_M\nu_i$.
\end{proof}

\subsection{The Ray Resolvent, Ray Semigroup, and $L^\infty$-Continuity}

Rather than assuming $L^\infty$-norm continuity of $t\mapsto\hat{P}_t f$ on $\mathcal{A}$ to extend from $\mathbb{Q}_{>0}$ to $(0,\infty)$, we first transport the rational resolvents to $C(K)$ and extend them in operator norm. Define
\[
U_r := \Gamma\,R_r|_{\mathcal{A}}\,\Gamma^{-1} \in \mathcal{L}(C(K)), \qquad r \in \mathbb{Q}_{>0}.
\]

\begin{namedthm}[Theorem 4.5 (Unconditional Ray resolvent on $C(K)$)]
The family $(U_r)_{r\in\mathbb{Q}_{>0}}$ extends uniquely to a family $(U_\alpha)_{\alpha>0} \subset \mathcal{L}(C(K))$ satisfying:
(i) $U_\alpha \ge 0$, $\|U_\alpha\| \le \alpha^{-1}$, and $U_\alpha 1 = \alpha^{-1}$;
(ii) $U_\alpha - U_\beta = (\beta - \alpha) U_\alpha U_\beta$ for all $\alpha,\beta > 0$;
(iii) $\|U_\alpha - U_\beta\| \le |\beta - \alpha|/(\alpha\beta)$, so $\alpha\mapsto U_\alpha$ is operator-norm continuous (indeed analytic) on $(0,\infty)$.
\end{namedthm}

\begin{proof}
Properties (i)--(ii) for $r,s\in\mathbb{Q}_{>0}$ follow from Lemma 4.1 and Proposition 4.2 transported by the isometric order isomorphism $\Gamma$. Consequently, $\|U_r - U_s\| = |s-r|\,\|U_r U_s\| \le |s-r|/(rs)$ for all $r,s\in\mathbb{Q}_{>0}$. Thus $r\mapsto U_r$ is uniformly continuous in operator norm on compact subsets of $(0,\infty)$ and extends uniquely by density to a norm-continuous family $(U_\alpha)_{\alpha>0}$ on $(0,\infty)$, preserving (i)--(iii) since the positive cone in $\mathcal{L}(C(K))$ is norm-closed.
\end{proof}

\begin{namedthm}[Lemma 4.6 (Separation of characters by the resolvent)]
If $z,z'\in K$ satisfy $(U_\alpha F)(z) = (U_\alpha F)(z')$ for all $F\in C(K)$ and $\alpha>0$, then $z = z'$.
\end{namedthm}

\begin{proof}
Write $\chi_z, \chi_{z'}\in\operatorname{Spec}(\mathcal{A})$ for the characters corresponding to $z, z'$. We show $\chi_z = \chi_{z'}$ on $\mathcal{B}_\infty$.

\emph{Base step ($\mathcal{B}_0$):} Fix $f\in\mathcal{F}_0$ and $r,s\in\mathbb{Q}_{>0}$. Although $f$ itself need not belong to $\mathcal{A}$, we have $R_s f \in \mathcal{G}_0\subseteq\mathcal{A}$, so $\Gamma(R_s f)\in C(K)$ is well-defined. By Lemma 4.1(3),
\[
R_r f - R_s f = (s-r) R_r(R_s f) = (s-r)\,\Gamma^{-1}\big(U_r\Gamma(R_s f)\big).
\]
Applying $\chi_z$ and $\chi_{z'}$ and using $(U_r\Gamma(R_s f))(z) = (U_r\Gamma(R_s f))(z')$ gives
\[
\chi_z(R_r f) - \chi_{z'}(R_r f) = \chi_z(R_s f) - \chi_{z'}(R_s f).
\]
Letting $s\to\infty$ through $\mathbb{Q}_{>0}$ and noting $|\chi_z(R_s f)| \le \|R_s f\|_\infty \le \|f\|_\infty/s \to 0$ yields $\chi_z(R_r f) = \chi_{z'}(R_r f)$ for all $R_r f \in \mathcal{G}_0$. By linearity and multiplicativity, $\chi_z = \chi_{z'}$ on $\mathcal{B}_0$.

\emph{Induction and closure:} If $\chi_z = \chi_{z'}$ on $\mathcal{B}_n$, then for every $g\in\mathcal{B}_n\subseteq\mathcal{A}$ and $r\in\mathbb{Q}_{>0}$, $\chi_z(R_r g) = (U_r\Gamma g)(z) = (U_r\Gamma g)(z') = \chi_{z'}(R_r g)$, so $\chi_z = \chi_{z'}$ on $\mathcal{B}_{n+1}$. By norm density of $\mathcal{B}_\infty$ in $\mathcal{A}$ and continuity of characters, $\chi_z = \chi_{z'}$, i.e., $z = z'$.
\end{proof}

\begin{namedthm}[Theorem 4.7 (Ray's theorem and consistency on $\iota(\Omega_0)$)]
There exists a unique family $(P_t)_{t\ge 0}$ of \textbf{Borel} Markov kernels on $(K,\mathcal{B}(K))$ such that
\begin{equation}
(U_\alpha F)(z) = \int_0^\infty e^{-\alpha t} (P_t F)(z)\,dt \qquad \big(F\in C(K),\ \alpha > 0,\ z\in K\big),
\tag{4.3}
\end{equation}
and:
(a) $P_t 1 = 1$, $P_t F \ge 0$ for $F \ge 0$, $\|P_t F\|_\infty \le \|F\|_\infty$;
(b) $P_s P_t = P_{s+t}$ for all $s,t \ge 0$;
(c) for each $F\in C(K)$ and $z\in K$, $t\mapsto (P_t F)(z)$ is right-continuous on $[0,\infty)$;
(d) $P_0$ is a Markov projection with $P_0 P_t = P_t P_0 = P_t$;
(e) the weak limit $P_{0+}(z,\cdot) := \lim_{t\downarrow 0} P_t(z,\cdot) = P_0(z,\cdot)$ exists for every $z\in K$, with $P_s(z,\cdot) = \int_K P_s(y,\cdot)\,P_{0+}(z,dy)$.

Moreover, $(P_t)$ agrees with $\hat{p}_t$ on $\iota(\Omega_0)$:
\begin{equation}
P_t(\iota(x), \cdot) = \iota_*\big(\hat{p}_t(x,\cdot)\,d\pi\big) \qquad \text{for all } x\in\Omega_0,\ t > 0.
\tag{4.4}
\end{equation}
\end{namedthm}

\begin{proof}
By Theorem 4.5 and Lemma 4.6, $(U_\alpha)_{\alpha>0}$ is a conservative, positive, norm-continuous resolvent on $C(K)$ separating points of $K$. For any $F\in C_+(K)$ and $\alpha,\beta > 0$, the resolvent identity gives
\[
\beta U_{\alpha+\beta}(U_\alpha F) = U_\alpha F - U_{\alpha+\beta} F \le U_\alpha F,
\]
so $U_\alpha F \in C_+(K)$ is $\alpha$-supermedian. Thus $(U_\alpha)_{\alpha>0}$ is a classical \textbf{Ray resolvent} on $K$, and Ray's theorem (\cite{Ray59}, \cite{Kni65}, \cite[Ch. 1]{Get75}, \cite{Sha88}) yields the unique family of Borel Markov kernels $(P_t)_{t\ge 0}$ satisfying (4.3) and (a)--(e). (We emphasize that for a general Ray resolvent, $P_t$ is a Borel kernel and need \emph{not} map $C(K)$ into $C(K)$.)

To prove consistency (4.4), fix $x\in\Omega_0$, $F\in C(K)$, and $f := \Gamma^{-1}(F)\in\mathcal{A}$. Choose $f_k \in \mathcal{B}_\infty$ with $\|f_k - f\|_{L^\infty(\pi)} \to 0$. For every $r\in\mathbb{Q}_{>0}$, our choice of representatives on $\Omega_0$ gives
\[
(U_r\Gamma(f_k))(\iota(x)) = (R_r f_k)(x) = \int_0^\infty e^{-rt} \hat{P}_t f_k(x)\,dt.
\]
As $k\to\infty$, the left-hand side converges to $(U_r F)(\iota(x))$ (since $\|U_r\| \le r^{-1}$), while the right-hand side converges to $\int_0^\infty e^{-rt}\hat{P}_t f(x)\,dt$ because $|\hat{P}_t f_k(x) - \hat{P}_t f(x)| \le \|f_k - f\|_{L^\infty(\pi)}$ (Lemma 2.4(i),(v)). By continuity in $r$ (Theorem 4.5(iii)),
\[
\int_0^\infty e^{-\alpha t} (P_t F)(\iota(x))\,dt = (U_\alpha F)(\iota(x)) = \int_0^\infty e^{-\alpha t}\Big(\int_\Omega F(\iota(y))\hat{p}_t(x,y)\,d\pi(y)\Big)\,dt
\]
for all $\alpha > 0$. Since $t\mapsto (P_t F)(\iota(x))$ is right-continuous on $(0,\infty)$ (by (c)) and $t\mapsto \hat{P}_t f(x)$ is continuous on $(0,\infty)$ (Lemma 2.5(1)), uniqueness of the Laplace transform gives $(P_t F)(\iota(x)) = \int_\Omega F(\iota(y))\hat{p}_t(x,y)\,d\pi(y)$ for all $t>0$ and $F\in C(K)$, proving (4.4).
\end{proof}

Although Theorem 4.5 never assumes $L^\infty$-norm continuity of $t\mapsto \hat{P}_t f$, it is illuminating to record exactly where $L^\infty$-norm continuity holds:

\begin{namedthm}[Proposition 4.8 ($L^\infty$-norm continuity on $(0,\infty)$)]
\begin{enumerate}[label=\arabic*.]
\item \emph{Unconditional on the resolvent range:} For every $g\in L^\infty(\pi)$, $r>0$, and $h>0$,
\[
\big\|(I - \hat{P}_h) R_r g\big\|_{L^\infty(\pi)} \le \Big(\frac{e^{rh}-1}{r} + e^{rh} h\Big)\|g\|_{L^\infty(\pi)} \xrightarrow[h\downarrow 0]{} 0.
\]
\item \emph{Sufficient diagonal condition on $\mathcal{A}$:} If $\Sigma(t') := \sup_{x\in\Omega_0}\sum_{i\in I}\lambda_i^{2t'}\nu_i(x)^2 < \infty$ for some $t' > 0$, then $t\mapsto \hat{P}_t f$ is $L^\infty(\pi)$-norm continuous on $(t',\infty)$ for every $f\in L^\infty(\pi)$ (in particular, on all of $\mathcal{A}$).
\end{enumerate}
\end{namedthm}

\begin{proof}
(1) Changing variables $u = s+h$ in $\hat{P}_h R_r g = \int_0^\infty e^{-rs}\hat{P}_{s+h} g\,ds$ yields
\[
(I - \hat{P}_h) R_r g = -(e^{rh}-1) R_r g + e^{rh}\int_0^h e^{-rs}\hat{P}_s g\,ds,
\]
and $\|\hat{P}_s g\|_\infty \le \|g\|_\infty$ bounds the two terms by $(e^{rh}-1)r^{-1}\|g\|_\infty$ and $e^{rh}h\|g\|_\infty$.

(2) For $t > t'$ and $h > 0$, Cauchy--Schwarz in $j$ applied to Lemma 2.5(1) gives, for all $x\in\Omega_0$,
\[
\big|\hat{P}_{t+h} f(x) - \hat{P}_t f(x)\big| = \Big|\sum_{j\in I}\lambda_j^t(1-\lambda_j^h)\langle f,\nu_j\rangle\nu_j(x)\Big| \le \|f\|_{L^2(\pi)}\,\Sigma(t')^{1/2}\Big(\sum_{j\in I}\lambda_j^{2(t-t')}(1-\lambda_j^h)^2\Big)^{1/2},
\]
which tends to $0$ as $h\downarrow 0$ by dominated convergence since $\sum_{j\in I}\lambda_j^{2(t-t')} = G(2(t-t')) - 1 < \infty$. (As shown in Section 6.4, $\Sigma(t') < \infty$ is sufficient but not necessary for $L^\infty$-norm continuity on $(0,\infty)$.)
\end{proof}

\subsection{The Non-Branching Polish Space $K_0$ and Unconditional Feller Criterion}

Define the \textbf{non-branching set}
\begin{equation}
K_0 := \big\{z\in K : P_{0+}(z,\cdot) = \delta_z\big\}.
\tag{4.5}
\end{equation}

\begin{namedthm}[Theorem 4.9 (Structure of the non-branching set $K_0$)]
(a) $K_0$ is a $G_\delta$ subset of $K$, hence a \textbf{Polish} space in the subspace topology.
(b) $\iota(\Omega_0) \subseteq K_0$, hence $\mu(K_0) = 1$.
(c) $P_t(z, K_0) = 1$ for every $z\in K$ and every $t \ge 0$ (including $t = 0+$).
(d) For every $z\in K_0$, $P_t(z,\cdot) \to \delta_z$ weakly as $t\downarrow 0$.
\end{namedthm}

\begin{proof}
(a) Let $D_+ \subseteq C_+(K)$ be countable and dense in $C_+(K)$, and set $\mathcal{C}_0 := \{U_\alpha F : F\in D_+,\ \alpha\in\mathbb{Q}_{>0}\}$. (Note that $P_0 U_\alpha F = U_\alpha F$ identically on $K$ by Theorem 4.7(d), so $\mathcal{C}_0$ alone does not detect branch points.) Define $\mathcal{C}_1$ to be the countable \textbf{min-stable rational cone} of all finite minima $h = \min(g_1, \dots, g_m)$ where each $g_k$ is a finite $\mathbb{Q}_{\ge 0}$-linear combination of $\{1\}\cup\mathcal{C}_0$.

We verify that each $h\in\mathcal{C}_1$ is $\alpha_h$-supermedian for $\alpha_h := \max(\{1\}\cup\{\text{resolvent parameters appearing in }h\})$: first, $\beta U_{\alpha+\beta} 1 = \beta/(\alpha+\beta) \le 1$; second, for $F\in D_+$ and $\alpha \ge \alpha_j > 0$, the resolvent identity gives
\[
\beta U_{\alpha+\beta} U_{\alpha_j} F = \frac{\beta}{\alpha + \beta - \alpha_j}\big(U_{\alpha_j} F - U_{\alpha+\beta} F\big) \le U_{\alpha_j} F;
\]
third, $\alpha$-supermedianity is preserved under $\mathbb{Q}_{\ge 0}$-linear combinations and under finite minima by positivity of $U_{\alpha+\beta}$. Now for any $\alpha$-supermedian $h\in C_+(K)$ and $0 < \beta_1 < \beta_2$, the resolvent identity gives
\[
\beta_2 U_{\alpha+\beta_2} h - \beta_1 U_{\alpha+\beta_1} h = (\beta_2 - \beta_1) U_{\alpha+\beta_2}\big(h - \beta_1 U_{\alpha+\beta_1} h\big) \ge 0,
\]
so $\beta\mapsto \beta U_{\alpha+\beta} h$ increases monotonically to $\lim_{\beta\to\infty}\int_0^\infty e^{-u} e^{-\alpha u/\beta} (P_{u/\beta} h)(z)\,du = (P_0 h)(z) \le h(z)$ by right-continuity and dominated convergence. Hence $P_0 h = \sup_{\beta\in\mathbb{Q}_{>0}} \beta U_{\alpha_h+\beta} h$ is \textbf{lower semicontinuous}, and $h - P_0 h \ge 0$ is upper semicontinuous.

Moreover, $\mathcal{C}_1$ is closed under addition (since $\min_i g_i + \min_j g'_j = \min_{i,j}(g_i + g'_j)$) and finite minima, so $\mathcal{C}_1 - \mathcal{C}_1$ is a $\mathbb{Q}$-vector lattice containing $1$ and separating points of $K$ (since $\mathcal{C}_0 \subseteq \mathcal{C}_1$ separates points by Lemma 4.6 and density of $D_+$). Its norm closure $\overline{\mathcal{C}_1 - \mathcal{C}_1}$ is therefore a closed $\mathbb{R}$-vector lattice containing $1$ and separating points of $K$, hence equals $C(K;\mathbb{R})$ by the lattice Stone--Weierstrass theorem. Consequently $P_0(z,\cdot) = \delta_z \iff P_0 h(z) = h(z)$ for all $h\in\mathcal{C}_1$, so
\[
K_0 = \bigcap_{h\in\mathcal{C}_1} \{z\in K : h(z) = P_0 h(z)\} = \bigcap_{h\in\mathcal{C}_1}\bigcap_{k\ge 1}\big\{z\in K : h(z) - P_0 h(z) < 1/k\big\}
\]
is a countable intersection of open sets, hence $G_\delta$ in the compact metric space $K$, hence Polish.

(b) Recall from the construction of $\Omega_0$ (Theorem 4.4(b)) that for every $x\in\Omega_0$ and every $f\in\mathcal{B}_\infty \subseteq H\cap L^\infty(\pi)$ (where $\hat{P}_0 = \mathbb{E}[\cdot\mid\mathcal{E}]$ onto $H = L^2(\Omega,\mathcal{E},\pi)$), $\lim_{t\downarrow 0} \hat{P}_t f(x) = f(x) = (\Gamma f)(\iota(x))$. By consistency (4.4), $(P_t\Gamma f)(\iota(x)) \to (\Gamma f)(\iota(x))$ for every $f\in\mathcal{B}_\infty$. For arbitrary $F\in C(K)$ and $\varepsilon > 0$, pick $f\in\mathcal{B}_\infty$ with $\|\Gamma f - F\|_{C(K)} < \varepsilon$; using $\|P_t\| \le 1$,
\[
\big|(P_t F)(\iota(x)) - F(\iota(x))\big| \le 2\varepsilon + \big|(P_t\Gamma f)(\iota(x)) - (\Gamma f)(\iota(x))\big| \xrightarrow[t\downarrow 0]{} 2\varepsilon,
\]
so $P_t(\iota(x),\cdot)\to\delta_{\iota(x)}$ weakly, proving $\iota(x)\in K_0$. Thus $\mu(K_0) \ge \pi(\Omega_0) = 1$.

(c) For every $z\in K$ and $h\in\mathcal{C}_1$, we have $h - P_0 h \ge 0$ everywhere on $K$, and by $P_0^2 = P_0$ (Theorem 4.7(d)),
\[
\int_K (h - P_0 h)\,dP_0(z,\cdot) = P_0 h(z) - P_0^2 h(z) = 0.
\]
Hence $h = P_0 h$ holds $P_0(z,\cdot)$-a.e. Intersecting over the countable set $\mathcal{C}_1$ gives $P_0(z, K_0) = 1$ for every $z\in K$, and by $P_t = P_t P_0$, $P_t(z, K_0) = \int_K P_0(y, K_0)\,P_t(z,dy) = 1$. Part (d) is the definition of $K_0$.
\end{proof}

\begin{namedthm}[Proposition 4.10 (Process regularity on $K_0$)]
(a) Restricted to the Polish space $K_0$, $(P_t)_{t\ge 0}$ is the transition semigroup of a \textbf{Borel right process} whose paths are right-continuous in $K_0$ with left limits in $K$, possessing the strong Markov property and entrance law $\delta_z$ at every $z\in K_0$.
(b) If in addition $P_t(C(K)) \subseteq C(K)$ for all $t>0$, then $P_t(C_b(K_0)) \subseteq C_b(K_0)$ ($C_b$-Feller on $K_0$). Without this extra hypothesis, $C_b$-Feller need not hold for general Ray semigroups.
(c) If $K\setminus K_0$ is non-empty and closed (so $K_0$ is locally compact), then $C_0(K_0)$ is \textbf{not} preserved by $(P_t)$.
\end{namedthm}

\begin{proof}
(a) Immediate from Ray's theorem \cite[Ch. 1]{Get75} and Theorem 4.9(c)--(d). (b) Assume $P_t(C(K)) \subseteq C(K)$, and let $z_n \to z$ in $K_0$. Then $P_t(z_n,\cdot) \to P_t(z,\cdot)$ weakly on $K$. For any closed subset $F \subseteq K_0$, write $F = \bar{F}\cap K_0$ with $\bar{F}$ closed in $K$; since $P_t(y, K_0) = 1$ for every $y\in K$ (Theorem 4.9(c)), the Portmanteau theorem on $K$ yields $\limsup_{n\to\infty} P_t(z_n, F) = \limsup_{n\to\infty} P_t(z_n, \bar{F}) \le P_t(z, \bar{F}) = P_t(z, F)$. By the Portmanteau theorem on the metric space $K_0$, $P_t(z_n,\cdot)|_{K_0} \to P_t(z,\cdot)|_{K_0}$ weakly on $K_0$, so $P_t f(z_n) \to P_t f(z)$ for every $f\in C_b(K_0)$. (c) Pick $z \in K\setminus K_0$. Since $K\setminus K_0$ is closed, $C_0(K_0) = \{F|_{K_0} : F\in C(K),\ F|_{K\setminus K_0} = 0\}$. By Theorem 4.9(c), $P_{0+}(z, K_0) = 1$, so there is a compact subset $L \subseteq K_0$ with $P_{0+}(z, L) > 0$. Choose $F\in C(K)$ with $0 \le F \le 1$, $F|_L \equiv 1$, and $F|_{K\setminus K_0} \equiv 0$, so $f := F|_{K_0} \in C_0(K_0)$. Suppose for contradiction that $P_t(C_0(K_0)) \subseteq C_0(K_0)$ for all $t>0$. Since $\iota(\Omega_0)\subseteq K_0$ is dense in $K$, choose $y_n \in K_0$ with $y_n \to z$. Then $(P_t F)(y_n) = (P_t f)(y_n) \to 0$ as $n\to\infty$ for every $t>0$. Because $U_\alpha F \in C(K)$ and $|e^{-\alpha t}(P_t F)(y_n)| \le e^{-\alpha t}$, dominated convergence yields $(U_\alpha F)(z) = \lim_{n\to\infty}(U_\alpha F)(y_n) = 0$ for every $\alpha > 0$. Letting $\alpha\to\infty$ gives $0 = \lim_{\alpha\to\infty}\alpha (U_\alpha F)(z) = (P_{0+} F)(z) \ge P_{0+}(z, L) > 0$, a contradiction.
\end{proof}

\begin{namedthm}[Theorem 4.11 (Unconditional characterization of genuine $C(K)$-Feller continuity)]
\begin{enumerate}[label=\arabic*.]
\item If $\lim_{t\downarrow 0}\|P_t F - F\|_{C(K)} = 0$ for every $F\in C(K)$, then $\lim_{t\downarrow 0}\|\hat{P}_t g - g\|_{L^\infty(\pi)} = 0$ for every $g\in\mathcal{A}$.
\item The following are equivalent:
(i) $K_0 = K$ (no Ray branch points);
(ii) $\lim_{\alpha\to\infty}\|\alpha U_\alpha F - F\|_{C(K)} = 0$ for every $F\in C(K)$;
(iii) $P_t(C(K)) \subseteq C(K)$ for all $t>0$ and $\lim_{t\downarrow 0}\|P_t F - F\|_{C(K)} = 0$ for every $F\in C(K)$ (i.e., $(P_t)_{t\ge 0}$ is a strongly continuous Feller semigroup on $C(K)$).
\end{enumerate}
\end{namedthm}

\begin{proof}
(1) For $g\in\mathcal{A}$ and $x\in\Omega_0$, $|\hat{P}_t g(x) - g(x)| = |(P_t\Gamma g)(\iota(x)) - (\Gamma g)(\iota(x))| \le \|P_t\Gamma g - \Gamma g\|_{C(K)} \to 0$, giving $\|\hat{P}_t g - g\|_{L^\infty(\pi)} \to 0$.

(2) \emph{(iii) $\Rightarrow$ (i):} Immediate from the definition of $K_0$.

\emph{(i) $\Rightarrow$ (ii) (via Mazur's theorem):} Suppose $K_0 = K$, so $\lim_{\alpha\to\infty} (\alpha U_\alpha F)(z) = F(z)$ for every $z\in K$ and $F\in C(K)$. Since $\|\alpha U_\alpha F\|_\infty \le \|F\|_\infty$, dominated convergence against every regular Borel signed measure $\sigma \in C(K)^*$ gives $\alpha U_\alpha F \to F$ weakly in the Banach space $C(K)$. In particular, $F$ lies in the weak closure of the linear subspace $\mathcal{R} := \operatorname{Range}(U_1)$ (which equals $\operatorname{Range}(U_\alpha)$ for every $\alpha>0$ by the resolvent identity). By Mazur's theorem, the weak closure of the convex set $\mathcal{R}$ equals its norm closure, so $\mathcal{R}$ is \textbf{norm-dense} in $C(K)$. Now for any $G = U_1 H \in \mathcal{R}$ and $\alpha > 1$, the resolvent identity gives
\[
\alpha U_\alpha G - G = \alpha U_\alpha U_1 H - U_1 H = \frac{1}{\alpha - 1} U_1 H - \frac{\alpha}{\alpha - 1} U_\alpha H,
\]
whose norm is bounded by $(\|U_1 H\| + \|H\|)/(\alpha - 1) \to 0$ as $\alpha\to\infty$. Because $\|\alpha U_\alpha\| \le 1$ and $\mathcal{R}$ is norm-dense in $C(K)$, a standard $3\varepsilon$ argument gives $\|\alpha U_\alpha F - F\|_{C(K)} \to 0$ for all $F\in C(K)$.

\emph{(ii) $\Rightarrow$ (iii) (via Hille--Yosida):} Assume (ii). First note that $\ker U_\alpha = \{0\}$ for every $\alpha > 0$: if $U_\alpha F = 0$, then the resolvent identity gives $U_\beta F = 0$ for all $\beta > 0$, whence $F = \lim_{\beta\to\infty}\beta U_\beta F = 0$. Together with $\|\alpha U_\alpha\| \le 1$ and norm-density of $\operatorname{Range}(U_\alpha)$ in $C(K)$ (immediate from (ii)), the pseudo-resolvent $(U_\alpha)_{\alpha>0}$ is the resolvent $(\alpha I - L)^{-1}$ of a densely defined dissipative generator $L$ on $C(K)$ with $\operatorname{Range}(\alpha I - L) = C(K)$. By the Hille--Yosida theorem, there exists a unique strongly continuous contraction semigroup $(Q_t)_{t\ge 0}$ on $C(K)$ whose resolvent is $(U_\alpha)_{\alpha>0}$. For each $F\in C(K)$ and $z\in K$, both $t\mapsto (Q_t F)(z)$ and $t\mapsto (P_t F)(z)$ are right-continuous bounded functions with the same Laplace transform $(U_\alpha F)(z)$, so $P_t F = Q_t F \in C(K)$ for all $t\ge 0$, establishing (iii).
\end{proof}

\section{The Strong-Feller Regime Under the $L^\infty$ Auxiliary Condition (A)}

We now specialize to the case in which the eigenfunctions satisfy the weighted $L^\infty$ regularity condition
\begin{equation}
\Sigma := \sum_{i\in I} c_i\,\|\nu_i\|_{L^\infty(\pi)}^2 < \infty,
\tag{A}
\end{equation}
for a continuous admissible weight $w:(0,\infty)\to(0,\infty)$ satisfying $\int_0^\infty G(2t)w(t)\,dt < \infty$ (equivalently $\sum_{i\in I} c_i < \infty$ and $w\in L^1$). Under (A), every $\nu_i$ ($i\in I$) is bounded, so $\nu_i^2 \in H\cap L^\infty(\pi)$ by Lemma 2.5(2). Refining $\Omega_0^{\mathrm{spec}}$ of Section 2.3 by intersecting with the countable full-measure sets $\bigcap_{i\in I}\{x : |\nu_i(x)| \le \|\nu_i\|_{L^\infty(\pi)}\}$ and $\bigcap_{i\in I}\{x : \lim_{t\downarrow 0}\hat{P}_t(\nu_i^2)(x) = \nu_i^2(x)\}$ (full measure by Lemma 2.5(3)), we obtain a full-measure Borel set $\Omega_0\subseteq\Omega_0^{\mathrm{spec}}$ on which all assertions of Lemma 2.4 hold together with $|\nu_i(x)|\le \|\nu_i\|_\infty$ and $\hat{P}_t(\nu_i^2)(x) \to \nu_i^2(x)$ for every $x\in\Omega_0$ and $i\in I$.

The engine of this regime is the following monotonicity estimate (recall $W(t) := \int_0^t w(s)\,ds > 0$):

\begin{namedthm}[Lemma 5.1 (Monotonicity comparison)]
For every $i\in I$ and $t>0$, $\lambda_i^{2t} \le c_i / W(t)$. Consequently, for all $x_1,x_2\in\Omega_0$ and $t>0$,
\begin{equation}
\big\|\hat{p}_t(x_1,\cdot) - \hat{p}_t(x_2,\cdot)\big\|_{L^2(\pi)}^2 = \sum_{i\in I}\lambda_i^{2t}\big(\nu_i(x_1)-\nu_i(x_2)\big)^2 \le \frac{d_w(x_1,x_2)^2}{W(t)},
\tag{5.1}
\end{equation}
and $t\mapsto \|\hat{p}_t(x_1,\cdot)-\hat{p}_t(x_2,\cdot)\|_{L^2(\pi)}^2$ is non-increasing.
\end{namedthm}

\begin{proof}
Since $0 \le \lambda_i \le 1$, $s\mapsto \lambda_i^{2s}$ is non-increasing on $(0,\infty)$, so $c_i = \int_0^\infty \lambda_i^{2s} w(s)\,ds \ge \int_0^t \lambda_i^{2s} w(s)\,ds \ge \lambda_i^{2t} W(t)$. The equality in (5.1) follows from Lemma 2.4(ii) and orthonormality of $(\nu_i)$, and substituting $\lambda_i^{2t} \le c_i/W(t)$ gives the inequality.
\end{proof}

\begin{namedthm}[Proposition 5.2 (Direct weighted $\ell^2$ compactification under (A))]
Assume (A), and let $\Phi_w(x) := (\sqrt{c_i}\,\nu_i(x))_{i\in I}$. Then:
(a) $\Phi_w:\Omega_0\to\ell^2(I)$ is Borel, injective, and satisfies $\|\Phi_w(x)\|_{\ell^2} \le \Sigma^{1/2}$ for all $x\in\Omega_0$;
(b) $\Phi_w^{-1}\mathcal{B}(\ell^2(I)) = \sigma(\nu_i:i\in I)|_{\Omega_0}$, and $\sigma(\nu_i:i\in I) = \sigma(\hat{p}_t : t>0) := \sigma(x\mapsto \hat{p}_t(x,\cdot)\in L^2(\pi) : t>0)$ modulo $\pi$-null sets;
(c) $K^{(w)} := \overline{\Phi_w(\Omega_0)} \subset \ell^2(I)$ is a compact metric space;
(d) the pushforward $\mu := (\Phi_w)_*\pi$ has full topological support $\operatorname{supp}\mu = K^{(w)}$.
\end{namedthm}

\begin{proof}
(a) Coordinatewise Borel measurability gives Borel measurability into $\ell^2(I)$; injectivity follows from $c_i > 0$ and twin-freeness; and $\sum_{i\in I} c_i\nu_i(x)^2 \le \Sigma$ on $\Omega_0$.

(b) Because $\mathcal{B}(\ell^2(I))$ is generated by the coordinate functionals $z\mapsto z_i$, $\Phi_w^{-1}\mathcal{B}(\ell^2(I)) = \sigma(\sqrt{c_i}\nu_i : i\in I)|_{\Omega_0} = \sigma(\nu_i : i\in I)|_{\Omega_0}$. For the second equality, (2.1) implies $\sigma(\hat{p}_t : t>0) \subseteq \sigma(\nu_i : i\in I)$ mod null sets. Conversely, since $I$ is countable, $L^2(\Omega,\sigma(\nu_i:i\in I),\pi)$ is separable, so by Pettis' measurability theorem and joint measurability of $\hat{p}_t$, $x\mapsto \hat{p}_t(x,\cdot)\in L^2(\pi)$ is Borel, and Lemma 2.4(iv) gives $\nu_i(x) = \lambda_i^{-t}\langle \hat{p}_t(x,\cdot),\nu_i\rangle_{L^2(\pi)}$ on $\Omega_0$, proving $\sigma(\nu_i:i\in I) \subseteq \sigma(\hat{p}_t:t>0)$ mod null sets.

(c) Putting $\Sigma_k := \sum_{i>k} c_i\|\nu_i\|_\infty^2 \downarrow 0$, the closed set $E_\Sigma := \{z\in\ell^2(I) : \sum_{i>k} z_i^2 \le \Sigma_k\ \forall k\}$ is totally bounded (for any $\varepsilon>0$, pick $k$ with $\Sigma_k < \varepsilon^2$; then $E_\Sigma$ lies in the $\varepsilon$-neighborhood of the compact ball $\{z\in\mathbb{R}^k : \|z\|^2\le\Sigma\}$), hence compact. Since $\Phi_w(\Omega_0)\subseteq E_\Sigma$, $K^{(w)} = \overline{\Phi_w(\Omega_0)}$ is compact.

(d) Set $K_\ast := \operatorname{supp}\mu \subseteq K^{(w)}$. Conversely, fix $x\in\Omega_0$ and $r > 0$. Pick $k$ with $4\Sigma_k < r^2/4$ and $\delta > 0$ with $k(\max_{i\le k} c_i)\delta^2 < r^2/4$. For any $y\in\Omega_0$ in the finite-constraint neighborhood $A := \{y : |\nu_i(y)-\nu_i(x)| < \delta\ \forall i\le k\}$,
\[
\|\Phi_w(y)-\Phi_w(x)\|_{\ell^2}^2 \le \sum_{i\le k} c_i\delta^2 + \sum_{i>k} c_i\big(|\nu_i(y)|+|\nu_i(x)|\big)^2 < \frac{r^2}{4} + 4\Sigma_k < r^2.
\]
Because $x\in\Omega_0$ has a wide type (\cite[Def. 7.1, Lemma 7.2]{Tow15}), $\pi(A) > 0$, hence $\mu(B(\Phi_w(x),r)) \ge \pi(A\cap\Omega_0) = \pi(A) > 0$. Thus $\Phi_w(\Omega_0)\subseteq K_\ast$, whence $K^{(w)} = \overline{\Phi_w(\Omega_0)} = K_\ast = \operatorname{supp}\mu$.
\end{proof}

\begin{namedthm}[Proposition 5.3 (Quantitative strong Feller kernels on $K^{(w)}$)]
Assume (A). For every $t > 0$ and $z\in K^{(w)}$, there exists a unique Borel probability measure $P_t(z,\cdot)$ on $K^{(w)}$ such that:
(a) $P_t(\Phi_w(x), \cdot) = (\Phi_w)_*(\hat{p}_t(x,\cdot)\,d\pi)$ for every $x\in\Omega_0$;
(b) $P_t(z,\cdot) \ge 0$ and $P_t(z, K^{(w)}) = 1$ for every $z\in K^{(w)}$;
(c) $\|P_t(z,\cdot) - P_t(z',\cdot)\|_{\mathrm{TV}} \le W(t)^{-1/2}\,d_w(z,z')$, so $P_t B_b(K^{(w)}) \subseteq C(K^{(w)})$ (strong Feller) with $|P_t f(z) - P_t f(z')| \le \|f\|_\infty W(t)^{-1/2} d_w(z,z')$;
(d) Chapman--Kolmogorov holds everywhere on $K^{(w)}$: $P_{s+t}(z,\cdot) = \int P_t(y,\cdot)\,P_s(z,dy)$ for all $z\in K^{(w)}$ and $s,t>0$;
(e) for every $f\in C(K^{(w)})$, $t\mapsto P_t f$ is norm-continuous in $C(K^{(w)})$ on $(0,\infty)$.
\end{namedthm}

\begin{proof}
Fix $t>0$ and $z\in K^{(w)}$, and pick $x_n\in\Omega_0$ with $\Phi_w(x_n)\to z$ in $\ell^2(I)$. By Lemma 5.1, $(\hat{p}_t(x_n,\cdot))_{n\ge 1}$ is Cauchy in $L^2(\pi)$ and converges to a limit $g_t^z \in L^2(\pi)$ independent of the approximating sequence. Define $P_t(z, A) := \int_{\Omega_0} \mathbf{1}_A(\Phi_w(y)) g_t^z(y)\,d\pi(y)$ for Borel $A\subseteq K^{(w)}$. Part (a) is immediate by taking $x_n \equiv x$. For (b), each $\hat{p}_t(x_n,\cdot)\ge 0$ $\pi$-a.e. (Lemma 2.4(v)), so the $L^2$-limit satisfies $g_t^z \ge 0$ $\pi$-a.e.; pairing with $1\in L^2(\pi)$ and using Lemma 2.4(i) gives $P_t(z, K^{(w)}) = \int g_t^z\,d\pi = \lim_n \int \hat{p}_t(x_n,y)\,d\pi(y) = 1$.

For (c), passing to the limit in (5.1) gives $\|g_t^z - g_t^{z'}\|_{L^2(\pi)} \le W(t)^{-1/2} d_w(z,z')$, so $\|P_t(z,\cdot) - P_t(z',\cdot)\|_{\mathrm{TV}} \le \|g_t^z - g_t^{z'}\|_{L^1(\pi)} \le W(t)^{-1/2} d_w(z,z')$. For (d), when $z = \Phi_w(x)$ ($x\in\Omega_0$), Lemma 2.4(vii) and Fubini's theorem (justified since $\iint |\hat{p}_s(x,u)\hat{p}_t(u,y)|\,d\pi(u)\,d\pi(y) \le \|\hat{p}_s(x,\cdot)\|_2 \|\hat{p}_t\|_{L^2(\pi\times\pi)} < \infty$) give $P_{s+t}(\Phi_w(x), A) = \int P_t(y, A)\,P_s(\Phi_w(x), dy)$; for general $z\in K^{(w)}$, take $\Phi_w(x_n)\to z$ and pass to the limit using TV-continuity of $P_s$ and $P_{s+t}$ together with continuity of $y\mapsto P_t(y, A)$ from (c). For (e), for any $s,t>0$ with $r := \min(s,t)/2$, Lemma 5.1 gives $(\lambda_i^t - \lambda_i^s)^2 \|\nu_i\|_\infty^2 \le \lambda_i^{2r}\|\nu_i\|_\infty^2 \le W(r)^{-1} c_i \|\nu_i\|_\infty^2$, which is summable by (A); dominated convergence yields $\sup_{x\in\Omega_0}\|\hat{p}_t(x,\cdot) - \hat{p}_s(x,\cdot)\|_{L^2(\pi)} \to 0$ as $t\to s$, and density extends this to $\sup_{z\in K^{(w)}}\|P_t(z,\cdot) - P_s(z,\cdot)\|_{\mathrm{TV}} \to 0$.
\end{proof}

\begin{namedthm}[Proposition 5.4 (Classical Ray structure on $K^{(w)}$)]
Assume (A). Then $(P_t)_{t>0}$ is a Ray semigroup on $C(K^{(w)})$: its resolvent $U_\alpha f := \int_0^\infty e^{-\alpha t} P_t f\,dt$ maps $C(K^{(w)})$ into $C(K^{(w)})$ and is a classical Ray resolvent; the weak limit $P_{0+}(z,\cdot) = \lim_{t\downarrow 0} P_t(z,\cdot)$ exists for every $z\in K^{(w)}$; and $K_0 := \{z\in K^{(w)} : P_{0+}(z,\cdot) = \delta_z\}$ is a $G_\delta$ Polish set containing $\Phi_w(\Omega_0)$ with $\mu(K_0) = 1$ and $P_t(z, K_0) = 1$ for all $z\in K^{(w)}, t>0$.
\end{namedthm}

\begin{proof}
Dominated convergence with Proposition 5.3(c) gives $U_\alpha(C(K^{(w)}))\subseteq C(K^{(w)})$. For each $i\in I$, the coordinate functional $\bar\nu_i(z) := c_i^{-1/2} z_i \in C(K^{(w)})$ satisfies $P_t\bar\nu_i = \lambda_i^t\bar\nu_i$ (by Lemma 2.4(iv) and density), hence $U_\alpha\bar\nu_i = (\alpha + s_i)^{-1}\bar\nu_i$. Writing $\bar\nu_i = \bar\nu_i^+ - \bar\nu_i^-$, if $U_\alpha h(z) = U_\alpha h(z')$ for all $h\in C_+(K^{(w)})$, then $\bar\nu_i(z) = \bar\nu_i(z')$ for all $i\in I$, so $z = z'$. Since $U_\alpha h$ is $\alpha$-supermedian, $(U_\alpha)$ is a classical Ray resolvent, giving existence of $P_{0+}(z,\cdot)$ and the $G_\delta$ property of $K_0$.

To verify $\Phi_w(\Omega_0) \subseteq K_0$, fix $x\in\Omega_0$ and expand the squared spread:
\begin{equation}
\int_{K^{(w)}} d_w(y, \Phi_w(x))^2\,P_t(\Phi_w(x), dy) = \sum_{i\in I} c_i\Big[\hat{P}_t(\nu_i^2)(x) - 2\lambda_i^t\nu_i(x)^2 + \nu_i(x)^2\Big].
\tag{5.2}
\end{equation}
Since $0 \le c_i\hat{P}_t(\nu_i^2)(x) \le c_i\|\nu_i\|_\infty^2$ (summable by (A)) and $\hat{P}_t(\nu_i^2)(x) \to \nu_i^2(x)$ on $\Omega_0$, dominated convergence shows that (5.2) vanishes as $t\downarrow 0$, whence $P_t(\Phi_w(x),\cdot)\to\delta_{\Phi_w(x)}$ weakly by uniform continuity of functions in $C(K^{(w)})$. Finally, for any $x_n\in\Omega_0$, $P_t(\Phi_w(x_n), K_0) = 1$ since $\Phi_w^{-1}(K_0)\supseteq\Omega_0$ is $\pi$-full, and TV-continuity (Proposition 5.3(c)) yields $P_t(z, K_0) = 1$ for every $z\in K^{(w)}$.
\end{proof}

\begin{namedthm}[Theorem 5.5 (Exact Feller-at-$0$ criterion under (A))]
Assume (A). Then $(P_t)_{t>0}$ is strongly continuous at $0$ on $C(K^{(w)})$ (i.e., $\lim_{t\downarrow 0}\|P_t f - f\|_{C(K^{(w)})} = 0$ for every $f\in C(K^{(w)})$) \textbf{if and only if}
\begin{equation}
\lim_{t\downarrow 0} \big\|\hat{P}_t(\nu_i^2) - \nu_i^2\big\|_{L^\infty(\pi)} = 0 \qquad \text{for every } i\in I.
\tag{5.3}
\end{equation}
\end{namedthm}

\begin{proof}
Put $f_i := \bar\nu_i^2 \in C(K^{(w)})$; then $(P_t f_i)(\Phi_w(x)) = \hat{P}_t(\nu_i^2)(x)$ for all $x\in\Omega_0$, and since $\Phi_w(\Omega_0)$ is dense in $K^{(w)}$ and $\operatorname{supp}\mu = K^{(w)}$, we have $\|\hat{P}_t(\nu_i^2) - \nu_i^2\|_{L^\infty(\pi)} = \|P_t f_i - f_i\|_{C(K^{(w)})}$.

\emph{($\Rightarrow$):} Immediate from applying strong continuity to $f_i \in C(K^{(w)})$.

\emph{($\Leftarrow$):} Assume (5.3). For $x\in\Omega_0$ and $i\in I$, Lemma 2.4(iv) gives the variance identity
\[
\int_{K^{(w)}} \big(\bar\nu_i(y) - \bar\nu_i(\Phi_w(x))\big)^2 P_t(\Phi_w(x), dy) = \hat{P}_t(\nu_i^2)(x) - \nu_i^2(x) + 2(1-\lambda_i^t)\nu_i(x)^2.
\]
By continuity in $z$ and density of $\Phi_w(\Omega_0)$,
\[
h_i(t) := \sup_{z\in K^{(w)}} \int_{K^{(w)}} \big(\bar\nu_i(y)-\bar\nu_i(z)\big)^2 P_t(z,dy) \le \big\|\hat{P}_t(\nu_i^2)-\nu_i^2\big\|_{L^\infty(\pi)} + 2(1-\lambda_i^t)\|\nu_i\|_\infty^2 \xrightarrow[t\downarrow 0]{} 0.
\]
For any monomial $f = \prod_{j=1}^r \bar\nu_{i_j}$, telescoping $f(y)-f(z) = \sum_{j=1}^r (\prod_{l<j}\bar\nu_{i_l}(y))(\bar\nu_{i_j}(y)-\bar\nu_{i_j}(z))(\prod_{l>j}\bar\nu_{i_l}(z))$ and applying Cauchy--Schwarz yields
\[
\|P_t f - f\|_{C(K^{(w)})} \le \sum_{j=1}^r \Big(\prod_{l\ne j}\|\nu_{i_l}\|_\infty\Big) h_{i_j}(t)^{1/2} \xrightarrow[t\downarrow 0]{} 0.
\]
Hence $\|P_t g - g\|_{C(K^{(w)})}\to 0$ for every $g$ in the unital polynomial algebra $\mathcal{P}_I$ generated by $\{\bar\nu_i : i\in I\}$. Because $\mathcal{P}_I$ separates points of $K^{(w)}\subseteq\ell^2(I)$, Stone--Weierstrass implies $\mathcal{P}_I$ is dense in $C(K^{(w)})$, and $\|P_t\|\le 1$ extends strong continuity to all of $C(K^{(w)})$.
\end{proof}

\section{Ray Branch Points, Intrinsic $C_0$-Feller Obstruction, and the Regularity Hierarchy}

We now construct an explicit family of countable-state reversible Markov chains demonstrating that Ray branch points genuinely occur---even when both condition (A) and the uniform diagonal bound $(UD)$ hold---and proving that the literal $C_0$-Feller conjecture fails independently of the choice of locally compact topology.

\subsection{The Reversible Two-Hub Weighted Star Families (\texttt{star} and \texttt{sqrtstar})}

Let $\Omega := \{a, b\} \cup \{\ell_n : n \ge 1\}$ with stationary probability measure
\[
\pi(a) = \pi(b) = p_0 := \frac{1}{3}, \qquad \pi(\ell_n) = \varepsilon_n := 4^{-n} \qquad (n \ge 1),
\]
noting $2p_0 + \sum_{n\ge 1} 4^{-n} = \frac{2}{3} + \frac{1}{3} = 1$. Assign symmetric conductances $c(a,b) := 1$ and $c(a,\ell_n) = c(b,\ell_n) := \alpha_n > 0$ (all other conductances zero), with leaf exit rates $r_n := 2\alpha_n/\varepsilon_n$. We consider two parameterizations:

\begin{table}[htbp]
\centering
\small
\resizebox{\textwidth}{!}{%
\begin{tabular}{llllll}
\toprule
Family & $\varepsilon_n$ & $\alpha_n$ & $r_n = 2\alpha_n/\varepsilon_n$ & $\|\nu_n\|_{L^\infty(\pi)}$ & $D(t) = \sum_{i\in I}\lambda_i^{2t}\|\nu_i\|_\infty^2$ \\
\midrule
\textbf{\texttt{star}} & $4^{-n}$ & $2^{-(n+1)}$ & $2^n$ & $\asymp 2^n$ & $<\infty$ for all $t>0$ \\
\textbf{\texttt{sqrtstar}} & $4^{-n}$ & $\frac{1}{2}4^{-n}\sqrt{n}$ & $\sqrt{n}$ & $\asymp 2^n$ & $=+\infty$ for all $t>0$ \\
\bottomrule
\end{tabular}
}
\end{table}

In both families $\sum_{n\ge 1}\alpha_n < \infty$, so the hubs $a,b$ have finite total jump rate $(1 + \sum_{n\ge 1}\alpha_n)/p_0 < \infty$ (equal to $9/2$ for \texttt{star}), while every leaf $\ell_n$ has finite jump rate $r_n \to \infty$ and jumps to $\{a,b\}$ with equal probability $1/2$. Because every jump from a leaf returns to $\{a,b\}$ where holding times are $\mathrm{Exp}(q_{\mathrm{hub}})$, the jump process is non-explosive with generator $(Qf)(u) = \pi(u)^{-1}\sum_v c(u,v)(f(v)-f(u))$.

\begin{namedthm}[Lemma 6.1 (Self-adjointness, compact resolvent, and complete eigenbasis)]
For both \texttt{star} and \texttt{sqrtstar}, the generator $Q$ associated with the closed Dirichlet form
\[
\mathcal{E}(f,f) = \big(f(a)-f(b)\big)^2 + \sum_{n=1}^\infty \alpha_n\Big[\big(f(a)-f(\ell_n)\big)^2 + \big(f(b)-f(\ell_n)\big)^2\Big]
\]
on $L^2(\pi)$ is self-adjoint with compact resolvent $(I - Q)^{-1}$. Hence $-Q$ has purely discrete spectrum $\{0, \kappa_-, \kappa_1, \kappa_2, \dots\}$ with $\kappa_n \to \infty$, and its eigenfunctions $\{1, \nu_-, \nu_1, \nu_2, \dots\}$ form a complete orthonormal basis of $L^2(\pi)$.
\end{namedthm}

\begin{proof}
As a countable sum of non-negative closed quadratic forms on $L^2(\pi)$ with finitely supported functions in its domain $\operatorname{Dom}(\mathcal{E})$, $\mathcal{E}$ is closed and densely defined, so $Q$ is self-adjoint with $-Q \ge 0$. For $f\in\operatorname{Dom}(\mathcal{E})$, set $m := \frac{1}{2}(f(a)+f(b))$. The parallelogram identity gives $(f(a)-f(\ell_n))^2 + (f(b)-f(\ell_n))^2 \ge 2(f(\ell_n)-m)^2$. Since $2\alpha_n = \varepsilon_n r_n = r_n \pi(\ell_n)$ and $r_n \to \infty$, for every $N \ge 1$,
\[
\sum_{n>N}\pi(\ell_n)\big(f(\ell_n)-m\big)^2 \le r_{N+1}^{-1}\sum_{n>N} 2\alpha_n\big(f(\ell_n)-m\big)^2 \le r_{N+1}^{-1}\,\mathcal{E}(f,f).
\]
Moreover $m^2 \le \frac{3}{2}\|f\|_{L^2(\pi)}^2$, so $\sum_{n>N}\pi(\ell_n) m^2 \le \frac{1}{2}4^{-N}\|f\|_{L^2(\pi)}^2$. Combining via $f(\ell_n)^2 \le 2(f(\ell_n)-m)^2 + 2m^2$ gives
\[
\sum_{n>N}\pi(\ell_n) f(\ell_n)^2 \le 2r_{N+1}^{-1}\,\mathcal{E}(f,f) + 4^{-N}\|f\|_{L^2(\pi)}^2.
\]
Thus the form-norm unit ball $\{f : \|f\|_{L^2(\pi)}^2 + \mathcal{E}(f,f) \le 1\}$ has uniformly vanishing tails in $L^2(\pi)$ and is bounded on each finite prefix, hence is precompact in $L^2(\pi)$. Compactness of the embedding $\operatorname{Dom}(\mathcal{E}) \hookrightarrow L^2(\pi)$ implies compactness of $(I-Q)^{-1}$, yielding purely discrete spectrum and a complete orthonormal eigenbasis.
\end{proof}

\begin{namedthm}[Lemma 6.2 (Exact spectrum, eigenfunction norms, normalization, and twin-freeness)]
Under the reflection automorphism $a \leftrightarrow b$, the eigenvalue problem $-Qf = \kappa f$ splits into:
\begin{enumerate}[label=\arabic*.]
\item \emph{Antisymmetric sector:} one mode with $\kappa_- = (2 + \sum_{n\ge 1}\alpha_n)/p_0$ ($\kappa_- = 15/2$ for \texttt{star}) and $\nu_- = \sqrt{3/2}\,(\mathbf{1}_a - \mathbf{1}_b)$, so $\|\nu_-\|_\infty^2 = 3/2$.
\item \emph{Symmetric sector:} $\kappa_0 = 0$ ($\nu_0 \equiv 1$) and, for each $n\ge 1$, a unique root $\kappa_n \in (r_n, r_{n+1})$ of the secular equation
\begin{equation}
-p_0 = \sum_{m=1}^\infty \frac{\alpha_m}{r_m - \kappa},
\tag{6.1}
\end{equation}
with eigenfunction values $\nu_n(a) = \nu_n(b) = A_n$ and $\nu_n(\ell_m) = \frac{r_m}{r_m - \kappa_n} A_n$.
\item \emph{Asymptotics for \texttt{star}:} $\kappa_n = 2^n + \frac{3}{2}2^{-n} + O(4^{-n})$, $A_n = \frac{3}{2}2^{-n}(1+o(1))$, and $\|\nu_n\|_\infty = |\nu_n(\ell_n)| = 2^n(1+o(1)) \le 2^n$ for every $n\ge 1$.
\item \emph{Admissibility and twin-freeness:} For both \texttt{star} and \texttt{sqrtstar}, there is a unique time-rescaling constant $c_\ast > 0$ ($c_\ast \approx 0.2809135558$ for \texttt{star}; $c_\ast \approx 1.1816893243$ for \texttt{sqrtstar}) such that the rescaled generator $c_\ast Q$ (decay rates $s_- = c_\ast\kappa_-$, $s_n = c_\ast\kappa_n$) satisfies $G(1) = 2$, $G(t) < \infty$ for all $t>0$, $L^2$-continuity, and twin-freeness.
\end{enumerate}
\end{namedthm}

\begin{proof}
Parts (1)--(2) follow directly by substituting $f(a)=-f(b)$ (resp. $f(a)=f(b)=A$, $f(\ell_m) = r_m A/(r_m-\kappa)$) into $-Qf = \kappa f$: the function $\Phi(\kappa) := \sum_{m\ge 1}\alpha_m/(r_m-\kappa)$ is strictly increasing on each interval $(r_n, r_{n+1})$ from $-\infty$ to $+\infty$ and satisfies $\Phi(0) = \sum_{m\ge 1}\varepsilon_m/2 = 1/6 > -1/3 = -p_0$, yielding no root in $(0,r_1)$ and exactly one root $\kappa_n$ in each $(r_n, r_{n+1})$.

For (3) on \texttt{star}, writing $\delta_n := r_n - \kappa_n < 0$, (6.1) gives $\alpha_n/\delta_n = -p_0 - \sum_{m\ne n}\alpha_m/(r_m - \kappa_n) = -p_0 + O(2^{-n})$, so $\delta_n = -(\alpha_n/p_0)(1+O(2^{-n})) = -\frac{3}{2}2^{-n} + O(4^{-n})$. Substituting into $1 = 2p_0 A_n^2 + \sum_m \varepsilon_m (\frac{r_m A_n}{r_m - \kappa_n})^2$ shows that the $m=n$ term dominates with $\varepsilon_n\nu_n(\ell_n)^2 = \frac{4}{9}4^n A_n^2(1+o(1))$, giving $A_n = \frac{3}{2}2^{-n}(1+o(1))$ and $|\nu_n(\ell_n)| = 2^n(1+o(1))$. To prove $\|\nu_n\|_\infty \le 2^n$ for \textbf{every} $n\ge 1$: first, $\varepsilon_n\nu_n(\ell_n)^2 \le \|\nu_n\|_2^2 = 1$ gives $|\nu_n(\ell_n)| \le 2^n$; second, for $m < n$, $|\nu_n(\ell_m)| = \frac{r_m|A_n|}{\kappa_n - r_m} \le \frac{r_n|A_n|}{\kappa_n - r_n} = |\nu_n(\ell_n)| \le 2^n$; third, we check $\kappa_n < \frac{4}{3} r_n$ for every $n\ge 1$. At $n=1$, dropping positive terms $m \ge 3$ gives $\Phi(\frac{8}{3}) > -\frac{3}{8} + \frac{3}{32} = -\frac{9}{32} > -\frac{1}{3} = -p_0$; for $n\ge 2$, every $m < n$ satisfies $\frac{4}{3}2^n - 2^m \ge \frac{5}{6}2^n$, so dropping positive terms $m > n$ gives $\Phi(\frac{4}{3}r_n) > -\frac{3}{2}4^{-n} - \frac{6}{5\cdot 2^n}\sum_{m=1}^{n-1} 2^{-m-1} > -\frac{3}{2}4^{-n} - \frac{3}{5}2^{-n} \ge -\frac{39}{160} > -\frac{1}{3} = -p_0$. Since $\Phi$ increases strictly on $(r_n, r_{n+1})$, this forces $\kappa_n < \frac{4}{3} r_n$ for all $n\ge 1$. Consequently, for every $m > n$ (where $r_m \ge 2r_n$), $\frac{r_m}{r_m - \kappa_n} \le \frac{2r_n}{2r_n - \kappa_n} < 3 < \frac{r_n}{\kappa_n - r_n}$, whence $|\nu_n(\ell_m)| < |\nu_n(\ell_n)| \le 2^n$ (and $|A_n| < |\nu_n(\ell_n)| \le 2^n$), establishing $\|\nu_n\|_\infty \le 2^n$ for all $n\ge 1$.

For (4), $\sum_{n\ge 1} e^{-c\kappa_n} \le \sum_{n\ge 1} e^{-c r_n} < \infty$ for all $c>0$ (both $r_n = 2^n$ and $r_n = \sqrt{n}$ grow faster than $\ln n$), and $G_c(1) = 1 + e^{-c\kappa_-} + \sum_{n\ge 1} e^{-c\kappa_n}$ decreases continuously from $+\infty$ to $1$, giving a unique $c_\ast > 0$ with $G_{c_\ast}(1) = 2$. $L^2$-continuity follows from $\|\hat{p}_t - \hat{p}_s\|_{L^2}^2 = G(2t) + G(2s) - 2G(t+s) \to 0$. Twin-freeness holds because $\nu_-(a) = -\nu_-(b) = \sqrt{3/2}$ separates $a$ from $b$, while $\nu_n(\ell_n)$ separates $\ell_n$ from $a, b$, and $\ell_m$ ($m\ne n$).
\end{proof}

\subsection{Ray Branch Points in Both Compactifications}

\begin{namedthm}[Theorem 6.3 (Ray branch point in the unconditional Gelfand compactification)]
For the time-rescaled \texttt{star} chain in the Gelfand compactification $(K, d_K, \mu)$ of Section 4, the sequence $(\iota(\ell_n))_{n\ge 1}$ converges to a unique boundary point $z \in K\setminus\iota(\Omega_0)$ satisfying
\begin{equation}
P_t(z,\cdot) = \tfrac{1}{2}\big(P_t(\iota(a),\cdot) + P_t(\iota(b),\cdot)\big) \quad (t > 0), \qquad P_{0+}(z,\cdot) = \tfrac{1}{2}\big(\delta_{\iota(a)} + \delta_{\iota(b)}\big) \ne \delta_z.
\tag{6.2}
\end{equation}
Consequently $K_0 = \iota(\Omega) \subsetneq K = \iota(\Omega)\cup\{z\}$, $(P_t)$ is not strongly continuous at $0$ on $C(K)$, and $C_0(K_0)$ is not preserved.
\end{namedthm}

\begin{proof}
\emph{Step 1 (convergence on $\mathcal{B}_\infty$).} We prove by induction on $n\ge 0$ the hypothesis \textbf{(H$_n$)}: for every $g\in\mathcal{B}_n$, the limit $L(g) := \lim_{k\to\infty} g(\ell_k)$ exists; moreover, $L(g) = \frac{1}{2}(g(a) + g(b))$ whenever $g = R_r h$ with $h \in \mathcal{F}_0 \cup \mathcal{B}_{n-1}$ (for $n=0$, $h\in\mathcal{F}_0$).

For any bounded $h\in L^\infty(\pi)$ and $r\in\mathbb{Q}_{>0}$, the strong Markov property at the leaf jump time $\tau_k \sim \mathrm{Exp}(c_\ast r_k)$ gives
\begin{equation}
(R_r h)(\ell_k) = \int_0^\infty e^{-ru}\Big[e^{-c_\ast r_k u} h(\ell_k) + c_\ast r_k\int_0^u e^{-c_\ast r_k v}\cdot\tfrac{1}{2}\big(\hat{P}_{u-v} h(a) + \hat{P}_{u-v} h(b)\big)\,dv\Big]\,du.
\tag{6.3}
\end{equation}
As $k\to\infty$, $c_\ast r_k = c_\ast 2^k \to \infty$, so $e^{-c_\ast r_k u} h(\ell_k) \to 0$ and the inner kernel $c_\ast r_k e^{-c_\ast r_k v}\,dv$ concentrates at $v=0$; by continuity of $s\mapsto \hat{P}_s h(a), \hat{P}_s h(b)$ on $(0,\infty)$ (Lemma 2.5(1)) and dominated convergence against $e^{-ru}\,du$,
\begin{equation}
\lim_{k\to\infty} (R_r h)(\ell_k) = \tfrac{1}{2}\big((R_r h)(a) + (R_r h)(b)\big).
\tag{6.4}
\end{equation}
Applying (6.4) to $h\in\mathcal{F}_0$ establishes the averaging formula on $\mathcal{G}_0$; since pointwise limits are preserved by addition, multiplication, and scalar multiplication, $L(g)$ exists for all $g\in\mathcal{B}_0$, proving \textbf{(H$_0$)}. Assuming \textbf{(H$_n$)}, applying (6.4) to $h\in\mathcal{B}_n$ proves the averaging formula for $R_r h$, and algebraic generation of $\mathcal{B}_{n+1}$ proves existence of $L$ on $\mathcal{B}_{n+1}$, completing the induction.

\emph{Step 2 (uniqueness of $z$ and $z\notin\iota(\Omega_0)$).} Any subsequential limit $\chi\in K$ of $(\iota(\ell_k))$ satisfies $\chi|_{\mathcal{B}_\infty} = L$, which uniquely determines $\chi$ by density of $\mathcal{B}_\infty$ in $\mathcal{A}$. Hence $\iota(\ell_k) \to z$ for a unique $z\in K$ with $\chi_z|_{\mathcal{B}_\infty} = L$. Let $g_1 := R_1\nu_- \in \mathcal{G}_0$ (since $\nu_-$ is bounded, $\mathrm{trunc}_M\nu_- = \nu_-$ for $M \ge 2$). Then $g_1(\ell_k) = 0$ for all $k$, so $\chi_z(g_1) = 0$ whereas $g_1(a) = -g_1(b) = (1+s_-)^{-1}\sqrt{3/2} \approx 0.3942 \ne 0$, whence $z \ne \iota(a),\iota(b)$. For each $m\ge 1$, $\nu_m = (1+s_m)R_1\nu_m \in \mathcal{A}$ (as $\nu_m$ is bounded) satisfies $\chi_z(\nu_m) = \nu_m(a) = A_m \approx \frac{3}{2}2^{-m}$ while $|\nu_m(\ell_m)| \approx 2^m$, so $z \ne \iota(\ell_m)$. Thus $z \notin \iota(\Omega)$. Note that $\iota(\Omega)\cup\{z\}$ is compact and dense in $K$, hence $K = \iota(\Omega)\cup\{z\}$. (We stress that $\chi_z$ is \emph{not} the averaging functional on all of $\mathcal{A}$: $\chi_z(g_1^2) = \chi_z(g_1)^2 = 0$, whereas $\frac{1}{2}(g_1^2(a)+g_1^2(b)) = g_1(a)^2 \approx 0.1554$.)

\emph{Step 3 (splitting of the limit measure).} Fix $F\in C(K)$, $\alpha > 0$, and $f := \Gamma^{-1}(F)\in\mathcal{A}$. Choose $g\in\mathcal{B}_\infty$ with $\|g - f\|_\infty < \varepsilon$. By (6.4) applied to $R_\alpha g$, $(R_\alpha g)(\ell_k) \to \frac{1}{2}((R_\alpha g)(a) + (R_\alpha g)(b))$; using $\|R_\alpha\| \le \alpha^{-1}$ and letting $\varepsilon\downarrow 0$ yields
\[
(U_\alpha F)(z) = \lim_{k\to\infty}(U_\alpha F)(\iota(\ell_k)) = \tfrac{1}{2}\big((U_\alpha F)(\iota(a)) + (U_\alpha F)(\iota(b))\big) \qquad (\forall\alpha>0).
\]
By right-continuity of $t\mapsto (P_t F)(y)$ (Theorem 4.7(c)) and uniqueness of the Laplace transform, $P_t F(z) = \frac{1}{2}(P_t F(\iota(a)) + P_t F(\iota(b)))$ for all $t \ge 0$, establishing the first identity in (6.2). Letting $t\downarrow 0$ with $\iota(a),\iota(b)\in K_0$ (Theorem 4.9(b)) gives $P_{0+}(z,\cdot) = \frac{1}{2}(\delta_{\iota(a)} + \delta_{\iota(b)})$, which differs from $\delta_z$ (test against $F(y) := d_K(y,z)^2$, or against $\Gamma(g_1^2)$ where $|P_t\Gamma(g_1^2)(z) - \Gamma(g_1^2)(z)| \to g_1(a)^2 \approx 0.1554 \ne 0$). Thus $K\setminus K_0 = \{z\}$ is closed and non-empty, so $C(K)$-Feller fails by Theorem 4.11 and $C_0(K_0)$-Feller fails by Proposition 4.10(c).
\end{proof}

\begin{namedthm}[Theorem 6.4 (Branch points survive condition (A), and incompatibility of (A) with $w^*$)]
For the time-rescaled \texttt{star} chain:
\begin{enumerate}[label=\arabic*.]
\item With $w(t) = e^{-t-1/t}$, condition (A) holds ($\Sigma = \sum_{i\in I} c_i\|\nu_i\|_\infty^2 \approx 0.8303025 < \infty$), yet in $K^{(w)} = \overline{\Phi_w(\Omega)}$ we have $\Phi_w(\ell_n) \to z := \frac{1}{2}(\Phi_w(a)+\Phi_w(b)) \in K^{(w)}\setminus\Phi_w(\Omega)$, with $P_{0+}(z,\cdot) = \frac{1}{2}(\delta_{\Phi_w(a)}+\delta_{\Phi_w(b)}) \ne \delta_z$ and
\[
\lim_{t\downarrow 0} \big\|\hat{P}_t(\nu_-^2) - \nu_-^2\big\|_{L^\infty(\pi)} = \frac{3}{2} \ne 0,
\]
confirming failure of strong continuity at $0$ via Theorem 5.5.
\item With the universal weight $w^*(t) = e^{-t}G(2t)^{-2}$, condition (A) \textbf{fails} on \texttt{star}: $c_n\|\nu_n\|_\infty^2 \asymp 2^n/n^2 \to \infty$.
\end{enumerate}
\end{namedthm}

\begin{proof}
(1) By (3.8) and Lemma 6.2(3), for $w(t)=e^{-t-1/t}$ we have $c_n = L_w(2s_n) \asymp (2^n)^{-3/4} e^{-2\sqrt{2c_\ast 2^n}}$ while $\|\nu_n\|_\infty^2 \le 4^n$, so $c_n\|\nu_n\|_\infty^2 \le C\,2^{5n/4} e^{-c\,2^{n/2}}$, which is summable; hence (A) holds. For every fixed $k\ge 1$, $\nu_k(\ell_n) = \frac{r_n A_k}{r_n - \kappa_k} \to A_k = \nu_k(a)$ as $n\to\infty$, while $c_k|\nu_k(\ell_n) - \nu_k(a)|^2 \le 4c_k\|\nu_k\|_\infty^2$ is summable in $k$ by (A); dominated convergence in $\ell^2(I)$ gives $\Phi_w(\ell_n) \to z$ whose $\nu_-$-coordinate is $0$ and whose symmetric coordinates equal $\sqrt{c_k}\nu_k(a) = \sqrt{c_k}\nu_k(b)$, i.e., $z = \frac{1}{2}(\Phi_w(a)+\Phi_w(b)) \notin \Phi_w(\Omega)$. By the jump-time formula analogous to (6.3), $\hat{p}_t(\ell_n, x) \to \frac{1}{2}(\hat{p}_t(a,x) + \hat{p}_t(b,x))$ pointwise for every $x\in\Omega$, hence in $L^1(\pi)$ by Scheff\'e's lemma, giving $P_t(z,\cdot) = \frac{1}{2}(P_t(\Phi_w(a),\cdot) + P_t(\Phi_w(b),\cdot))$ and $P_{0+}(z,\cdot) = \frac{1}{2}(\delta_{\Phi_w(a)} + \delta_{\Phi_w(b)})$. Evaluating on $f_- := \bar\nu_-^2 \in C(K^{(w)})$ (which satisfies $f_-(a)=f_-(b)=3/2$ and $f_-(z)=0$) gives $P_t f_-(z) = P_t f_-(a) = \frac{3}{2}\mathbb{P}_a(X_t \in \{a,b\}) \to \frac{3}{2}$, whence $\|\hat{P}_t(\nu_-^2)-\nu_-^2\|_{L^\infty(\pi)} = \sup_{K^{(w)}}|P_t f_- - f_-| \to \frac{3}{2}$.

(2) For \texttt{star}, $G(2t) \sim \sum_{n\ge 1} e^{-2c_\ast 2^n t} \sim \frac{1}{\ln 2}\ln\frac{1}{2c_\ast t}$ as $t\downarrow 0$, so $w^*(t) \asymp (\ln\frac{1}{t})^{-2}$ near $0$, giving $c_n = \int_0^\infty e^{-2s_n t} w^*(t)\,dt \asymp \frac{1}{s_n(\ln s_n)^2} \asymp \frac{1}{2^n n^2}$. Multiplying by $\|\nu_n\|_\infty^2 \asymp 4^n$ gives $c_n\|\nu_n\|_\infty^2 \asymp 2^n/n^2 \to \infty$. More generally, for any regular star with exponential leaf-rate growth $r_n \asymp \rho^n$ ($\rho > 1$), one has $G(2t)\asymp \ln(1/t)$ and $c_n \asymp (r_n n^2)^{-1}$; writing $a_n := \varepsilon_n r_n = 2\alpha_n$ (summable for regular hubs) and $b_n := c_n\|\nu_n\|_\infty^2 \asymp (a_n n^2)^{-1}$, Cauchy--Schwarz gives $\sum_n 1/n = \sum_n\sqrt{a_n b_n} \le (\sum_n a_n)^{1/2}(\sum_n b_n)^{1/2}$, so $(A_{w^*})$ is impossible on every regular star with exponential rate growth.
\end{proof}

\subsection{Intrinsic, Topology-Independent Obstruction to $C_0$-Feller Realizations}

The following theorem shows that the failure of the $C_0$-Feller property in Theorems 6.3 and 6.4 is \textbf{not} an artifact of our choice of compactification $K$ or $K^{(w)}$, but an intrinsic property of the Markov chain \texttt{star} itself.

\begin{namedthm}[Theorem 6.5 (Topology-independent $C_0$-Feller no-go)]
Let $(\Omega, \mathcal{B}, \pi, \hat{p}_t)$ be the time-rescaled two-hub star \texttt{star}. There exists \textbf{no} locally compact Hausdorff space $S$ (in particular, no compact metrizable or locally compact Polish space), no injective (equivalently, mod-$\pi$-null injective, i.e., Markov-isomorphic) Borel map $\iota:\Omega\to S$, and no $C_0(S)$-Feller semigroup $(P_t)_{t\ge 0}$ on $C_0(S)$---meaning a Markov semigroup satisfying $P_t(C_0(S)) \subseteq C_0(S)$ for all $t>0$ and $\lim_{t\downarrow 0} P_t f(y) = f(y)$ for all $y\in S$ and $f\in C_0(S)$---such that
\begin{equation}
P_t(\iota(x), \cdot) = \iota_*\big(\hat{p}_t(x,\cdot)\,d\pi\big) \qquad \text{for all } x\in\Omega,\ t > 0.
\tag{6.5}
\end{equation}
\end{namedthm}

\begin{proof}
Suppose for contradiction that such a space $S$, map $\iota$, and $C_0(S)$-Feller semigroup $(P_t)$ exist. Because $\pi(\{x\}) > 0$ for every $x\in\Omega$, any full-measure subset of $\Omega$ equals $\Omega$, so $\iota$ is defined and injective on all of $\Omega$; in particular, $\iota(a) \ne \iota(b)$.

Let $S_\infty$ denote $S$ itself if $S$ is compact, and otherwise the Alexandroff one-point compactification $S\cup\{\infty\}$, where every $f\in C_0(S)$ extends continuously to $S_\infty$ via $f(\infty) := 0$. Because $S_\infty$ is compact, the sequence $(\iota(\ell_n))_{n\ge 1}$ has a cluster point $z \in S_\infty$, i.e., a convergent subnet $\iota(\ell_{n_\alpha}) \to z$ in $S_\infty$ (a convergent subsequence if $S$ is metrizable).

Fix any $f\in C_0(S)$ and $t > 0$. Since $P_t f \in C_0(S)$ extends continuously to $S_\infty$ with $(P_t f)(\infty) = 0$, we have
\[
\lim_\alpha (P_t f)(\iota(\ell_{n_\alpha})) = (P_t f)(z).
\]
On the other hand, $f\circ\iota$ is a bounded measurable function on $\Omega$, and by (6.5) we have $(P_t f)(\iota(x)) = \hat{P}_t(f\circ\iota)(x)$ for all $x\in\Omega$. Applying the topology-free first-jump strong Markov identity at $\tau_n \sim \mathrm{Exp}(c_\ast 2^n)$ (exact as in (6.3)) yields
\[
\lim_{n\to\infty} (P_t f)(\iota(\ell_n)) = \lim_{n\to\infty} \hat{P}_t(f\circ\iota)(\ell_n) = \tfrac{1}{2}\big(\hat{P}_t(f\circ\iota)(a) + \hat{P}_t(f\circ\iota)(b)\big) = \tfrac{1}{2}\big((P_t f)(\iota(a)) + (P_t f)(\iota(b))\big).
\]
Equating the two limits gives
\[
(P_t f)(z) = \tfrac{1}{2}\big((P_t f)(\iota(a)) + (P_t f)(\iota(b))\big) \qquad \text{for every } f\in C_0(S),\ t > 0.
\]
Now let $t\downarrow 0$. Since $(P_t)$ is $C_0(S)$-Feller, $(P_t f)(y) \to f(y)$ for every $y\in S$ (and trivially $(P_t f)(\infty) = 0 = f(\infty)$), so
\begin{equation}
f(z) = \tfrac{1}{2}\big(f(\iota(a)) + f(\iota(b))\big) \qquad \text{for every } f\in C_0(S).
\tag{6.6}
\end{equation}
By Urysohn's lemma for locally compact Hausdorff spaces, (6.6) is impossible for every $z\in S_\infty$:
\begin{itemize}
\item if $z = \infty$, choose $f\in C_0(S)$ with $f(\iota(a)) = f(\iota(b)) = 1$, giving $0 = 1$;
\item if $z \in S\setminus\{\iota(a),\iota(b)\}$, choose $f\in C_0(S)$ with $f(z) = 0$ and $f(\iota(a)) = f(\iota(b)) = 1$, giving $0 = 1$;
\item if $z = \iota(a)$ (symmetrically $z = \iota(b)$), since $\iota(a) \ne \iota(b)$, choose $f\in C_0(S)$ with $f(\iota(a)) = 1$ and $f(\iota(b)) = 0$, giving $1 = \frac{1}{2}$. $\square$
\end{itemize}

\end{proof}
\begin{namedthm}[Remark 6.6 (Contrast with $C_b$-Feller on the discrete topology)]
On the countable discrete space $\Omega$, every function is continuous, so \texttt{star} is trivially $C_b(\Omega)$-Feller with pointwise convergence $P_t f(x) \to f(x)$ for every $x\in\Omega$. However, even on the discrete topology, \texttt{star} fails both $C_0(\Omega)$-Feller (for $f = \mathbf{1}_{\{a\}} \in C_0(\Omega)$, $P_t f(\ell_n) \to \frac{1}{2}(P_t f(a) + P_t f(b)) > 0$) and norm continuity on $C_b(\Omega)$ ($\|P_t(\nu_-^2) - \nu_-^2\|_\infty \to 3/2$). Thus the Ray / Borel-right realization on the $G_\delta$ Polish space $K_0$ in Theorem 4.9 is the sharp topological category for general pseudofinite reversible chains.
\end{namedthm}

\subsection{The Strict Regularity Hierarchy}

\begin{namedthm}[Proposition 6.7 (Strict hierarchy $(A_{w^*}) \subsetneq (UD) = \bigcup_{w\text{ adm.}} (A_w) \subsetneq \text{Def. 2.6}$)]
Let $(UD)$ denote the class of pseudofinite reversible chains satisfying $D(t) := \sum_{i\in I} \lambda_i^{2t}\|\nu_i\|_{L^\infty(\pi)}^2 < \infty$ for all $t > 0$, and let $(A_w)$ denote condition (A) for a continuous admissible weight $w > 0$. Then:
\begin{enumerate}[label=\arabic*.]
\item \emph{Equivalence:} A pseudofinite chain belongs to $(UD)$ \textbf{if and only if} it belongs to $(A_w)$ for some continuous admissible weight $w > 0$.
\item \emph{Strictness:} \texttt{sqrtstar} belongs to $\text{Def. 2.6} \setminus (UD)$ (indeed $D(t) = +\infty$ and $\operatorname{ess\,sup}_x \hat{p}_t(x,x) = +\infty$ for every $t>0$), while \texttt{star} belongs to $(UD) \setminus (A_{w^*})$. Hence $(A_{w^*}) \subsetneq (UD) = \bigcup_{w\text{ adm.}} (A_w) \subsetneq \text{Def. 2.6}$.
\item \emph{Sufficiency without necessity for $L^\infty$-continuity:} Nevertheless, \texttt{sqrtstar} still satisfies $L^\infty(\pi)$-norm continuity of $t\mapsto \hat{P}_t f$ on $(0,\infty)$ for every $f\in L^\infty(\pi)$, demonstrating that the diagonal bound $\Sigma(t') < \infty$ of Proposition 4.8(2) is sufficient but not necessary.
\end{enumerate}
\end{namedthm}

\begin{proof}
(1) If $(A_w)$ holds, Lemma 5.1 gives $D(t) \le W(t)^{-1}\Sigma < \infty$ for every $t > 0$. Conversely, if $D(t) < \infty$ for every $t > 0$, dominated convergence shows that $t\mapsto D(t)$ is continuous and non-increasing on $(0,\infty)$. Set $w(t) := e^{-t}(1 + D(t))^{-1} > 0$, which is continuous on $(0,\infty)$. Because $\|\nu_i\|_{L^\infty(\pi)} \ge \|\nu_i\|_{L^2(\pi)} = 1$ for every $i\in I$, we have $G(2t) - 1 \le D(t)$, so $\int_0^\infty G(2t)w(t)\,dt \le \int_0^\infty e^{-t}\,dt = 1 < \infty$ ($w$ is admissible) and Tonelli gives $\sum_{i\in I} c_i \|\nu_i\|_\infty^2 = \int_0^\infty \frac{D(t)}{1+D(t)}e^{-t}\,dt \le 1 < \infty$.

(2) On \texttt{sqrtstar} ($\varepsilon_m = 4^{-m}$, $r_m = \sqrt{m}$, $\alpha_m = \frac{1}{2}4^{-m}\sqrt{m}$), set $M_n := \frac{1}{2}(\sqrt{n}+\sqrt{n+1})$. Splitting $m < n$ at $m \le n/2$ (where $M_n - r_m \gtrsim \sqrt{n}$) and $n/2 < m < n$ (where $\alpha_m \le \frac{1}{2}2^{-n}\sqrt{n}$ and $M_n - r_m \ge \frac{1}{2\sqrt{n}}$) gives $\sum_{m<n}\frac{\alpha_m}{M_n - r_m} = O(n^{-1/2})$, while $\frac{\alpha_n}{M_n - r_n} = O(n\,4^{-n})$. Dropping positive $m>n$ terms gives $\Phi(M_n) > -O(n^{-1/2}) > -p_0$ for large $n$, so $\kappa_n \in (r_n, M_n)$. Hence $|r_m - \kappa_n| \ge \frac{1}{5\sqrt{n}}$ for all $m\ne n$, yielding $\sum_{m\ne n}\frac{\alpha_m}{r_m - \kappa_n} = O(n^{-1/2})$ and $\delta_n := r_n - \kappa_n = -\frac{\alpha_n}{p_0}(1+O(n^{-1/2})) = -\frac{3}{2}4^{-n}\sqrt{n}(1+O(n^{-1/2}))$. In the normalization $1 = 2p_0 A_n^2 + \sum_m \varepsilon_m(\frac{r_m A_n}{r_m - \kappa_n})^2$, the $m\ne n$ sum is $O(n A_n^2)$ while the $m=n$ term is $\frac{4}{9}4^n A_n^2(1+O(n^{-1/2}))$, giving $A_n = \frac{3}{2}2^{-n}(1+O(n^{-1/2}))$ and $|\nu_n(\ell_n)| = 2^n(1+O(n^{-1/2}))$. Consequently, for every $t > 0$,
\[
\lambda_n^{2t}\|\nu_n\|_\infty^2 \asymp 4^n e^{-2c_\ast t\sqrt{n}} \xrightarrow[n\to\infty]{} +\infty,
\]
forcing $D(t) = +\infty$ and $\hat{p}_{2t}(\ell_n, \ell_n) \ge \lambda_n^{2t}\nu_n(\ell_n)^2 \to +\infty$. On \texttt{star}, $\kappa_n \ge 2^n$ and $\|\nu_n\|_\infty \le 2^n$ give $D(t) \le \sum_n 4^n e^{-2c_\ast t\,2^n} < \infty$ for every $t>0$, whereas $(A_{w^*})$ fails by Theorem 6.4(2).

(3) On \texttt{sqrtstar}, write $\bar{P}_s f := \frac{1}{2}(\hat{P}_s f(a) + \hat{P}_s f(b))$. By the strong Markov first-jump identity from leaf $\ell_n$,
\[
\hat{P}_{t+h} f(\ell_n) - \hat{P}_t f(\ell_n) = \big(e^{-c_\ast r_n(t+h)} - e^{-c_\ast r_n t}\big) f(\ell_n) + c_\ast r_n\int_0^t e^{-c_\ast r_n u}\big(\bar{P}_{t+h-u} f - \bar{P}_{t-u} f\big)\,du + c_\ast r_n\int_t^{t+h} e^{-c_\ast r_n u}\,\bar{P}_{t+h-u} f\,du.
\]
The first and third terms are each bounded in absolute value by $\|f\|_\infty e^{-c_\ast r_n t}(1 - e^{-c_\ast r_n h}) \le \|f\|_\infty \sup_{x\ge 0} x h e^{-xt} = \|f\|_\infty h/(et)$. For the second term, because the hubs have finite total jump rate $q_{\mathrm{hub}} < \infty$, the semigroup identity gives $|\hat{P}_{s+h} f(a) - \hat{P}_s f(a)| = |(\hat{P}_h - I)(\hat{P}_s f)(a)| \le 2\|f\|_\infty(1 - e^{-c_\ast q_{\mathrm{hub}} h})$ uniformly in $s > 0$ (and identically at $b$). Integrating against $c_\ast r_n e^{-c_\ast r_n u}\,du$ yields $\|\hat{P}_{t+h} f - \hat{P}_t f\|_{L^\infty(\pi)} \le 2\|f\|_\infty\big(\frac{h}{et} + 1 - e^{-c_\ast q_{\mathrm{hub}} h}\big) \to 0$ as $h\downarrow 0$.
\end{proof}

\section{Metric Comparison: Aldous's $d_{w^*}$, Bounded Rescalings $d_\psi$, and the Gelfand Metric $d_K$}

We now compare the Gelfand compactification metric $d_K$ of Section 4 with Aldous's weighted transition-density metric $d_{w^*}$ of Section 3 and its bounded rescaling $d_\psi$.

\begin{namedthm}[Theorem 7.1 (Infinite $d_{w^*}$-diameter)]
For the time-rescaled \texttt{star} chain with the universal weight $w^*(t) = e^{-t}G(2t)^{-2}$,
\[
\operatorname{diam}(\Omega_0, d_{w^*}) = +\infty.
\]
In particular, $(\Omega_0, d_{w^*})$ is unbounded and not precompact, even though $K = \operatorname{Spec}(\mathcal{A})$ is compact.
\end{namedthm}

\begin{proof}
Retaining only the $i = n$ term in $d_{w^*}(\ell_n, a)^2 = \sum_{i\in I} c_i(\nu_i(\ell_n) - \nu_i(a))^2$ and using Lemma 6.2(3) ($|\nu_n(\ell_n) - A_n| \asymp 2^n$) together with Theorem 6.4(2) ($c_n \asymp 1/(2^n n^2)$) gives
\[
d_{w^*}(\ell_n, a)^2 \ge c_n\big(\nu_n(\ell_n) - A_n\big)^2 \asymp \frac{2^n}{n^2} \xrightarrow[n\to\infty]{} +\infty.
\]
\end{proof}

\begin{namedthm}[Proposition 7.2 (Local comparison between $d_w$ and $d_K$ on $\Omega_0$)]
Let $w:(0,\infty)\to(0,\infty)$ be any admissible weight ($\int_0^\infty G(2t)w(t)\,dt < \infty$), and let $x_n, x \in \Omega_0$.
(a) \emph{Unconditional forward implication:} If $d_w(x_n, x) \to 0$, then $\iota(x_n) \to \iota(x)$ in $K$. Thus $d_w$ induces a topology on $\Omega_0$ finer than the subspace topology inherited from $K$.
(b) \emph{Sharp converse under uniform $\ell^2$-tail tightness:} If $\iota(x_n) \to \iota(x)$ in $K$ \textbf{and} $(x_n)$ is uniformly $\ell^2$-tail tight,
\begin{equation}
\lim_{J\to\infty}\sup_{n\ge 1}\sum_{i\in I,\, i>J} c_i\,\nu_i(x_n)^2 = 0,
\tag{7.1}
\end{equation}
then $d_w(x_n, x) \to 0$.
(c) \emph{Failure without tail tightness:} Without (7.1), the converse fails: on \texttt{star}, $\iota(\ell_n) \to z$ in $K$ while $d_{w^*}(\ell_n, \ell_m) \to \infty$ as $n\ne m \to \infty$.
\end{namedthm}

\begin{proof}
(a) By Lemma 5.1 (which uses only monotonicity of $t\mapsto\lambda_i^{2t}$ and never uses (A)), for every $t_0 > 0$,
\[
\big\|\hat{p}_{t_0}(x_n,\cdot) - \hat{p}_{t_0}(x,\cdot)\big\|_{L^2(\pi)}^2\,W(t_0) \le d_w(x_n, x)^2 \longrightarrow 0.
\]
Hence for every $g\in L^\infty(\pi)$, $|\hat{P}_{t_0} g(x_n) - \hat{P}_{t_0} g(x)| \le \|g\|_\infty \|\hat{p}_{t_0}(x_n,\cdot) - \hat{p}_{t_0}(x,\cdot)\|_{L^2(\pi)} \to 0$. Dominated convergence in $t_0$ against $e^{-rt_0}$ gives $(R_r g)(x_n) \to (R_r g)(x)$ for all $g\in L^\infty(\pi)$ and $r > 0$. By induction on $\mathcal{B}_m$ and norm density in $\mathcal{A}$, $f(x_n) \to f(x)$ for every $f\in\mathcal{A}$, i.e., $\iota(x_n) \to \iota(x)$ in $K$.

(b) We first deduce $C_\ast := \sup_{n\ge 1} \|\Phi_w(x_n)\|_{\ell^2(I)} < \infty$ directly from (7.1) without circularity. Choose $J_0$ such that $\sup_{n\ge 1}\sum_{j\in I,\, j>J_0} c_j\nu_j(x_n)^2 \le 1$ (if $I$ is finite, take $J_0 = \max I$ with empty tail), and set $I_0 := \{i\in I : i \le J_0\}$. Fix $t = 1$ and $g_M^{(i)} := \mathrm{trunc}_M\nu_i$ for $i\in I_0$. By Lemma 2.5(1),
\[
\sum_{j\in I_0} \langle g_M^{(i)}, \nu_j\rangle\,\lambda_j \nu_j(x_n) = \hat{P}_1 g_M^{(i)}(x_n) - \langle g_M^{(i)}, 1\rangle - \sum_{j\in I,\, j>J_0} \lambda_j \langle g_M^{(i)}, \nu_j\rangle \nu_j(x_n).
\]
By Cauchy--Schwarz and Lemma 5.1 ($\lambda_j^2 \le c_j / W(1)$), the tail sum is bounded in absolute value by $W(1)^{-1/2}\|g_M^{(i)}\|_{L^2(\pi)} \le W(1)^{-1/2} M$, so the entire right-hand side is bounded by $(2 + W(1)^{-1/2})M$, uniformly in $n$. Because $\langle g_M^{(i)}, \nu_j\rangle \to \delta_{ij}$ as $M\to\infty$, choose $M_0$ large enough that the finite square matrix $A := (\langle g_{M_0}^{(i)}, \nu_j\rangle)_{i,j\in I_0}$ is invertible. Inverting $A$ and dividing by $\lambda_j > 0$ gives $\sup_{n\ge 1}|\nu_j(x_n)| < \infty$ for all $j\in I_0$, whence $C_\ast := \sup_{n\ge 1}\|\Phi_w(x_n)\|_{\ell^2(I)} < \infty$.

Now for each fixed $t > 0$, since $c_j \ge \lambda_j^{2t} W(t)$ with $W(t) = \int_0^t w(s)\,ds > 0$,
\begin{equation}
\sup_{n\ge 1}\big\|\hat{p}_t(x_n,\cdot)\big\|_{L^2(\pi)}^2 = \sup_{n\ge 1}\sum_{j\in\{0\}\cup I} \lambda_j^{2t}\nu_j(x_n)^2 \le 1 + \frac{C_\ast^2}{W(t)} < \infty.
\tag{7.2}
\end{equation}
Fix $i\in I$ and write $g_M := \mathrm{trunc}_M\nu_i$, so $\|g_M - \nu_i\|_{L^2(\pi)} \to 0$ as $M\to\infty$. By Cauchy--Schwarz applied to the kernel and (7.2),
\[
\big|\hat{P}_t g_M(x_n) - \hat{P}_t \nu_i(x_n)\big| \le \big\|\hat{p}_t(x_n,\cdot)\big\|_{L^2(\pi)}\,\|g_M - \nu_i\|_{L^2(\pi)} \le \Big(1 + \frac{C_\ast^2}{W(t)}\Big)^{1/2}\|g_M - \nu_i\|_{L^2(\pi)},
\]
\textbf{uniformly in $n$}. Hence $\hat{P}_t g_M(x_n) \to \hat{P}_t\nu_i(x_n) = \lambda_i^t\nu_i(x_n)$ as $M\to\infty$, uniformly in $n$.

On the other hand, $\iota(x_n) \to \iota(x)$ gives $(R_r g_M)(x_n) \to (R_r g_M)(x)$ for every $r\in\mathbb{Q}_{>0}$ and $M\in\mathbb{N}$. For each $\delta > 0$, the functions $t\mapsto \hat{P}_t g_M(x_n)$ are uniformly bounded by $M$ and---by the same kernel Cauchy--Schwarz bound with $|\lambda_j^{t+h} - \lambda_j^t| \le \lambda_j^{\delta}(1-\lambda_j^h)$ on $[\delta,\infty)$---\textbf{equicontinuous} on $[\delta,\infty)$. By Arzel\`a--Ascoli, every subsequence has a further subsequence converging uniformly on compact subsets of $(0,\infty)$, and uniqueness of the Laplace transform identifies the limit as $t\mapsto \hat{P}_t g_M(x)$; hence $\hat{P}_t g_M(x_n) \to \hat{P}_t g_M(x)$ for every $t>0$ and $M\in\mathbb{N}$. Because the $M\to\infty$ limit is uniform in $n$, we may interchange limits:
\[
\lim_{n\to\infty}\lambda_i^t\nu_i(x_n) = \lim_{n\to\infty}\lim_{M\to\infty}\hat{P}_t g_M(x_n) = \lim_{M\to\infty}\lim_{n\to\infty}\hat{P}_t g_M(x_n) = \lim_{M\to\infty}\hat{P}_t g_M(x) = \lambda_i^t\nu_i(x).
\]
Dividing by $\lambda_i^t > 0$ gives $\nu_i(x_n) \to \nu_i(x)$ for every $i\in I$. Given $\varepsilon > 0$, choose $J$ with $\sup_n \sum_{i>J} c_i\nu_i(x_n)^2 \le \varepsilon$; by Fatou's lemma, $\sum_{i>J} c_i\nu_i(x)^2 \le \liminf_{n\to\infty}\sum_{i>J} c_i\nu_i(x_n)^2 \le \varepsilon$ as well. Splitting $d_w(x_n, x)^2$ at $J$ and applying $(\nu_i(x_n)-\nu_i(x))^2 \le 2\nu_i(x_n)^2 + 2\nu_i(x)^2$ on the tail yields $\limsup_{n\to\infty} d_w(x_n, x)^2 \le 4\varepsilon$, so $d_w(x_n, x) \to 0$. Part (c) follows from Theorem 6.3 and $d_{w^*}(\ell_n,\ell_m)^2 \ge c_n(\nu_n(\ell_n)-\nu_n(\ell_m))^2 \asymp 2^n/n^2 \to \infty$.
\end{proof}

To obtain a bounded metric of spectral form, set $\psi_i := \arctan\circ\nu_i \in (-\pi/2,\pi/2)$ (so $|\psi_i(x_1)-\psi_i(x_2)| < \pi$) and define, for $w = w^*$ (so $\sum_{i\in I} c_i \le 1/4$),
\begin{equation}
d_\psi(x_1, x_2)^2 := \sum_{i\in I} c_i\big(\psi_i(x_1) - \psi_i(x_2)\big)^2 \le \pi^2\sum_{i\in I} c_i \le \frac{\pi^2}{4}.
\tag{7.3}
\end{equation}

\begin{namedthm}[Proposition 7.3 (Global uniform equivalence of $d_\psi$ and $d_K$)]
(a) If an individual eigenfunction satisfies $\nu_i \in L^\infty(\pi)$, then $\nu_i = (r + s_i) R_r\nu_i \in \mathcal{A}$ and hence $\psi_i \in \mathcal{A}$. If this holds for all $i\in I$, then $d_\psi$ extends to a continuous \textbf{pseudometric} on $K$.
(b) If $\nu_i \in \mathcal{A}$ for all $i\in I$ \textbf{and} $C^*(1, \{\psi_i : i\in I\}) = \mathcal{A}$ (equivalently, $\{\Gamma(\psi_i)\}_{i\in I}$ separates points of $K$), then $d_\psi$ is a genuine metric on $K$ inducing its topology, hence \textbf{uniformly equivalent} to the Gelfand metric $d_K$ on $K$. Both hypotheses hold for \texttt{star}.
(c) If some $\nu_i$ is genuinely unbounded in $L^\infty(\pi)$, then $\psi_i \in \mathcal{A}$ need not hold and $d_\psi$ need not extend continuously to $K$; in general, $d_K$ is the unconditionally valid compactification metric.
\end{namedthm}

\begin{proof}
(a) If $\nu_i \in L^\infty(\pi)$, choosing $M \ge \|\nu_i\|_\infty$ gives $\mathrm{trunc}_M\nu_i = \nu_i$, so $R_r\nu_i = (r+s_i)^{-1}\nu_i \in \mathcal{G}_0\subseteq\mathcal{A}$, whence $\nu_i \in \mathcal{A}$. By Stone--Weierstrass on $[-\|\nu_i\|_\infty, \|\nu_i\|_\infty]$, $\psi_i = \arctan\circ\nu_i \in \mathcal{A}$, so $\Gamma(\psi_i)\in C(K)$. Since $\sum_{i\in I} c_i < \infty$, the series $\sum_{i\in I} c_i(\Gamma(\psi_i)(z)-\Gamma(\psi_i)(z'))^2$ converges uniformly on $K\times K$ to a continuous pseudometric on $K$.

(b) Under $C^*(1,\{\psi_i\}) = \mathcal{A}$, $d_\psi(z,z') = 0 \iff \Gamma(\psi_i)(z) = \Gamma(\psi_i)(z')\ \forall i\in I \iff z = z'$, so $d_\psi$ is a continuous metric on the compact space $K$, hence induces the topology of $K$ and is uniformly equivalent to $d_K$. On \texttt{star}, $K = \iota(\Omega)\cup\{z\}$ (Theorem 6.3), every $\nu_i$ is bounded, $\psi_-$ separates $z$ from $\iota(a),\iota(b)$ ($\psi_-(\ell_n)=0$ vs. $\pm\arctan\sqrt{3/2} \approx \pm 0.8861$), and $\psi_m$ separates $z$ from $\iota(\ell_m)$, so $\{\Gamma(\psi_i)\}$ separates $K$.

(c) When $\nu_i$ is unbounded, $\mathrm{trunc}_M\nu_i \ne \nu_i$ for all $M$, and Lemma 4.3 recovers $\mathrm{trunc}_M\nu_i$ only pointwise, not in $L^\infty$ norm, so $\psi_i\in\mathcal{A}$ cannot be deduced.
\end{proof}

\section{Numerical Verification, Figures, and Open Problems}

\subsection{Computational Verification and Summary Tables}

Every quantitative estimate in Sections 3--7 has been independently cross-checked in Python (spectral formulas versus \texttt{numpy.linalg.eigvalsh}, transition densities versus \texttt{scipy.linalg.expm}, direct quadrature versus closed-form Laplace transforms, and Monte Carlo checks of Corollary 3.2). All figures below are generated reproducibly by \texttt{paper/make\_figures.py} from the companion numerical verification datasets.

\textbf{1. Breakdown of $e^{-t}$, impossibility of chain-independent weights, and universal $w^*$ repair (Section 3).}
Table 2 summarizes the circulant chains on $\mathbb{Z}/n\mathbb{Z}$ (Remark 3.7), where $G_n(1) = 2$ to machine precision, eigenvalues match to $10^{-13}$, $\mathbb{E}[d_n^2]$ grows steadily while $G_n(t) \le G_\infty(t) < \infty$, and $w^*$ compresses $\sum_{i\ge 1} c_i$ to $\approx 0.1455 \le 1/4$ independently of $n$. Figure 1 compares the uniformly bounded trace $G_n(t) \le G_\infty(t)$ (left panel) with the small-$t$ lower-cutoff divergence $\int_\varepsilon^\infty (G_n(2t)-1)e^{-t}\,dt \to \frac{1}{2}\mathbb{E}[d_n^2]$ as $\varepsilon\downarrow 0$ (right panel); Figure 2 verifies Theorem 3.8 for three fixed weights ($e^{-t}$, $e^{-t-1/t}$, $e^{-t}/(1+t)^2$), matching $\sum_{i=1}^{10^5} c_i = e^{-A^*} H_{10^5}$ to $<10^{-5}$ ($6.20595$, $0.11620$, $3.92125$ respectively); and Figure 3 confirms the universal $1/4$ bound of Theorem 3.9. On the shifted log-power family of Proposition 3.10 ($p=2$), $\sum_{i\le N} c_i$ under $e^{-t-1/t}$ diverges for $A = 0.05, 0.08$ ($0.6386 \to 6.4912$ for $N=10^5\to 10^7$ at $A=0.05$) and converges for $A = 0.125, 0.20, 1.1866$, pinpointing the exact transition at $A = 1/8$.

\begin{table}[htbp]
\centering
\small
\resizebox{\textwidth}{!}{%
\begin{tabular}{llllll}
\toprule
$n$ & $G_n(1)$ & $\min_j c(j)$ & $\mathbb{E}[d_n^2]$ ($e^{-t}$) & $\sum_{i\ge 1} c_i$ ($w^*$) & $\max_{n\le 4096} G_n(t)$ vs. exact $G_\infty(t)$ \\
\midrule
64 & $2.000000000$ & $5.05\times 10^{-4}$ & $6.4541$ & $0.146775$ & $t=1.0$: $2.000$ vs. $2.000$ \\
256 & $2.000000000$ & $6.61\times 10^{-4}$ & $11.6203$ & $0.145817$ & $t=0.5$: $3.470$ vs. $3.470$ \\
1024 & $2.000000000$ & $2.15\times 10^{-4}$ & $23.4707$ & $0.145578$ & $t=0.05$: $117.83$ vs. $133.99$ \\
2048 & $2.000000000$ & $1.13\times 10^{-4}$ & $35.0735$ & $0.145534$ & $t=0.01$: $1713$ vs. $6.55\times 10^{6}$ \\
4096 & $2.000000000$ & $5.79\times 10^{-5}$ & $54.1058$ & $\approx 0.1455$ & $t=0.001$: $3744$ vs. $1.18\times 10^{56}$ \\
\bottomrule
\end{tabular}
}
\caption{Circulant chain verification ($n\ge 52$): exact normalization $G_n(1)=2$, strictly positive conductances, diverging $\mathbb{E}[d_n^2]$ under $e^{-t}$, uniformly bounded $\sum_{i\ge 1} c_i \le 1/4$ under $w^*$, and super-polynomial small-$t$ growth of the analytic envelope $G_\infty(t)$.}
\end{table}

\begin{figure}[htbp]
\centering
\includegraphics[width=0.92\textwidth]{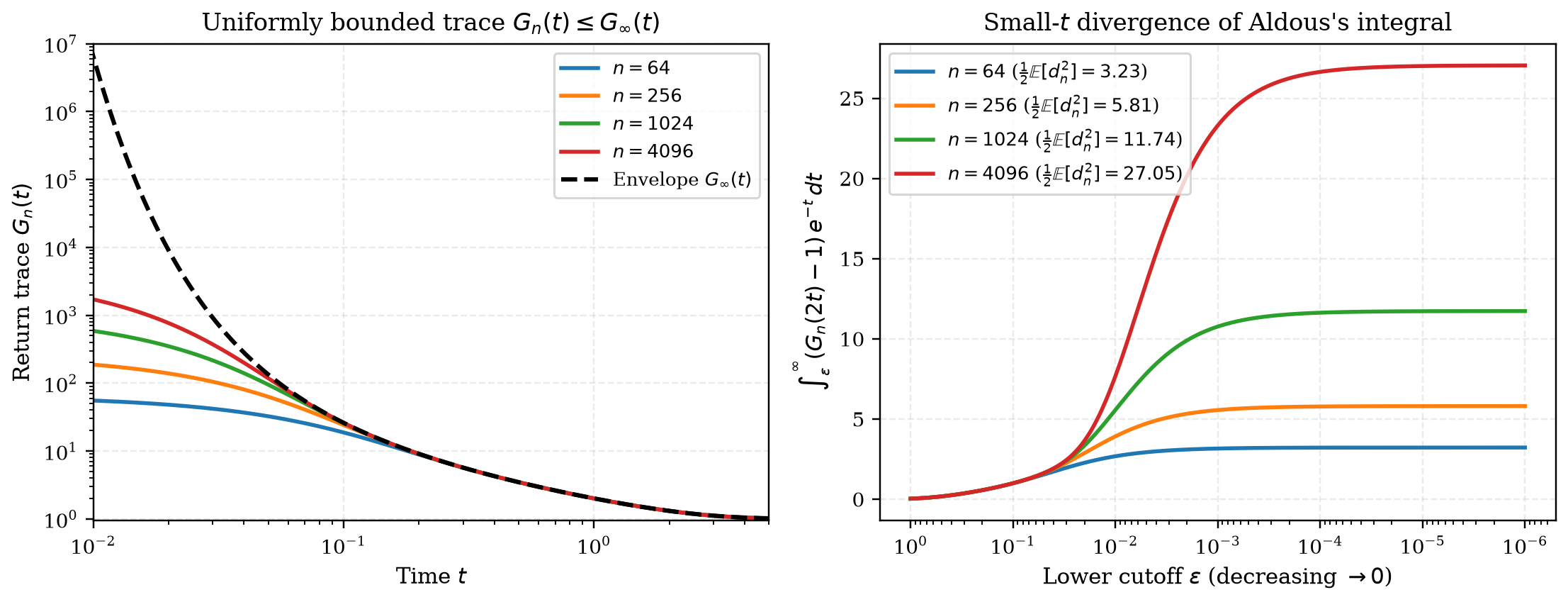}
\caption{Left: stationary return trace $G_n(t)$ for circulant chains on $\mathbb{Z}/n\mathbb{Z}$ bounded uniformly by the analytic envelope $G_\infty(t) < \infty$ for all $t>0$. Right: lower-truncated Aldous integral $\int_\varepsilon^\infty (G_n(2t)-1)e^{-t}\,dt$ rising to $\frac{1}{2}\mathbb{E}[d_n^2]$ as $\varepsilon\downarrow 0$, illustrating that the divergence with $n$ is concentrated near $t=0$.}
\end{figure}

\begin{figure}[htbp]
\centering
\includegraphics[width=0.92\textwidth]{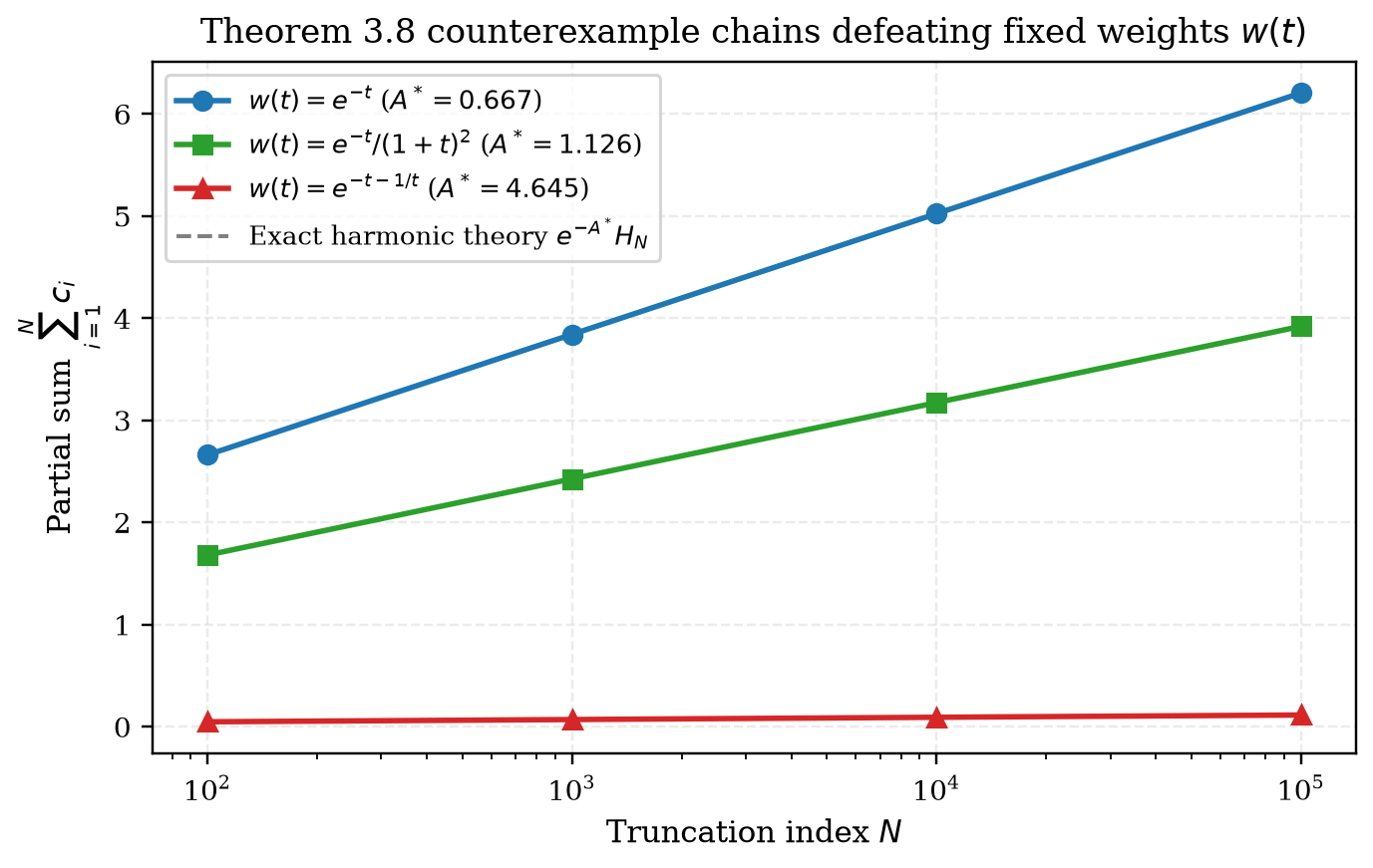}
\caption{Partial sums $\sum_{i=1}^N c_i$ for the Theorem 3.8 counterexample spectra constructed against $w(t)=e^{-t}$, $e^{-t-1/t}$, and $e^{-t}/(1+t)^2$, tracking the exact harmonic asymptotics $e^{-A^*}H_N$.}
\end{figure}

\begin{figure}[htbp]
\centering
\includegraphics[width=0.92\textwidth]{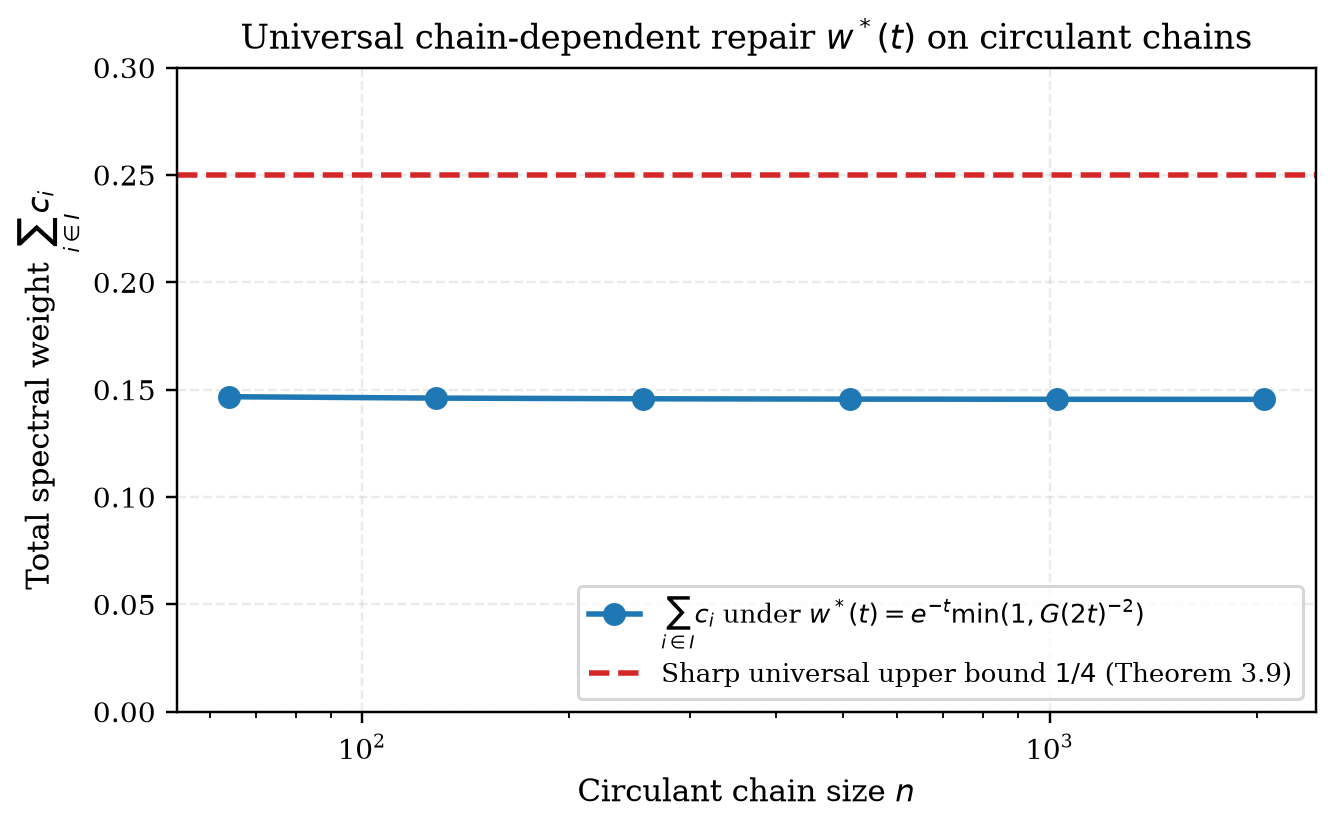}
\caption{Universal repair $w^*(t) = e^{-t}\min(1, G(2t)^{-2})$ on the circulant sequence, confirming $\sum_{i\in I} c_i \approx 0.1455 \le 1/4$ uniformly in $n$.}
\end{figure}

\textbf{2. Two-hub star branch point, regularity hierarchy, and metric diameter (Sections 6--7).}
Table 3 summarizes the exact spectral and transition-kernel diagnostics for \texttt{star} ($c_\ast = 0.2809135558$) and \texttt{sqrtstar} ($c_\ast = 1.1816893243$). Because \texttt{sqrtstar} truncations become numerically ill-conditioned for $N \gtrsim 26$ (where the last secular root approaches the pole $r_N = \sqrt{N}$), all reported \texttt{sqrtstar} computations are restricted to $N \le 22$, where \texttt{eigvalsh} and \texttt{expm} cross-checks agree to $\le 10^{-13}$. Figure 4 displays the geometric convergence $\|\hat{p}_t(\ell_n,\cdot) - \frac{1}{2}(\hat{p}_t(a,\cdot)+\hat{p}_t(b,\cdot))\|_{L^1(\pi)} \to 0$ (reaching $6.63\times 10^{-10}$ at $n=32, t=0.02$), with the limiting mass at $z$ splitting $0.4979 / 0.4979$ between $a$ and $b$ at $t=0.01$ and $P_t(\nu_-^2)(z) = 1.499369 \to 3/2$ at $t=0.001$. Figure 5 illustrates the strict hierarchy $(A_{w^*}) \subsetneq (UD) \subsetneq \text{Def. 2.6}$: $D(0.05)$ saturates at $1.818\times 10^3$ for \texttt{star} while exploding to $3.46\times 10^{12}$ at $N=22$ for \texttt{sqrtstar}. Figure 6 contrasts the unbounded growth of $d_{w^*}(\ell_n, a)$ (reaching $1.91\times 10^3$ at $n=31$) against the bounded rescaled metric $d_\psi(\ell_n, a) \to d_\psi(z,a) = 0.119598$ (while $d_\psi(\ell_n, z) \to 0$, e.g., $4.75\times 10^{-4}$ at $n=16$).

\begin{table}[htbp]
\centering
\small
\begin{tabular}{lll}
\toprule
Diagnostic ($N=20$ or $N=22$ as noted) & \texttt{star} ($r_n = 2^n$) & \texttt{sqrtstar} ($r_n = \sqrt{n}$) \\
\midrule
Time-rescaling constant $c_\ast$ ($G(1)=2$) & $0.2809135558$ & $1.1816893243$ \\
$\sum_{i\in I} c_i$ under $w^*$ ($\le 1/4$) & $0.166557$ & $0.089077$ \\
Condition $(A_w)$ $\Sigma$ under $e^{-t-1/t}$ & $0.83030246$ (converged) & diverges \\
Condition $(A_{w^*})$ $\Sigma$ under $w^*$ ($N=20$) & $5.14\times 10^{3}$ (grows $\asymp 2^n/n^2$) & $2.42\times 10^{8}$ (diverges) \\
Uniform diagonal $D(0.05)$ ($N=22$, bounds $\hat{p}_{0.10}-1$) & $1.818\times 10^{3}$ (saturates) & $3.46\times 10^{12}$ (diverges) \\
$\operatorname{ess\,sup}_x \hat{p}_{0.05}(x,x)$ ($N=22$) & $2.715\times 10^{3}$ (saturates) & $1.34\times 10^{13}$ (diverges) \\
Leaf-jump $L^\infty$-continuity term ($h=10^{-3}, t=0.05$, bound $7.36\times 10^{-3}$) & $7.25\times 10^{-3}$ & $4.28\times 10^{-3}$ \\
$d_{w^*}(\ell_n, a)$ vs. $d_\psi(\ell_n, a)$ & $1.91\times 10^3$ ($n=31$) vs. $0.119598$ & unbounded vs. bounded \\
\bottomrule
\end{tabular}
\caption{Quantitative comparison of \texttt{star} and \texttt{sqrtstar}, verifying the strict hierarchy $(A_{w^*}) \subsetneq (UD) \subsetneq \text{Def. 2.6}$, the universal bound $\sum_{i\in I} c_i \le 1/4$, the leaf-jump continuity estimate of Proposition 6.7(3), and the diameter dichotomy of Section 7. Note that $D(t) = \sum_{i\in I}\lambda_i^{2t}\|\nu_i\|_\infty^2$ bounds $\operatorname{ess\,sup}_x \hat{p}_{2t}(x,x) - 1$, so $D(0.05)$ corresponds to time $2t = 0.10$ while the adjacent row reports time $t = 0.05$.}
\end{table}

\begin{figure}[htbp]
\centering
\includegraphics[width=0.92\textwidth]{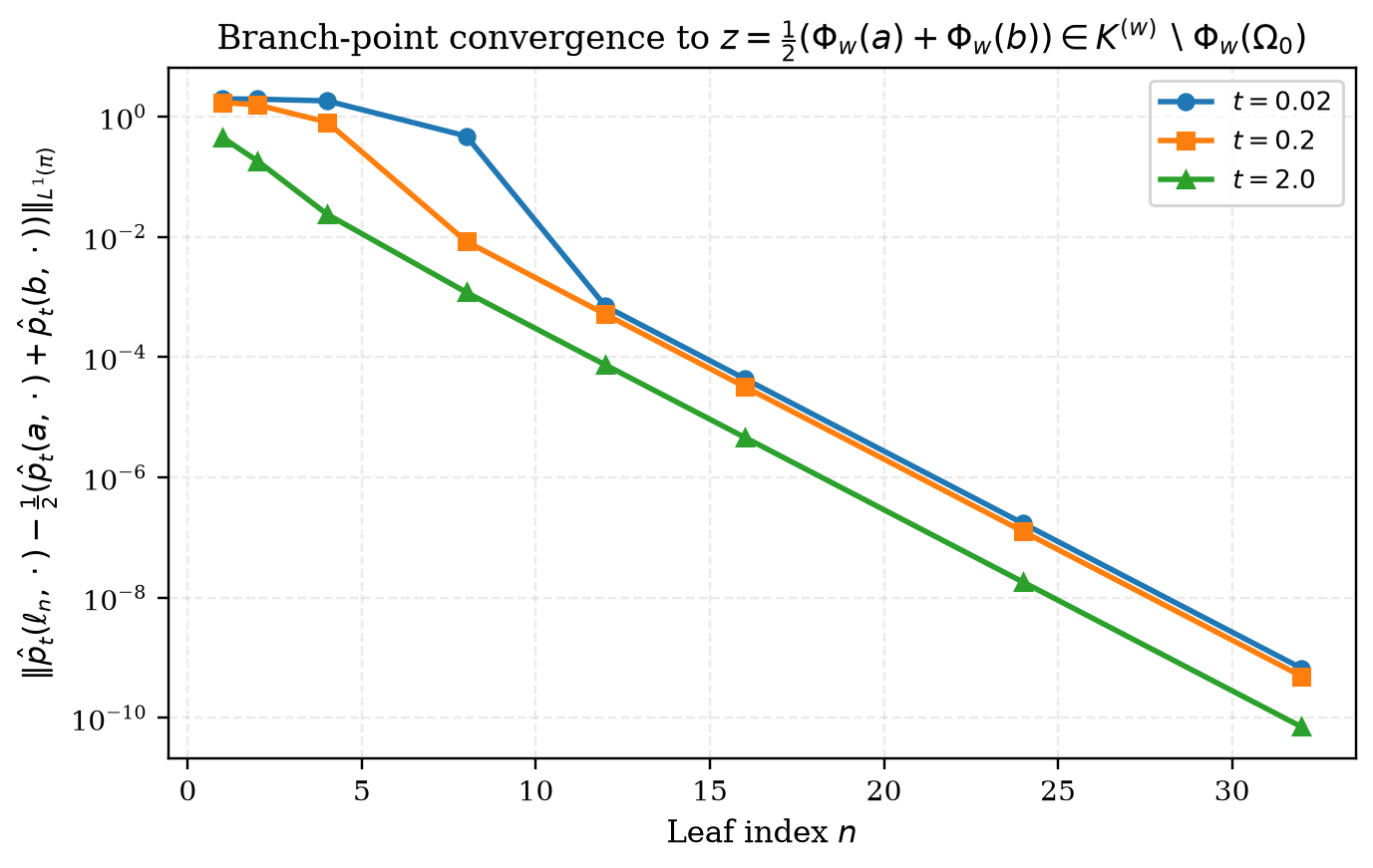}
\caption{Geometric decay of $\|\hat{p}_t(\ell_n,\cdot) - \frac{1}{2}(\hat{p}_t(a,\cdot)+\hat{p}_t(b,\cdot))\|_{L^1(\pi)}$ on \texttt{star}, confirming $P_{0+}(z,\cdot) = \frac{1}{2}(\delta_{\Phi_w(a)} + \delta_{\Phi_w(b)}) \ne \delta_z$ in $K^{(w)}$ (and analogously in $K$).}
\end{figure}

\begin{figure}[htbp]
\centering
\includegraphics[width=0.92\textwidth]{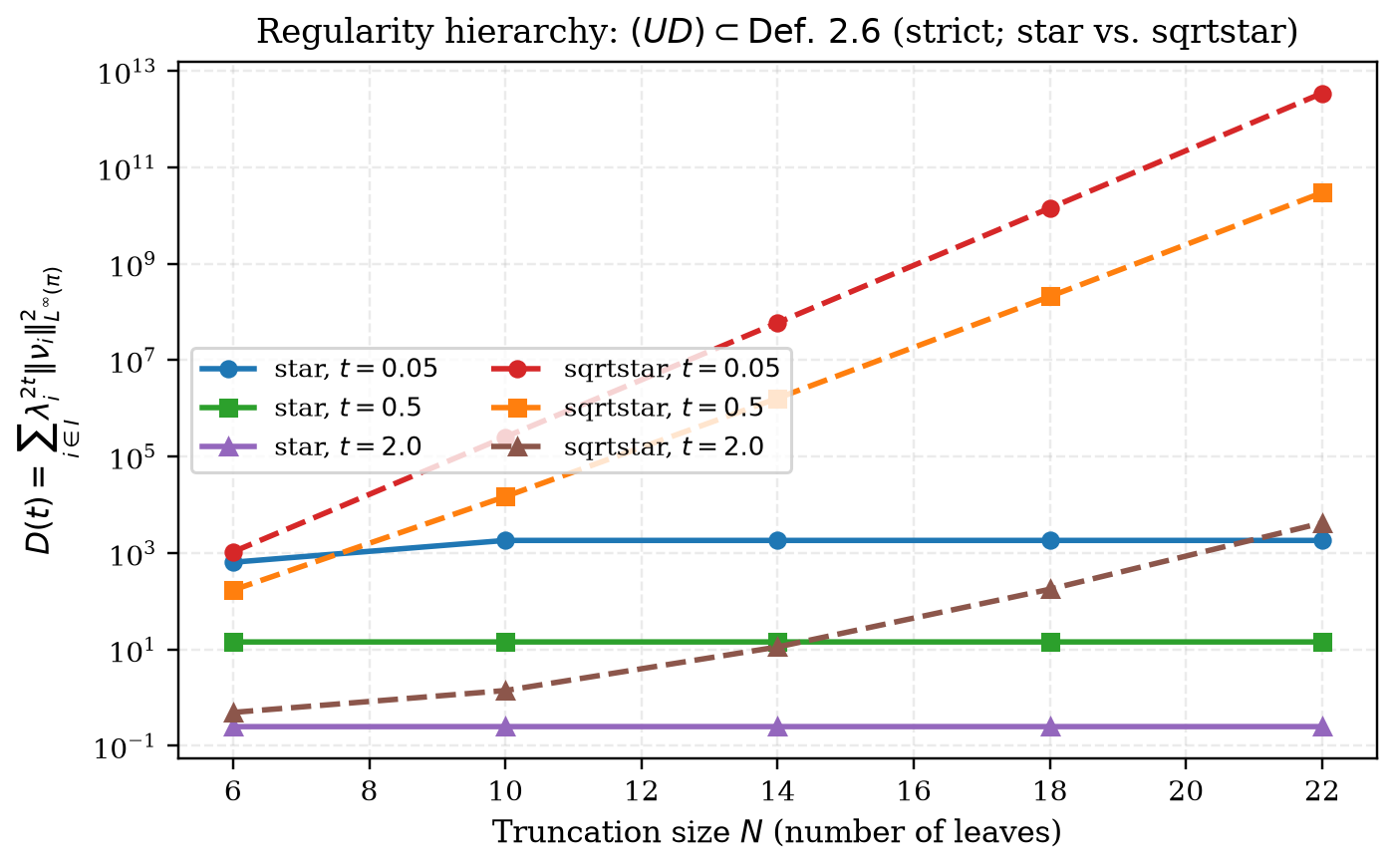}
\caption{Uniform diagonal sum $D(t) = \sum_{i\in I} \lambda_i^{2t}\|\nu_i\|_\infty^2$ saturating for \texttt{star} while diverging geometrically for \texttt{sqrtstar}, witnessing $(UD) \subsetneq \text{Def. 2.6}$.}
\end{figure}

\begin{figure}[htbp]
\centering
\includegraphics[width=0.92\textwidth]{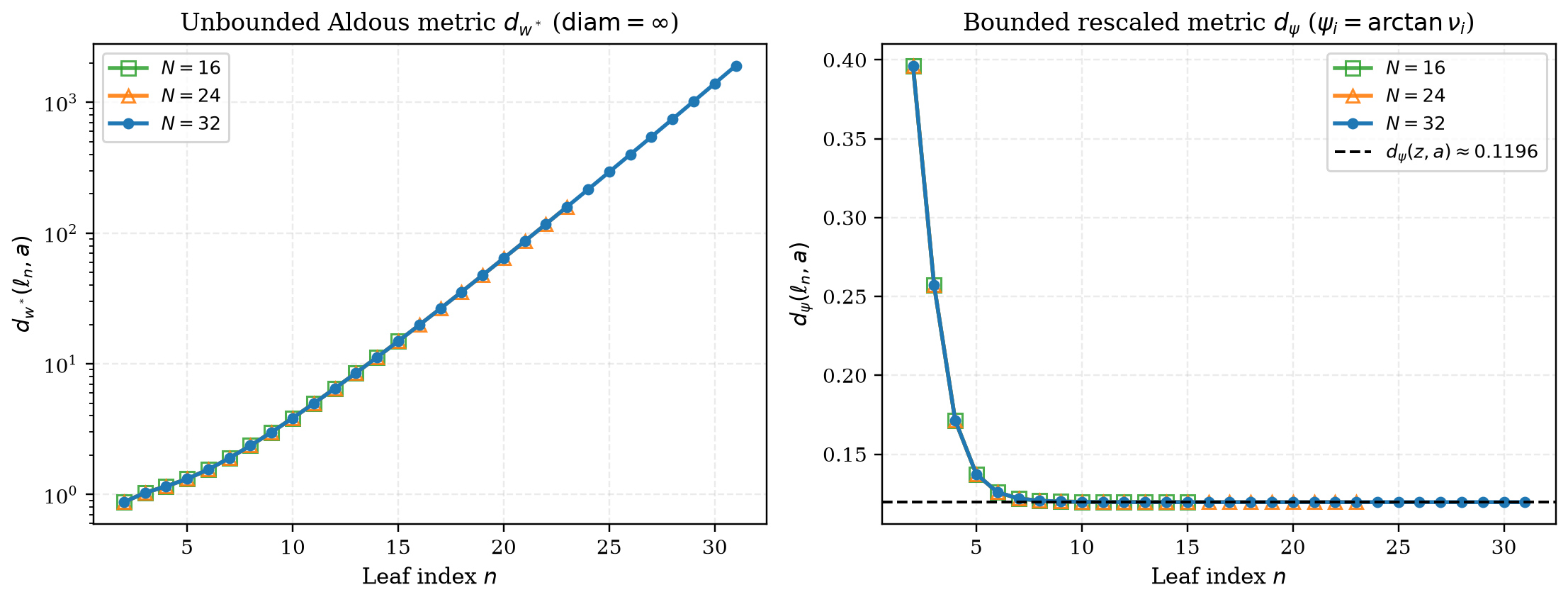}
\caption{Divergence of $d_{w^*}(\ell_n, a)$ (Theorem 7.1, left) contrasted with bounded convergence of the rescaled metric $d_\psi(\ell_n, a) \to d_\psi(z,a) \approx 0.1196$ (Proposition 7.3, right) across truncation sizes $N$.}
\end{figure}

\subsection{Open Problems}

Three natural problems remain open following this resolution of Aldous's topological conjecture:

\begin{enumerate}[label=\arabic*.]
\item \textbf{Gromov--Hausdorff--Prokhorov (GHP) convergence of finite approximating networks:} Given a sequence of finite reversible Markov chains $(\Omega_{(n)}, Q_{(n)}, \pi_{(n)})$ satisfying $G_{(n)}(1)=2$ and $\sup_n G_{(n)}(t) < \infty$ whose density arrays converge to a twin-free pseudofinite chain $(\Omega,\mathcal{B},\pi,\hat{p}_t)$, equip $\Omega_{(n)}$ with an empirical resolvent or bounded-rescaling metric derived from $\mathcal{A}$ (or $d_{w^*}$ under uniform $(A_{w^*})$). Under what conditions do the finite metric measure spaces $(\Omega_{(n)}, d_{(n)}, \pi_{(n)})$ converge in the Gromov--Hausdorff--Prokhorov topology to the Ray--Knight compactification $(K, d_K, \mu)$, with path-space convergence of the Markov chains to the limiting Borel right process on $K_0$?
\item \textbf{An ultraproduct-free proof of Towsner's existence theorem:} As noted on Slide 4 of Aldous \cite{Ald18}, Towsner's proof of subsequence compactness \cite[Thm. 3.4]{Tow15} relies on ultraproducts and Loeb measures. Can one establish existence directly on $([0,1],\mathcal{B},\mathrm{Leb})$ via purely analytic compactness tools (e.g., spectral extraction combined with cut-norm / Hilbert--Schmidt compactness)?
\item \textbf{Intrinsic characterization of $C_b$-Feller and locally compact $C_0$-Feller realizability:} Theorem 4.11 characterizes when $(P_t)$ is $C(K)$-Feller on the Gelfand compactification $K$, and Theorem 6.5 shows that \texttt{star} admits no locally compact Hausdorff $C_0$-Feller realization at all. What are the exact spectral or Dirichlet-form necessary and sufficient conditions on a pseudofinite reversible chain for (a) $P_t(C(K)) \subseteq C(K)$ (yielding $C_b$-Feller on $K_0$ by Proposition 4.10(b)), and (b) the existence of \emph{some} locally compact Polish space carrying a $C_0$-Feller realization?
\end{enumerate}

\section*{Acknowledgments}

\textbf{Formal verification and code availability.} The analytic, spectral, topological, and metric-comparison core of Sections 2--7 has been formally verified in \textbf{Lean 4.36.0} (with Mathlib) across seven modules (\texttt{Core}, \texttt{Weights}, \texttt{Realizations}, \texttt{RayCompactification}, \texttt{StrongFeller}, \texttt{StarNoGo}, \texttt{MetricComparison}; 134 public theorems and lemmas) with zero \texttt{sorry}s, zero \texttt{admit}s, and zero custom axioms: every formalized theorem depends only on Lean's three standard axioms \texttt{[propext, Classical.choice, Quot.sound]}, with classical external results (Ray's theorem and the Riesz--Markov--Kakutani dual representation) isolated as explicit \texttt{structure} hypotheses. The Lean 4 formalization, manuscript, and Python figure-generation script are publicly available at \url{https://github.com/JianruiZhang/aldous-markov-chain-compactification}.

\textbf{AI assistance.} Mathematical exploration, proof development, numerical verification, iterative critical review, and manuscript preparation were conducted with substantial assistance from \textbf{DeepSeek V4.1 Flash 1017}, \textbf{Gemini 4 Hydrogen}, and \textbf{Gemini 4 Neon}. This manuscript was developed with substantial AI assistance and is accordingly released as an open preprint and formal artifact, with no plans for traditional journal submission.

\textbf{Disclaimer.} This work was conducted independently by the author in a personal capacity, without the use of employer resources, and does not represent the views, sponsorship, or endorsement of Jiangsu Hengrui Pharmaceuticals Co., Ltd.

\end{document}